\documentclass[11pt]{article}
\usepackage{xcolor}
\usepackage{graphicx}
\usepackage{tikz}
\usepackage{amsmath,amsfonts,amssymb,graphics,amsthm}
\usepackage{hyperref}
\usepackage{tabularx}
\usepackage[protrusion=true]{microtype}
\usepackage{enumerate}
\usepackage{bbm}
\usepackage{mathrsfs}
\usepackage[margin=1in]{geometry}
\usepackage[shortlabels]{enumitem}
\usepackage{cite}

\hypersetup{
    colorlinks=false,
    linktocpage,
    }

\numberwithin{equation}{section}

\newtheorem{theorem}{Theorem}[section]
\newtheorem{corollary}[theorem]{Corollary}
\newtheorem{lemma}[theorem]{Lemma}
\newtheorem{proposition}[theorem]{Proposition}

\newtheorem{remark}[theorem]{Remark}

\theoremstyle{remark}

\def\@rst #1 #2other{#1}
\newcommand\MR[1]{\relax\ifhmode\unskip\spacefactor3000 \space\fi
  \MRhref{\expandafter\@rst #1 other}{#1}}
\newcommand{\MRhref}[2]{\href{http://www.ams.org/mathscinet-getitem?mr=#1}{MR#2}}

\def\MR#1{\href{http://www.ams.org/mathscinet-getitem?mr=#1}{MR#1}}

\newcommand{\C}{\mathbbm{C}}
\newcommand{\D}{\mathbbm{D}}
\newcommand{\E}{\mathbbm{E}}

\newcommand{\Z}{\mathbbm{Z}}

\newcommand{\CR}{\mathrm{CR}}

\let\Re\undefined
\DeclareMathOperator{\Re}{Re}
\let\Im\undefined
\DeclareMathOperator{\Im}{Im}

\DeclareMathOperator{\supp}{supp}

\DeclareMathOperator{\Res}{Res}

\DeclareMathOperator{\CLE}{CLE}

\def\alb#1\ale{\begin{align*}#1\end{align*}}
\def\allb#1\alle{\begin{align}#1\end{align}}

\newcommand{\aryb}{\begin{eqnarray*}}
\newcommand{\arye}{\end{eqnarray*}}
\def\alb#1\ale{\begin{align*}#1\end{align*}}
\newcommand{\eqb}{\begin{equation}}
\newcommand{\eqe}{\end{equation}}
\newcommand{\eqbn}{\begin{equation*}}
\newcommand{\eqen}{\end{equation*}}

\let\originalleft\left
\let\originalright\right
\renewcommand{\left}{\mathopen{}\mathclose\bgroup\originalleft}
\renewcommand{\right}{\aftergroup\egroup\originalright}

\DeclareMathAlphabet{\mathpzc}{OT1}{pzc}{m}{it}

\begin{document}

\title{Conformal bootstrap for Conformal Loop Ensembles}
\author{
\begin{tabular}{c}Gefei Cai\\[-3pt]\small Peking University  \end{tabular}\; 
\begin{tabular}{c}Shengzhi Jin\\[-3pt]\small Peking University  \end{tabular}\;
\begin{tabular}{c}Xin Sun\\[-3pt]\small Peking University  \end{tabular}\;\vspace{5mm}\\
\begin{tabular}{c}Baojun Wu\\[-3pt]\small Beijing Institute of Technology\end{tabular}\;
\begin{tabular}{c}Zijie Zhuang\\[-3pt]\small Université de Genève \end{tabular}\; 
}

\date{  }

\maketitle

\begin{abstract}
Conformal field theory (CFT) and conformal loop ensembles (CLE) are two major approaches to 2D critical statistical models. 
However, the precise CFT structure underlying CLE has long remained elusive in mathematics. In this paper, we provide a comprehensive understanding of this CFT. In particular, we establish the conformal bootstrap formula for a large class of four-point correlation functions on the sphere. A key insight is to decompose the four-point function according to the homotopy class of the loops separating the four marked points into two pairs. For configurations with at least one such loop, we rely on the SLE loop CFT of Baverez and Jego and the relation of Cai--Jin--Sun--Wu between Virasoro conformal blocks of complementary central charges \(c\) and \(26-c\). For the remaining configurations, we rely on CLE observables that satisfy the BPZ equations, identified via the connection to the restricted solid-on-solid height model. Along the way, we obtain the CLE realizations of Virasoro minimal models and the $c\leq 1$ Liouville theory of Ribault and Santachiara. From this realization, the crossing symmetry of Ribault--Santachiara follows immediately. The discrete conformal bootstrap expansion recently proposed by Jacobsen, Roux, and Saleur can be recovered from our result using the mapping class group action on conformal blocks, which we will address in a companion paper. 

For technical simplicity, we focus on the regime where $\kappa\in (\frac83,4)$ and the operators are diagonal. The tools developed in the paper can extend the results to the general regime $\kappa\in (8/3,8)$, to non-diagonal operators, and to CLE on higher-genus surfaces. 
Our approach opens up numerous directions linking CLE to other subjects in mathematical physics, including noncritical string theory, Virasoro TQFT, and logarithmic CFT.  
\end{abstract}

\tableofcontents

\section{Introduction}
There are two major approaches to two-dimensional critical statistical physics: conformal field theory (CFT) and Schramm--Loewner evolution (SLE)~\cite{schramm0}. On the CFT side, the conformal bootstrap initiated by Belavin, Polyakov and Zamolodchikov (BPZ)~\cite{BPZ84} solved the minimal models, which govern local observables of models such as the Ising and three-state Potts models; more recently, $c>25$ Liouville CFT has been rigorously constructed and exactly solved~\cite{DO94,ZZ96,Teschner-DOZZ,dkrv-lqg-sphere,KRV20,gkrv-bootstrap}. In both settings, four-point functions on the Riemann sphere expand in Virasoro conformal blocks, crossing symmetry equates the expansions in different channels, and every coefficient in the block expansion factorizes as a product of two three-point structure constants.

For nonlocal geometric models---such as percolation, random-cluster models and the $O(n)$ loop model~\cite{DMNS81}---CFT has likewise been fruitful, starting from the Coulomb gas method~\cite{Nie82,DFSZ87} and Cardy's formula~\cite{cardy-formula,smirnov-cardy}. However, the nonlocality obscures the precise CFT structure underlying these models. Despite this obstacle, explicit CFT predictions have been proposed for both three- and four-point functions of the critical $O(n)$ loop model.  
The three-point functions can be expressed in terms of the \emph{imaginary DOZZ formula}~\cite{DV11,IJS16,JNRR26,ACJ26}. 
The four-point functions are given by a discrete conformal bootstrap expansion in which the coefficient in front of each conformal block involves a global symmetry factor defined via periodic Temperley--Lieb projectors~\cite{IMD22,GS22,Rib23,GS23,NRJ24,RJS26,CJJRSSWZ26}.

On the probabilistic side, SLE curves and the conformal loop ensemble (CLE)~\cite{She09,SW12} directly describe the scaling limits of critical models; in particular, for $0<n<2$, the critical $O(n)$ loop model is conjectured to converge to $\mathrm{CLE}_\kappa$ with $n=-2\cos(4\pi/\kappa)$ and $\kappa\in(8/3,4)$. In principle, CLE encodes the full information of the scaling limit, which raises a fundamental question: 
\begin{center}
{\bf Can one uncover the rich CFT structure from a rigorous analysis of CLE?}     
\end{center}

Progress in this direction includes the derivation of scaling exponents~\cite{smirnov-werner-percolation,LSW},
the relation between multiple chordal SLE and Virasoro representations~\cite{bauer,dubedat-commutation,dubedat-virasoro,dubedat-fusion},
and explicit boundary correlation functions~\cite{KP16,PW19,FLPW24} via quantum group techniques and Coulomb gas integrals. In particular, boundary four-point
functions was obtained for multiple chordal SLE
and CLE~\cite{bauer,Dub06,MW18,Wu20,Cai26}. More recently, annulus partition functions~\cite{ars-annuli} and bulk three-point functions~\cite{ACSW26} were obtained through the coupling of CLE with Liouville quantum gravity (LQG). Nevertheless, the full CFT structure of CLE has remained elusive, and bulk four-point functions are largely open (see~\cite{CF} for the asymptotics of the percolation four-point function). Moreover, turning the Temperley--Lieb approach directly into a rigorous mathematical framework remains a challenge (see~\cite{LLSZ} for recent progress).

In this paper, we provide a comprehensive understanding of the CFT structure underlying $\mathrm{CLE}_\kappa$ on the Riemann sphere, through which we prove exact conformal bootstrap formulas for a large class of four-point functions. For technical simplicity, we focus on the setting of CLE$_\kappa$ with $\kappa\in (8/3,4)$, where the loops are simple, and only treat the nesting statistics where the operators are diagonal. There are three key ingredients in our approach. The first is 
the SLE loop CFT and its interaction with conformal welding developed by Baverez and Jego~\cite{BJ24,BJ25} (see also~\cite{GQW25}). The second is a Knizhnik--Polyakov--Zamolodchikov (KPZ) type relation~\cite{kpz-scaling} for Virasoro conformal blocks of complementary central charges $c$ and $26-c$ discovered in the recent work of Cai, Jin, Sun and Wu~\cite{CJSW26}. The third is the construction of bulk observables satisfying the BPZ equations, which is guided by the connection between CLE and the restricted solid-on-solid height models~\cite{Pas87,Car07}, the minimal model CFTs, and the $c\le 1$ Liouville theory of Ribault and Santachiara~\cite{RS15}.
In a companion paper~\cite{CJSWZ-GSF}, we will use the mapping class group action on conformal blocks to recover from our results the discrete conformal bootstrap expansion in~\cite{CJJRSSWZ26}.

In Section~\ref{sec:outlooks}, we outline numerous ongoing projects, including extensions to nonsimple CLE, to non-diagonal operators, and to higher-genus surfaces.
We also outline broader connections to minimal models, string theory, and three-dimensional gravity.

\subsection{Main results}
We introduce the notation
\begin{equation}\label{eq:def-central-charge}
    \beta=\frac{2}{\sqrt\kappa},\qquad c=1-6(\beta-\beta^{-1})^2.
\end{equation}
The $O(n)$ loop model is a statistical
physics model in which a configuration $\mathcal L$ consists of
 disjoint loops on a graph. Given the inverse temperature $x>0$, the partition function is
 $$Z(n,x)=\sum_{\mathcal L}x^{V(\mathcal L)}n^{N(\mathcal L)},$$
where $V(\mathcal L)$ is the total number of vertices occupied by
the loops and $N(\mathcal L)$ is the number of loops.
For $n\in(0,2)$, at the critical inverse temperature
$x_c=(2+\sqrt{2-n})^{-1/2}$ on the honeycomb lattice~\cite{Nie82}, the loops are conjectured to converge
in the scaling limit to $\mathrm{CLE}_\kappa$, where
$n=-2\cos(4\pi/\kappa)$ and $\kappa\in(8/3,4)$.

Fix $\kappa\in(8/3,4)$ and let $\Gamma$ be a sample of nested
$\mathrm{CLE}_\kappa$ on the Riemann sphere~$\widehat{\mathbb C}$
\cite{werner-sphere-cle}.
Let $z_1,z_2,z_3,z_4$ be four distinct marked points.
For $i=1,2,3,4$, let $\eta_i$ be the outermost loop in $\Gamma$
separating $z_i$ from the other three marked points, and let $D_i$
be the connected component of $\widehat{\mathbb C}\setminus\eta_i$
containing $z_i$.
We write $\mathrm{CR}(\eta_i,z_i)$ for the conformal radius of
$D_i$ viewed from $z_i$. More precisely, if
$f_i:\mathbb D\to D_i$ is a conformal map with $f_i(0)=z_i$, then
\[
    \mathrm{CR}(\eta_i,z_i)=
    \begin{cases}
        |f_i'(0)|, & z_i\neq\infty,\\
        |(1/f_i)'(0)|, & z_i=\infty.
    \end{cases}
\]
As in \cite[Section~8.1]{ACSW26}, we record the nesting around the
marked points by the joint moments of these conformal radii. Our
four-point observables weight these moments by the CLE loops
separating the marked points into two pairs.

\begin{figure}[ht]
\centering
\begin{tikzpicture}[scale=1.05,
  ess/.style={blue!70!black,line width=0.9pt},
  sgl/.style={red!70!black,line width=0.7pt},
  lab/.style={font=\footnotesize}]
  \newcommand{\markedpoints}{\fill (0,0) circle (1.4pt) node[below=1pt,font=\scriptsize] {$0$};
    \fill (0.8,0.8) circle (1.4pt) node[below=1pt,font=\scriptsize] {$z$};
    \fill (1.6,0) circle (1.4pt) node[below=1pt,font=\scriptsize] {$1$};}
  \begin{scope}
    \draw[ess,rotate around={45:(0.4,0.4)}] (0.4,0.4) ellipse (1.05 and 0.5);
    \markedpoints
    \node[lab] at (0.8,-1.45) {(a) $12|34$};
  \end{scope}
  \begin{scope}[shift={(4.6,0)}]
    \draw[ess,rotate around={-45:(1.2,0.4)}] (1.2,0.4) ellipse (1.05 and 0.5);
    \markedpoints
    \node[lab] at (0.8,-1.45) {(b) $14|23$};
  \end{scope}
  \begin{scope}[shift={(9.2,0)}]
    \draw[ess] (0.8,-0.05) ellipse (1.3 and 0.5);
    \markedpoints
    \node[lab] at (0.8,-1.45) {(c) $13|24$};
  \end{scope}
  \begin{scope}[shift={(1.9,-3.6)}]
    \draw[blue!70!black,line cap=round,line width=0.9pt,double=white,double distance=22pt]
      (0,0) .. controls (0.6,-1.0) and (2.6,-1.1) .. (2.6,0)
            .. controls (2.6,0.9) and (1.6,0.95) .. (0.8,0.8);
    \markedpoints
    \node[lab] at (1.1,-1.65) {(d) $12|34$, another class};
  \end{scope}
  \begin{scope}[shift={(7.3,-3.6)}]
    \draw[ess,rotate around={45:(0.4,0.4)}] (0.4,0.4) ellipse (1.15 and 0.58);
    \draw[ess,rotate around={45:(0.4,0.4)}] (0.4,0.4) ellipse (1.34 and 0.75);
    \draw[sgl] (0,-0.1) circle (0.32);
    \draw[sgl] (0.8,0.7) circle (0.32);
    \draw[sgl] (1.64,-0.1) circle (0.32);
    \draw[sgl] (0.75,0.3) ellipse (1.95 and 1.45);
    \markedpoints
    \node[sgl,font=\scriptsize] at (2.15,-0.05) {$\eta_3$};
    \node[sgl,font=\scriptsize] at (2.85,0.9) {$\eta_4$};
    \node[lab] at (0.8,-1.65) {(e) $E=2C$};
  \end{scope}
\end{tikzpicture}
\caption{Essential loops in $\Sigma_z$, with $z_4=\infty$ not shown. (a)--(c): one loop for each of
the three partitions. (d): a loop with the same partition as in (a) but in a different homotopy
class. (e): two essential loops (blue) in the class $C$ of (a), so $E=2C$, and the loops
$\eta_1,\dots,\eta_4$ (red); $\eta_4$ separates $\infty$ from the other marked points.}
\label{fig:essential-loops}
\end{figure}
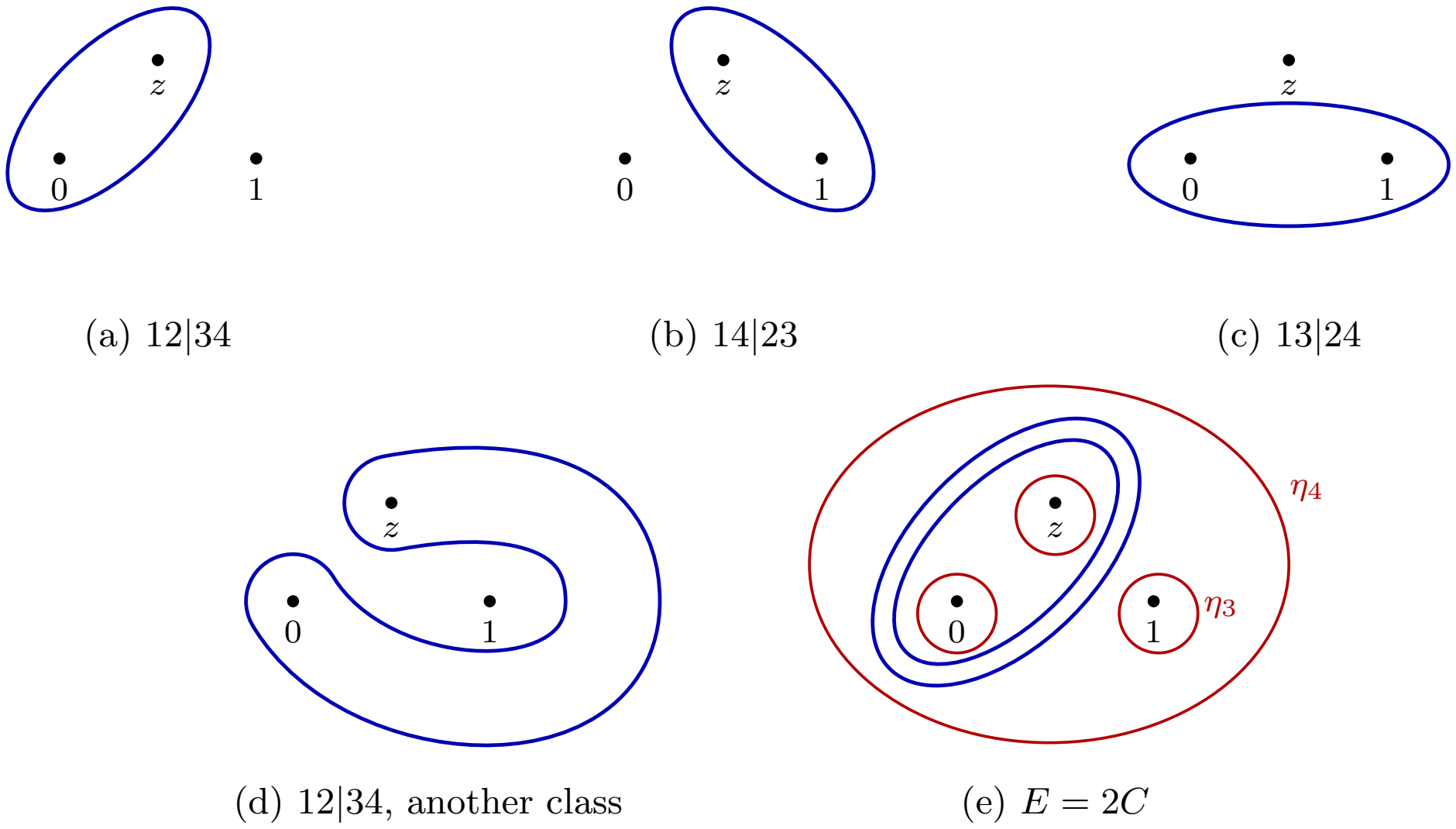

We normalize the marked points to $(z_1,z_2,z_3,z_4)=(0,z,1,\infty)$, where $z\in\mathbb C\setminus\{0,1\}$.
A simple loop in
$\Sigma_z=\widehat{\mathbb C}\setminus\{0,z,1,\infty\}$
is called essential if it is neither null-homotopic nor
homotopic to a loop surrounding a single puncture.
Equivalently, it separates the four marked points into two pairs; see Figure~\ref{fig:essential-loops}. We denote the set of essential loops by $\mathcal{L}_{\rm ess}$.
Let $\mathfrak C(z)$ denote the set of unoriented free homotopy
classes of essential simple loops in $\Sigma_z$. Let $\mathfrak C_s(z)$, $\mathfrak C_t(z)$ and $\mathfrak C_u(z)$ be the sets of
classes corresponding to the partitions $12|34$, $14|23$ and
$13|24$, respectively.
Given a sample of the nested CLE, let $E$ denote the multiset of free homotopy classes of its essential loops.
Since any two disjoint essential simple loops in $\Sigma_z$
are freely homotopic up to orientation, either
$E=\varnothing$ or $E=mC$ for a unique
$C\in\mathfrak C(z)$ and an integer $m\geq 1$,
where $mC$ denotes the multiset consisting of $m$ copies of $C$.

For $\underline{\Delta}=(\Delta_1,\Delta_2,\Delta_3,\Delta_4)$ and $(z_1,z_2,z_3,z_4)=(0,z,1,\infty)$, let
\begin{equation}\label{eq:intro:radii}
 W_{\underline{\Delta}}(z)=\prod_{i=1}^4\mathrm{CR}(\eta_i,z_i)^{-2\Delta_i}.
\end{equation}
For $C\in\mathfrak C(z)$ and $m\geq1$, we introduce
\begin{equation}\label{eq:intro:Z}
 Z_{m,C}(\underline{\Delta};z)=\mathbb E_\kappa\!\left[
       W_{\underline{\Delta}}(z)\mathbf1_{\{E=mC\}}\right],\qquad
 Z_\varnothing(\underline{\Delta};z)=\mathbb E_\kappa\!\left[
       W_{\underline{\Delta}}(z)\mathbf1_{\{E=\varnothing\}}\right].
\end{equation}
\subsection{The four-point function in a prescribed homotopy class}
\label{subsec:intro-fix-homotopy}
Our first result is a conformal bootstrap formula for
$Z_{m,C}$, which involves Virasoro conformal blocks
associated with a geometric pants decomposition of the four-punctured
sphere. 
For central charge $c>25$, the blocks on marked Riemann surfaces are constructed in~\cite{BGKRX} from the Ward identities; each block is
associated with a marked pants decomposition and a collection of
internal weights, one for each cutting curve. On the four-punctured
sphere, these blocks can be described explicitly.
Consider first the partition
$12|34$. The cover of $\mathbb C\setminus\{0,1\}$ parametrizing pairs
$(z,C)$ with $C\in\mathfrak C_s(z)$ is identified with
$\mathbb D^\times=\{q:0<|q|<1\}$ by the elliptic nome $q$
\begin{subequations}\label{eq:intro:nome}
\begin{gather}
    \mathbb H \ \xrightarrow{\ \tau\mapsto q=e^{\pi i\tau}\ }\ \mathbb D^\times
    \ \xrightarrow{\ q\mapsto z(q)\ }\ \mathbb C\setminus\{0,1\},
    \label{eq:covering-tower}\\
    q=e^{\pi i\tau},\qquad
    z(q)=\frac{\vartheta_2(q)^4}{\vartheta_3(q)^4},\qquad
    z(q)=16q+O(q^2)\quad(q\to0).
 \label{eq:q-germ}
\end{gather}
\end{subequations}
Here $\tau$ is the upper-half-plane coordinate on the universal cover
of the ordered four-point moduli space, chosen so that the direct
$12|34$ collision is the cusp at $i\infty$, and
$\vartheta_2(q)=2q^{1/4}\sum_{j\geq0}q^{j(j+1)}$ and
$\vartheta_3(q)=1+2\sum_{j\geq1}q^{j^2}$. Thus the pairs $(z,C)$ are in one-to-one correspondence with the points $q_C=q(z,C)\in\mathbb D^\times$. 
See Section~\ref{sec:blocks-prelim} for a more detailed discussion on this.

Let
\begin{equation}\label{eq:elliptic-block-expansion}
    \mathcal{H}^c(q;\Delta;\underline{\Delta})
    =1+\sum_{r=1}^{\infty}H_r^c(\Delta;\underline{\Delta})q^r
\end{equation}
be the normalized elliptic conformal block with central
charge $c$, internal weight $\Delta$, and external weights
$\underline{\Delta}=(\Delta_1,\Delta_2,\Delta_3,\Delta_4)$, whose coefficients
are determined by Zamolodchikov's recursion formula~\cite{Zamolodchikov1987} (see also~\cite[Appendix~A]{RS15}).
We define
\begin{equation}\label{eq:elliptic-block}
\begin{aligned}
    \mathcal F^c(q;\Delta;\underline{\Delta}):=(16q)^{\Delta-\frac{c-1}{24}}\Lambda_c(q;\underline{\Delta})\,\mathcal H^c(q;\Delta;\underline{\Delta}),
\end{aligned}
\end{equation}
where 
\begin{equation}\label{eq:elliptic-block-Lambda-factor}
    \Lambda_c(q;\underline{\Delta}) = z(q)^{\frac{c-1}{24}-\Delta_1-\Delta_2}
    \times(1-z(q))^{\frac{c-1}{24}-\Delta_2-\Delta_3}
    \times\vartheta_3(q)^{\frac{c-1}{2}-4\sum_{i=1}^4\Delta_i}.
\end{equation}
The power series \eqref{eq:elliptic-block-expansion} is analytic in $q\in\mathbb D$ for $\Delta\notin[(c-1)/24,\infty)$ by Lemma~\ref{lem:elliptic-bound}, but the prefactor in \eqref{eq:elliptic-block} may have monodromy around $q=0$.
The branches are chosen so that the powers are evaluated
using real logarithms for positive real $q$ near zero,
and are then analytically continued. 
We define the paired conformal block by 
\begin{equation}\label{eq:paired-block}
    \mathcal B_\Delta^c(q;\underline{\Delta})
    :=\mathcal F^c(q;\Delta;\underline{\Delta})
       \mathcal F^c(\bar q;\Delta;\underline{\Delta}).
\end{equation}
In the second factor, the continuation path is reflected. The monodromy factors of the two chiral
blocks around $q=0$ cancel, so that
$\mathcal B_\Delta^c(q;\underline{\Delta})$ is single-valued on
$\mathbb D^\times$.

We now recall the structure constants that enter our
four-point formula.
Consider a full-plane nested $\mathrm{CLE}_\kappa$ with
three marked points $w_1,w_2,w_3$. For $i=1,2,3$,
let $\eta_i$ be the outermost CLE loop separating $w_i$
from the other two marked points.
Following \cite[Lemma~8.2]{ACSW26}, we define the three-point
function by
\begin{equation}\label{eq:three-point-CLE}
    \mathbb E_\kappa\left[
        \prod_{i=1}^3\mathrm{CR}(\eta_i,w_i)^{-2\Delta_i}
    \right]
    =
    \mathrm C_3(\Delta_1,\Delta_2,\Delta_3)
\end{equation}
with
$(w_1,w_2,w_3)=(0,1,\infty)$.

Let $\eta$ be the outermost loop surrounding $0$ in
a nested $\mathrm{CLE}_\kappa$ on the unit disk.
Set
\begin{equation}\label{eq:nesting-transform}
    \mathrm{C}_1(\Delta):=\mathbb E_\kappa^{\mathbb D}
          \left[\mathrm{CR}(\eta,0)^{-2\Delta}\right].
\end{equation}
Write $\Delta(P)=P^2+\frac{c-1}{24}$. By \cite{SSW09}, we have for $\Re\Delta(P)<\frac12-\frac1\kappa-\frac{3\kappa}{64}$
\begin{equation}\label{eq:nesting-explicit}
    \mathrm{C}_1(\Delta(P))=
    \frac{-2\cos(\pi\beta^2)}{2\cos(2\pi\beta P)}.
\end{equation}
By the Markov property of CLE, successive ratios
of conformal radii have the same law as
$\mathrm{CR}(\eta,0)$ and are independent.

\begin{theorem}\label{thm:fixed-class}
Let $8/3<\kappa<4$,
$\Re \Delta_i<\frac12-\frac1\kappa-\frac{3\kappa}{64}$
for $1\leq i\leq4$,
$z\in\mathbb C\setminus\{0,1\}$, and $C\in\mathfrak C_s(z)$.
Then for every integer $m\geq1$ and every real
$\sigma<(c-1)/24$, we have
\begin{equation}\label{eq:fixed-class-formula}
\begin{aligned}
    Z_{m,C}(\underline{\Delta};z)
    =\frac{\mathrm C_1'(0)}{2\pi i}
    \int_{\sigma+i\mathbb R}
    &\frac{
    \mathrm C_3(\Delta_1,\Delta_2,\Delta)
    \mathrm C_3(\Delta_3,\Delta_4,\Delta)
    }{\mathrm R_2(\Delta)} \mathrm C_1(\Delta)^{m-1}
    \mathcal B_\Delta^c(q_C;\underline{\Delta})\,d\Delta.
\end{aligned}
\end{equation}
The contour is oriented upwards. Here $\mathrm R_2(\Delta)$ is the exponential moment of the electrical thickness for the SLE loop measure; see \eqref{eq:R2-def} and~\cite[Theorem~1.3]{ACSW24}.
\end{theorem}

For $C\in\mathfrak C_t(z)$, we have
\[
Z_{m,C}(\underline{\Delta};z)
=
Z_{m,J(C)}((\Delta_3,\Delta_2,\Delta_1,\Delta_4);1-z),
\]
where $J(w)=1-w$ and $J(C)\in\mathfrak C_s(1-z)$.
Similarly, for $C\in\mathfrak C_u(z)$, we have
\[
Z_{m,C}(\underline{\Delta};z)
=
|z|^{-4\Delta_2}
Z_{m,I(C)}((\Delta_4,\Delta_2,\Delta_3,\Delta_1);1/z),
\]
where $I(w)=1/w$ and $I(C)\in\mathfrak C_s(1/z)$.
Thus the formulas in the $t$- and $u$-channels follow
directly from Theorem~\ref{thm:fixed-class}.

\subsection{The zero-height sector and $c\leq 1$ Liouville theory}\label{sec:intro:zero-height}
Our second result is a formula for $Z_\varnothing$, which we obtain
from the zero-height sector defined as follows. Let $N$ be the number of essential
loops and $Q=\sum_{i=1}^N\varepsilon_i$, where $\varepsilon_i$ are
independent signs in $\{-1,1\}$ with equal probability. Define the
zero-height sector as
\begin{equation}\label{eq:intro:H0}
 \mathcal H_0(\underline{\Delta};z)=\mathbb E_{\kappa,\varepsilon}\Bigl[
       W_{\underline{\Delta}}(z) \Bigl(\frac 2n\Bigr)^{N}\mathbf1_{\{Q=0\}}\Bigr].
\end{equation}
On the event $\{N=m\}$,
$\mathbb P[Q=0\mid N]=2^{-m}\binom{m}{m/2}$ when $m$ is even and
zero when $m$ is odd. Hence
\begin{equation}\label{eq:intro:H0-series}
 Z_\varnothing(\underline{\Delta};z)=\mathcal H_0(\underline{\Delta};z)
 -\sum_{C\in\mathfrak C(z)}\sum_{j\geq1}\binom{2j}{j}n^{-2j}
 Z_{2j,C}(\underline{\Delta};z).
\end{equation}
Hence Theorem~\ref{thm:fixed-class} and Theorem~\ref{thm:zero-height}
below together give $Z_\varnothing$. For Theorem~\ref{thm:zero-height}, it is
more convenient to use conformal blocks in the coordinate $z$. Let
\[
f^c(z;\Delta;\underline{\Delta})
:=
z^{\Delta-\Delta_1-\Delta_2}
\left(1+\sum_{m=1}^{\infty}
a_m^c(\Delta;\underline{\Delta})z^m\right)
\]
be the standard Virasoro four-point conformal block
in the $s$-channel, with coefficients given by~\eqref{eq:z-block-gram}.
For $z\in\mathbb D\setminus\{0\}$, we define the paired
conformal block by
\[
\mathcal G_\Delta^c(z;\underline{\Delta})
:=
f^c(z;\Delta;\underline{\Delta})
f^c(\bar z;\Delta;\underline{\Delta}).
\]
Then $\mathcal G_\Delta^c$ is single-valued on
$\mathbb D\setminus\{0\}$, and $\mathcal G_\Delta^c(z;\underline{\Delta})=\mathcal B_\Delta^c(q_{C_0};\underline{\Delta})$, where $C_0$ is the homotopy class of the circle $\{w\in\mathbb{C}: |w|=\frac{1+|z|}{2}\}$.
\begin{theorem}\label{thm:zero-height}
Let $8/3<\kappa<4$,
$\operatorname{Re}\Delta_i<\frac12-\frac1\kappa-\frac{3\kappa}{64}$
for $1\leq i\leq4$, and
$z\in\mathbb D\setminus\{0\}$.
Then for every $\eta>0$, we have
\begin{equation}\label{eq:zero-height}
\mathcal H_0(\underline{\Delta};z)
=
\beta\,\mathrm C_1'(0)
\int_{\mathbb R+i\eta}
\frac{
\mathrm C_3(\Delta_1,\Delta_2,\Delta(P))
\mathrm C_3(\Delta_3,\Delta_4,\Delta(P))
}{
\mathrm R_2(\Delta(P))\mathrm C_1'(\Delta(P))
}
\mathcal G_{\Delta(P)}^c(z;\underline{\Delta})\,dP.
\end{equation}
The contour is oriented from left to right,
and the integral converges absolutely.
\end{theorem}
A direct computation shows that, after an explicit normalization of
the external fields, the right-hand side of \eqref{eq:zero-height} is the
bootstrap expansion of the four-point function of the $c\leq 1$ Liouville
theory of Ribault and Santachiara~\cite[Equations~(3.5) and~(3.9)]{RS15}. As a consequence, we obtain
the crossing symmetry of this expansion.

\begin{corollary}
\label{cor:crossing}
Under the assumptions on $\kappa$ and $\underline{\Delta}$
in Theorem~\ref{thm:zero-height}, let
$z\in\mathbb D\cap (1-\mathbb{D})$,
and set $\underline{\Delta}^{\,t}=(\Delta_3,\Delta_2,\Delta_1,\Delta_4)$.
Then for every $\eta>0$, we have
\begin{align}\label{eq:crossing symmetry}
&\int_{\mathbb R+i\eta}
\frac{
\mathrm C_3(\Delta_1,\Delta_2,\Delta(P))
\mathrm C_3(\Delta_3,\Delta_4,\Delta(P))
}{
\mathrm R_2(\Delta(P))\mathrm C_1'(\Delta(P))
}
\mathcal G_{\Delta(P)}^c(z;\underline{\Delta})\,dP
\\=&{}
\int_{\mathbb R+i\eta}
\frac{
\mathrm C_3(\Delta_3,\Delta_2,\Delta(P))
\mathrm C_3(\Delta_1,\Delta_4,\Delta(P))
}{
\mathrm R_2(\Delta(P))\mathrm C_1'(\Delta(P))
}
\mathcal G_{\Delta(P)}^c(1-z;\underline{\Delta}^{\,t})\,dP.\nonumber
\end{align}
\end{corollary}

\begin{proof}
By the conformal invariance of CLE and the covariance
of the conformal radii under the map $w\mapsto1-w$,
we have
\[
\mathcal H_0(\underline{\Delta};z)
=
\mathcal H_0(\underline{\Delta}^{\,t};1-z).
\]
Applying Theorem~\ref{thm:zero-height} to both sides
gives \eqref{eq:crossing symmetry}.
\end{proof}

Since $\mathcal H_0$ includes configurations without essential loops,
Theorem~\ref{thm:zero-height} cannot be obtained directly from the
conformal block transform (Theorem~\ref{thm:block-inversion}; see also \cite{CJSW26}). Instead, we give a CLE realization of
Ribault's limit \cite[Section~4]{Ribault20} from four-point functions with a
degenerate field to the $c\leq 1$ Liouville four-point function. For $\beta^2\notin\mathbb Q$ and positive integers $R,L$, let
$X_{R,L}=(L\beta^{-1}-R\beta)/2$, and let $\Delta_2=\Delta(X_{R,L})$ be the corresponding degenerate weight. 
For $i=1,3,4$, write $\Delta_i=\Delta(P_i)$.
Consider the observable
\[
    F_{R,L}(\underline{\Delta};z):=\mathbb E_\kappa\bigl[W_{\underline{\Delta}}(z)\,
    n^{-N}\tau_{P_j}(N)\bigr],
\]
where, for integers $m\geq0$,
\[
    \tau_{P}(m)=\frac{1}{RL}\sum_{u\in\{1-R,3-R,\dots,R-1\}}\
    \sum_{v\in\{1-L,3-L,\dots,L-1\}}
    \Bigl(2\cos\Bigl(2\pi\beta\Bigl(P+\frac{u\beta}{2}
    -\frac{v\beta^{-1}}{2}\Bigr)\Bigr)\Bigr)^m,
\]
and $z_j$ is the marked point on the same side of the essential loops
as $z$. When $N=0$, we set $\tau_{P_j}(N)=1$.
For $\Delta(X_{R,L})<0$, we show that $F_{R,L}$
satisfies the BPZ equations of order $RL$ at $z$ and equals a finite
sum of $RL$ conformal blocks. Along a sequence of $(R,L)$ with
$X_{R,L}\to X$, $F_{R,L}$ converges to $\mathcal H_0$, while the finite
sums converge to the integral in \eqref{eq:zero-height}.

\subsection{Relation between minimal models and CLE}\label{sec:intro:minimal}

We explain how $F_{R,L}$ arises as a limit of CLE four-point functions associated with the A-series minimal models through restricted solid-on-solid
(RSOS) height models~\cite{Pas87,Car07}.

\begin{figure}[ht]
\centering
\begin{tikzpicture}[loop/.style={blue!70!black,line width=1.4pt,line join=round}]
\fill[blue!12] (1.46,-0.84) -- (1.82,-1.05) -- (2.18,-0.84) -- (2.55,-1.05) -- (2.91,-0.84) -- (2.91,-0.42) -- (3.27,-0.21) -- (3.27,0.21) -- (2.91,0.42) -- (2.91,0.84) -- (2.55,1.05) -- (2.18,0.84) -- (1.82,1.05) -- (1.46,0.84) -- (1.46,0.42) -- (1.09,0.21) -- (1.09,-0.21) -- (1.46,-0.42) -- cycle;
\fill[blue!12] (-3.27,-0.21) -- (-2.91,-0.42) -- (-2.55,-0.21) -- (-2.18,-0.42) -- (-1.82,-0.21) -- (-1.82,0.21) -- (-2.18,0.42) -- (-2.55,0.21) -- (-2.91,0.42) -- (-3.27,0.21) -- cycle;
\fill[blue!30] (1.82,-0.21) -- (2.18,-0.42) -- (2.55,-0.21) -- (2.55,0.21) -- (2.18,0.42) -- (1.82,0.21) -- cycle;
\foreach \y in {-1.89,-0.63,0.63,1.89}
  \foreach \c in {-6.5,-5.5,...,6.5}
    \draw[gray!60,line width=0.3pt] (0.7275*\c,\y) +(30:0.42) -- +(90:0.42) -- +(150:0.42) -- +(210:0.42) -- +(270:0.42) -- +(330:0.42) -- cycle;
\foreach \y in {-1.26,0,1.26}
  \foreach \c in {-7,...,7}
    \draw[gray!60,line width=0.3pt] (0.7275*\c,\y) +(30:0.42) -- +(90:0.42) -- +(150:0.42) -- +(210:0.42) -- +(270:0.42) -- +(330:0.42) -- cycle;
\draw[loop] (1.46,-0.84) -- (1.82,-1.05) -- (2.18,-0.84) -- (2.55,-1.05) -- (2.91,-0.84) -- (2.91,-0.42) -- (3.27,-0.21) -- (3.27,0.21) -- (2.91,0.42) -- (2.91,0.84) -- (2.55,1.05) -- (2.18,0.84) -- (1.82,1.05) -- (1.46,0.84) -- (1.46,0.42) -- (1.09,0.21) -- (1.09,-0.21) -- (1.46,-0.42) -- cycle;
\draw[loop] (-3.27,-0.21) -- (-2.91,-0.42) -- (-2.55,-0.21) -- (-2.18,-0.42) -- (-1.82,-0.21) -- (-1.82,0.21) -- (-2.18,0.42) -- (-2.55,0.21) -- (-2.91,0.42) -- (-3.27,0.21) -- cycle;
\draw[loop] (1.82,-0.21) -- (2.18,-0.42) -- (2.55,-0.21) -- (2.55,0.21) -- (2.18,0.42) -- (1.82,0.21) -- cycle;
\foreach \x/\y/\h in {1.819/-0.630/2,2.546/-0.630/2,-2.910/0.000/2,-2.182/0.000/2,1.455/0.000/2,2.182/0.000/3,2.910/0.000/2,1.819/0.630/2,2.546/0.630/2}
  \node[font=\scriptsize] at (\x,\y) {$\h$};
\end{tikzpicture}
\caption{A height configuration of the RSOS model on the honeycomb
lattice. Unlabeled faces have height $1$. The edges separating faces of
different heights (bold) form disjoint loops.}
\label{fig:rsos}
\end{figure}
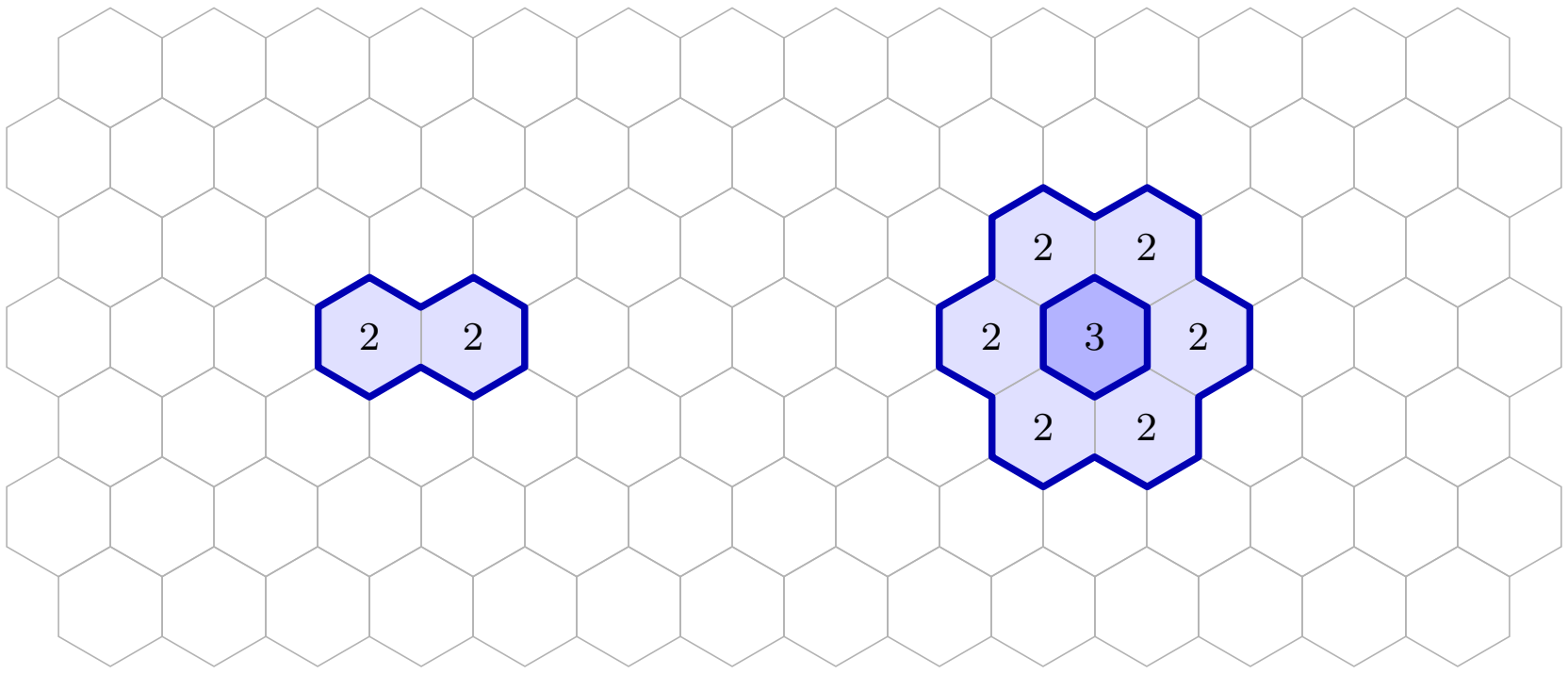

\paragraph{The RSOS four-point function.}
Fix coprime integers $p<q$ with $1<\beta^2=q/p<3/2$, and set
$\kappa=4/\beta^2$ and $n=-2\cos(\pi\beta^2)\in(0,2)$. For $\delta>0$,
consider the whole-plane honeycomb lattice of mesh size $\delta$. A
height configuration $\phi$ assigns to each face a height in
$\{1,\ldots,p-1\}$, with adjacent heights equal or differing by one.
The edges separating faces of different heights form interfaces
as in Figure~\ref{fig:rsos}. For $k=1,2,3$, let $N_k(a)$ be the
number of unordered sets of $k$ pairwise adjacent faces, all of height
$a$. With the dilute critical edge weight $x_c=(2+\sqrt{2-n})^{-1/2}$, the RSOS weight is
\[
 W_\delta(\phi)\ \propto\
 x_c^{\,\sum_{f\sim g}|\phi(f)-\phi(g)|}
 \prod_{a=1}^{p-1} S_a^{\,N_1(a)-N_2(a)+N_3(a)},
 \qquad
 S_a=\sqrt{\frac{2}{p}}\sin\!\left(\frac{\pi(q-p)a}{p}\right).
\]
We choose
$(S_a)$ so that $\sum_{a=1}^{p-1}S_a^2=1$ and $(S_a)$ is an
eigenvector of the adjacency matrix of $A_{p-1}$ with eigenvalue $n$.
Write $\mu_\delta^{\mathrm{RSOS}}$ for the corresponding formal height
measure.

Fix four distinct points $\boldsymbol z=(z_1,z_2,z_3,z_4)$ in
$\mathbb C$. For each $i$, choose a marked face tending to $z_i$ as
$\delta\to0$ and denote its height by $\phi_i$. Let $(r_i,s_i)$, with $1\le r_i<p$ and $1\le s_i<q$, be Kac labels such that $|r_i\beta^2-s_i|<\frac12$, and choose representatives satisfying 
\[
    \sum_{i=1}^4 r_i\in 2\mathbb Z,
    \qquad
    \sum_{i=1}^4 s_i\in 2\mathbb Z.
\]
Such representatives can always be chosen for a nonzero
A-series minimal-model four-point function.
Set
\[
 P_i=\frac{r_i\beta-s_i\beta^{-1}}{2},\qquad
 \Delta_i=\Delta(P_i),\qquad
 n_i=2\cos(2\pi\beta P_i),\qquad
 f_i(a)=\frac{\sin(2\pi\beta P_i a)}
              {\sin\!\bigl(\pi(\beta^2-1)a\bigr)}.
\]
The condition $|r_i\beta^2-s_i|<\frac12$ is equivalent to $|P_i|<\frac{1}{4\beta}$, that is, $\Delta_i<\frac12-\frac1\kappa-\frac{3\kappa}{64}$.
The Kac reflection
$(r,s)\mapsto(p-r,q-s)$ preserves the conformal
weight and the loop fugacity, but changes the sign
of the height insertion $f_{i}$.
The RSOS four-point function at mesh size $\delta$ is
\[
 S_\delta^{\mathrm{RSOS}}(\underline{\Delta};\boldsymbol z)
 =\int\prod_{i=1}^4 f_i(\phi_i)\,\mu_\delta^{\mathrm{RSOS}}(d\phi).
\]

For $\{j,k,\ell\}=\{1,3,4\}$, let $\mathcal A_j$ be the set of common
fusion labels of the first Kac coordinate in the channel
$2j|k\ell$. Explicitly,
\[
 \mathcal A_j=\mathcal F_p(r_2,r_j)\cap\mathcal F_p(r_k,r_\ell),
 \qquad
 \mathcal F_p(a,b)
 =\bigl\{|a-b|+1,\ |a-b|+3,\ldots,\min(a+b-1,\,2p-a-b-1)\bigr\}.
\]
The cardinality $K=|\mathcal A_j|$ is independent of $j$. We assume
$K>0$, since $S_\delta^{\mathrm{RSOS}}$ vanishes when there is no common
fusion label.

\paragraph{The corresponding CLE four-point function.}
After summing over the heights, the interfaces in
Figure~\ref{fig:rsos} have the critical $O(n)$ loop weight (see~\cite[Section~2.1]{Car07} for the dilute construction), proportional
to
\[
 x_c^{\,\#\{\text{occupied edges}\}}\,n^{\,\#\{\text{loops}\}}.
\]
As $\delta\to0$, the collection of loops is conjectured to
converge in law to nested whole-plane $\mathrm{CLE}_\kappa$. We now describe the
proposed continuum limit of the RSOS four-point function
$S_\delta^{\mathrm{RSOS}}(\underline{\Delta};\boldsymbol z)$.

Let $N_i$ count the loops separating $z_i$ from the other three marked points, and let $N$ be the
number of essential loops. Let $z_j$
be the marked point on the same side of the essential loops as $z_2$, and define
\[
 \widetilde\tau_j(N)
 =\sum_{a\in\mathcal A_j}
   \left[(-1)^{s_2+s_j-1}\,2\cos(\pi\beta^2a)\right]^N.
\]
When $N=0$, we set $\widetilde\tau_j(0)=K$. Summing over the
heights compatible with a given loop configuration, with the exterior
height $a$ averaged with weights $S_a^2$, gives the loop representation (cf.~\cite[Appendices~B and~C]{hgjs20})
\[
 S_\delta^{\mathrm{RSOS}}(\underline{\Delta};\boldsymbol z)
 =\mathbb E_{\delta}^{O(n)}
  \left[\prod_{i=1}^4\left(\frac{n_i}{n}\right)^{N_i}
        n^{-N}\widetilde\tau_j(N)\right],
\]
where $\mathbb E_\delta^{O(n)}$ is the expectation for this loop model.
The corresponding CLE four-point function is
\[
 S^{\mathrm{CLE}}(\underline{\Delta};\boldsymbol z)
 =\mathbb E_\kappa\!\left[
  W_{\underline{\Delta}}\,n^{-N}\widetilde\tau_j(N)\right].
\]

We now let the minimal model vary with $(R,L)$ fixed.
Let $p_m<q_m$ be coprime, with $p_m,q_m\to\infty$ and
\[
    \beta_m^2=\frac{q_m}{p_m}
    \longrightarrow
    \beta^2\in(1,3/2)\setminus\mathbb Q.
\]
Keep $(r_{2,m},s_{2,m})=(R,L)$. We choose the Kac labels $(r_{i,m},s_{i,m})$, $i=1,3,4$, with $K_m>0$ such that
\[
    P_{i,m}
    :=\frac{r_{i,m}\beta_m-s_{i,m}\beta_m^{-1}}2
    \longrightarrow P_i,
    \qquad i=1,3,4.
\]
Such a choice is possible because $\beta^2$ is irrational.
For generic $(P_1,P_3,P_4)$, each common fusion list $\mathcal A_{j,m}$ equals
\[
    r_{j,m}+\{1-R,3-R,\ldots,R-1\},
    \qquad j=1,3,4,
\]
for all sufficiently large $m$. 
Consequently, $K_m=R$, $\widetilde{\tau}_{j,m}(N)=R\,\tau_{P_{j,m}}(N)$, and
$S_m^{\mathrm{CLE}}/R$ equals $F_{R,L}$ at $\beta_m$.
By continuity in $\kappa$ and locally uniform moment bounds,
letting $m\to\infty$ gives
\begin{equation}\label{eq:minimal-model-fixed-label-limit}
    \lim_{m\to\infty}
    \frac{S_m^{\mathrm{CLE}}(\underline{\Delta}_m;z)}{R}
    =
    F_{R,L}(\underline{\Delta};z).
\end{equation}
In Section~\ref{sec:bpz}, we prove directly that $F_{R,L}(\underline{\Delta};z)$
satisfies the BPZ equations of order $RL$ at $z$ (Proposition~\ref{prop:sphere}).

\subsection{Outlooks}\label{sec:outlooks}

To keep the present paper accessible, we have focused on simple $\mathrm{CLE}_\kappa$ ($\kappa\in(8/3,4)$) with diagonal external insertions on the Riemann sphere. Below we record several direct extensions currently being developed in companion works (Items~1--7). We also outline several long term programs connecting CLE to important topics in mathematical physics (Items~8--10).

\begin{enumerate}

\item \textbf{CLE for $\kappa\in[4,8)$.}

Our approach via the BPZ equations also applies to the nonsimple CLE regime, extending our results to $\kappa\in(4,8)$. In particular, the case $\kappa=6$ yields the four-point function of critical percolation. The case $\kappa=4$ can be treated by taking the limit $\kappa\to4$.

\item \textbf{Analyticity of Virasoro conformal blocks.}

For $c>25$, the forthcoming work \cite{GRSSW} establishes the
convergence and analyticity of four-point sphere conformal blocks
 and one-point torus conformal blocks.
In a separate paper \cite{VBlocks}, the authors will study
the analyticity of Virasoro conformal blocks at arbitrary central
charge on Riemann surfaces of any genus, for any choice of cutting
curves. That work will include proofs of the uniform estimates
in Lemmas~\ref{lem:elliptic-bound} and~\ref{lem:dual-elliptic-bound}.
\item \textbf{Non-diagonal external fields.}

This paper treats diagonal external fields. Roughly speaking, a non-diagonal field corresponds to
$2r$ loop segments emanating from the insertion point, with $r\in\frac12\mathbb Z_{>0}$. For example,
$r=1$ corresponds to a loop passing through the point, and the case of three points on the same CLE
loop was solved in~\cite[Theorem~1.6]{ACSW26}; see also~\cite{ACJ26} for more general three-point functions.
We aim to use CLE to construct and compute four-point functions with non-diagonal insertions, for
which a conformal block expansion was proposed in~\cite{RJS26,CJJRSSWZ26}.

   \item \textbf{Mapping class group and conformal bootstrap for loop models.}
   
   In forthcoming work~\cite{CJSWZ-GSF}, we will establish the equivalence between
our four-point formula and the discrete conformal
block expansion of loop models in~\cite{RJS26,CJJRSSWZ26}, where the
coefficients $g_{r,\sigma}$ are expressed in terms of periodic
Temperley--Lieb projectors.
The key idea is to relate the Temperley--Lieb diagrammatics to
finite-dimensional representations of the skein algebra, which
also acts on Virasoro conformal blocks via Verlinde loop operators~\cite{Gai14}.
Through the duality between conformal blocks at complementary
central charges $c$ and $26-c$, we can use the mapping class
group representation at $26-c>25$ to compute the coefficients
$g_{r,\sigma}$ at $c<1$. We also aim to derive the
mapping class group representation of $c<1$ conformal blocks from complementary block inversion and study its relation to skein algebra and Temperley--Lieb algebra representations.
\item  \textbf{CLE and Coulomb gas integrals}. The four-point formula also predicts a Coulomb gas representation
for a special choice of loop weights. Set $a=1-\beta^2$ and charges $q_i=-a-2\beta P_i$, and assign each loop enclosing a set $S$ of marked
points the weight $2\cos\bigl(\pi(a+\sum_{i\in S}q_i)\bigr)$.
Suppose that $\sum_{i=1}^4 q_i-2m=-2a$ for a nonnegative integer $m$.
For generic charges $(q_i)$ satisfying this condition, the non-diagonal
coefficients $g_{r,s}$ vanish and precisely $m+1$ diagonal blocks survive in
the $s$-channel~\cite{DF85}. 
    \item \textbf{ADE minimal models and CLE.} 

    Section~\ref{sec:intro:minimal} relates CLE observables to A-series minimal models for a range of conformal weights. The identification of their four-point functions can be established either through the BPZ equations or through the exact CLE four-point formulas. Using the relation between RSOS height models and loop models, we plan to systematically study the connection between CLE (especially non-diagonal observables) and ADE minimal models. In particular, we aim to give a geometric realization of the analytic continuation of CLE correlation functions beyond their domain of convergence, covering the entire Kac table.

 \item \textbf{CLE on higher-genus surfaces.}
      
      We plan to construct CLE on general Riemann surfaces
and study its correlation functions and the distribution
of the homotopy classes of its loops.
We aim to extend our methods based on BPZ equations
and conformal block inversion to higher-genus surfaces.
This naturally leads to connections with skein theory,
higher-genus Temperley--Lieb algebras, and representations
of mapping class groups.
We also plan to explore the relation between CLE
partition functions on moduli spaces, Mirzakhani's
recursion for Weil--Petersson volumes~\cite{Mir07}, and more general
topological recursion~\cite{EO07}.

    \item \textbf{SLE/LQG approach for non-critical string theory.}
    
    The relation between minimal models and CLE in this paper makes SLE/LQG techniques available for minimal string theory~\cite{SS05}, which is related to the matrix model description of non-critical string theory.

    \item \textbf{Virasoro--Wick rotation and Virasoro TQFT.} 
    
    Virasoro TQFT originates from the work of Verlinde and
Teschner on the relation between Virasoro conformal
blocks and quantum Teichm\"uller theory
\cite{V90,T03,T07}.
It was further developed as a framework for
three-dimensional quantum gravity in \cite{CEZ2023}.
For mathematical developments related to its
three-dimensional invariants and their semiclassical
asymptotics, see
\cite{TV14,LMSWY25a,LMSWY25b,LMSWY26}.
We plan to extend the complementary block inversion to
arbitrary Riemann surfaces and use it to give a rigorous
construction of the inner product on spacelike Virasoro
conformal blocks proposed in \cite{CEZ2023}.
Combined with the CLE realization of $c\leq1$
Liouville theory, this would place Virasoro TQFT within
random geometry.
In particular, we aim to study its partition functions
and their semiclassical limits using SLE/LQG techniques.

\item \textbf{Logarithmic CFT.}
In the conformal bootstrap for loop models based on periodic Temperley--Lieb symmetry~\cite{CJJRSSWZ26}, logarithmic conformal blocks naturally arise~\cite{Nivesvivat-Ribault,Rib23}. A natural problem is to formulate these logarithmic structures within the framework of vertex operator algebras (VOAs), and to determine whether they are governed by an underlying (non-semisimple) modular tensor category. Extending such a correspondence beyond loop models could shed light on logarithmic CFTs more generally.
    
\end{enumerate}

\noindent{\bf Acknowledgements.}

S. Jin, X. Sun and B. Wu thank G. Baverez for helpful discussions, especially for his suggestion to use welding CFT to study the SLE bootstrap.
G. Cai, S. Jin, X. Sun and B. Wu are supported by National Key R\&D Program of China (No.\ 2023YFA1010700) and the National Natural Science Foundation of China Grant (No. 12526204). Z. Zhuang is funded by the ERC SPRaPaF and the Swiss FNS.

\vspace{5mm}

\noindent{\bf AI Disclosure.}

The derivation of the BPZ equations benefited from discussions with AI. More precisely, prior to using AI in this project, the authors had already identified the precise condition on the loop weights under which the BPZ equations were expected to hold, and had recognized that the methods developed by Guillaume Baverez and Antoine Jego provided a natural approach to proving these equations. In exploring the significance of this condition, AI drew the authors' attention to a possible connection with the Gram matrix. The authors subsequently developed this observation into the precise mathematical statement of Proposition~\ref{prop:sew} and established its proof with the assistance of AI. 

All arguments of this paper were figured out by early November 2026. The main results were announced in our joint letter with Jacobsen, Roux, and Saleur~\cite{CJJRSSWZ26} on December 8, 2026. We used AI to speed up the writing.

\section{Four-point Virasoro conformal blocks and complementary block transform}
\label{sec:block-inversion}

In this section we recall the precise definition of $z$- and $q$-expansions of four-point Virasoro conformal blocks on the Riemann sphere as introduced in Section~\ref{subsec:intro-fix-homotopy}, and establish a transform formula involving complementary Virasoro blocks (Theorem~\ref{thm:block-inversion}), which generalizes the block transform in \cite{CJSW26}.

We write
\[
\underline{\Delta}^\vee := (1-\Delta_1,1-\Delta_2,1-\Delta_3,1-\Delta_4).
\]

\subsection{Four-point conformal blocks and the marked cover}
\label{sec:blocks-prelim}
\paragraph{The $z$-expansion.}
Fix a central charge $c\in\mathbb C$, external weights $\underline{\Delta}=(\Delta_1,\Delta_2,\Delta_3,\Delta_4)$, and an internal conformal weight $\Delta\in\mathbb C$ which is not a degenerate weight.
For $c<1$ as in \eqref{eq:def-central-charge}, the degenerate weights are $\Delta_{r,s}=\frac14(r\beta-s\beta^{-1})^2+\frac{c-1}{24}$ with integers $r,s\ge1$. 
They satisfy $\Delta_{r,s}\ge(c-1)/24$, so every $\Delta$ with $\Re \Delta<(c-1)/24$ is non-degenerate. 

Let $\mathcal V_{c,\Delta}$ be the Verma module of central charge $c$ and highest weight $\Delta$, with highest-weight vector $v_\Delta$ normalized by $\langle v_\Delta,v_\Delta\rangle=1$ for the contravariant Shapovalov form. 
For a partition $I=(i_1\ge\cdots\ge i_r)$ of $n\ge 0$, write $|I|=n$ and $L_{-I}v_\Delta=L_{-i_1}\cdots L_{-i_r}v_\Delta$, and let $\mathsf G_n(\Delta)=\bigl(\langle L_{-I}v_\Delta,L_{-J}v_\Delta\rangle\bigr)_{|I|=|J|=n}$ be the level-$n$ Virasoro Gram matrix. 
Define the OPE column vector $V_n(\Delta;u,v)$ indexed by partitions $I=(i_1\ge\cdots\ge i_r)$ of $n$ via
\begin{equation}\label{eq:ope-vector-entry}
V_I(\Delta;u,v):=\prod_{k=1}^r\Bigl(\Delta+i_k u-v+\sum_{\ell>k} i_\ell\Bigr),
\end{equation}
with $V_\varnothing(\Delta;u,v)=1$.

For $|z|<1$, the $s$-channel conformal block is
\begin{equation}\label{eq:z-block-def}
    f^c(z;\Delta;\underline{\Delta})
    =z^{\Delta-\Delta_1-\Delta_2}\left(1+\sum_{n=1}^\infty a_n^c(\Delta;\underline{\Delta})\,z^n\right),
\end{equation}
where
\begin{equation}\label{eq:z-block-gram}
    a_n^c(\Delta;\underline{\Delta})
    = V_n(\Delta;\Delta_2,\Delta_1)^{\mathsf T}\, \mathsf G_n(\Delta)^{-1}\,V_n(\Delta;\Delta_3,\Delta_4),
    \qquad a_0^c(\Delta;\underline{\Delta})=1,
\end{equation}
with $\mathsf T$ denoting the transpose.

\paragraph{The $q$-expansion.}
For $c<1$ be as in \eqref{eq:def-central-charge} and $\Delta\in\mathbb C\setminus[(c-1)/24,\infty)$, the power series $1+\sum_{n\ge1}a_n^c(\Delta;\underline{\Delta})z^n$ in \eqref{eq:z-block-def} converges locally uniformly on $\mathbb D$ by Lemma~\ref{lem:elliptic-bound} below.
The same holds for the complementary central charge $26-c$ and internal weight $1-\Delta$ whenever $\Re\Delta<1+(c-1)/24$, by Lemma~\ref{lem:dual-elliptic-bound} below. 
However, its analytic continuation may have poles and branch points at $z=1$ and $z=\infty$.
Given a pair $(z,C)$ any loop $\eta$ in the class $C$, we analytically continue the power series $1+\sum_{n=1}^\infty a_n^c(\Delta;\underline{\Delta})z^n$ along any path from $0$ to $z$ not crossing $\eta$.
Since this is holomorphic around $z=0$, and the branch points $1$ and $\infty$ are in the outside of $\eta$, the continuation of the series depend only on the homotopy class $C$ of $\eta$.

Recall the covering map from \eqref{eq:intro:nome}
\[
    \mathbb D^\times \to \mathbb C\setminus\{0,1\},\qquad q \mapsto z(q).
\]
Equivalently, consider the universal covering $\mathbb H\to\mathbb C\setminus\{0,1\}$, $\tau\mapsto z(\tau)$, normalized so that a small counterclockwise loop around $z=0$ lifts near $i\infty$ to a path from $\tau$ to $\tau+2$.
The elliptic nome $q=e^{\pi i\tau}$ identifies the quotient $\mathbb H/\langle\tau\mapsto\tau+2\rangle$ with $\mathbb D^\times$, and the universal covering map descends to $q\mapsto z(q)$.
For any Jordan loop $\eta$ representing the homotopy class $C$, the direct inverse branch $q(z)=z/16+O(z^2)$ near $z=0$ continues along any path inside $\eta$ from $0$ to $z$ and takes the value $q(z,C)$ at the endpoint.
This gives the bijection
\[
    \{(z,C) : z\in\mathbb C\setminus\{0,1\},\; C\in\mathfrak C_s(z)\} \;\longleftrightarrow\; \mathbb D^\times,
    \qquad (z,C)\longleftrightarrow q_C=q(z,C).
\]

In the $q$-coordinate, \eqref{eq:elliptic-block} and \eqref{eq:elliptic-block-Lambda-factor} give the analytic continuation of the conformal block \eqref{eq:z-block-def} from $0<|z|<1$ along paths in $\mathbb D^\times$.
For $|z|<1$ and the direct branch $q=q(z)$ near $z=0$, we have
\[
    \mathcal F^c(q;\Delta;\underline{\Delta})=f^c(z;\Delta;\underline{\Delta})
    =(16q)^{\Delta-\Delta_1-\Delta_2}\bigl(1+O(q)\bigr)\qquad(q\to0),
\]
where we use real logarithms for $0<z<1$ and continue the powers along the chosen path.
Comparing the two expansions determines the coefficients of $\mathcal H^c(q;\Delta;\underline{\Delta})$ in \eqref{eq:elliptic-block-expansion} uniquely.
\par\vspace{\baselineskip}

From now on, we fix $8/3<\kappa<4$ and $0<c<1$ as parametrized in \eqref{eq:def-central-charge}. We state the analytic input needed from the forthcoming work~\cite{VBlocks}. For the block transform argument in Section~\ref{sec:fixed-class-proof} we may fix $\kappa$.
We will also require uniform estimate in $\kappa$ when passing from irrational $\beta^2$ to rational $\beta^2$ in Section~\ref{sec:H0:limit}.

\begin{lemma}[\cite{VBlocks}]\label{lem:elliptic-bound}
For every compact $K_\kappa\subset(8/3,4)$, every $\eta_0>0$, every $R\in(0,1)$ and every compact $K_{\mathrm{ext}}\subset\mathbb C^4$,
\begin{equation}\label{eq:elliptic-bound}
\sup_{\substack{\kappa\in K_\kappa,\ \Im P\ge\eta_0\\
\underline{\Delta}\in K_{\mathrm{ext}}}}
\sum_{n=0}^\infty R^n
\bigl|H_n^c(\Delta(P);\underline{\Delta})\bigr|<\infty.
\end{equation}
\end{lemma}
For fixed $\kappa$, the coefficients are holomorphic away from the Kac weights. Thus \eqref{eq:elliptic-bound} gives normal convergence on compact subsets of
\[
(\mathbb C\setminus[(c-1)/24,\infty))\times\mathbb D\times\mathbb C^4
\]
in the variables $(\Delta,q,\underline{\Delta})$, so $\mathcal H^c$ is holomorphic there. In particular the bound holds uniformly on each half-plane $\Re\Delta\le\sigma_0<(c-1)/24$, since the root $P$ with $\Im P>0$ satisfies
$(\Im P)^2=(\Re P)^2+(c-1)/24-\Re\Delta\ge(c-1)/24-\sigma_0$.

The direct branch $q(z)$ is holomorphic on $\mathbb D$. For $\Delta\notin[(c-1)/24,\infty)$ we have
\[
    \mathcal F^c(q(z);\Delta;\underline{\Delta})=f^c(z;\Delta;\underline{\Delta})
    \qquad (0<|z|<1).
\]
Indeed, after removing $z^{\Delta-\Delta_1-\Delta_2}$, the left-hand side is holomorphic on $\mathbb D$ with Taylor series given by \eqref{eq:z-block-def}. The continuation of this series from $0$ to $z$ inside $\eta$ depends only on the homotopy class $C$, since the continued nome is $q(z,C)$ and the leading power has been removed. For the full block we use real logarithms on $0<z<1$ and continue the powers along the chosen path. The same argument applies at central charge $26-c$ in the range of Lemma~\ref{lem:dual-elliptic-bound}.

\subsection{Complementary Virasoro block transform on $\mathbb D^\times$}
\label{sec:block-inversion-thm}

We now derive the finite-level orthogonality between the elliptic blocks of complementary central charges $c$ and $26-c$ and prove the block inversion theorem on $\mathbb D^\times$.

\begin{lemma}\label{lem:elliptic-orthog}
For every integer $A\ge 0$, the following identities of elliptic block coefficients hold if the internal weights appeared in the identities are non-degenerate
\begin{align}
\sum_{m=0}^A H_m^c(s;\underline{\Delta})\,H_{A-m}^{26-c}(t;\underline{\Delta}^\vee)
&=\delta_{A0} \qquad\text{whenever } s+t=1-A, \label{eq:elliptic-orthog-1}\\
\sum_{m=0}^A H_m^c(u-m;\underline{\Delta})\,H_{A-m}^{26-c}(1-u+m;\underline{\Delta}^\vee)
&=\delta_{A0} \qquad\text{for all } u\in\mathbb C. \label{eq:elliptic-orthog-2}
\end{align}
\end{lemma}

\begin{proof}
Fix generic $s,t$ with $s+t=1-A$.
In our notation, the finite-level identity of \cite[eq.~(10)]{CJSW26} reads
\[
    \sum_{m=0}^A a_m^c(s;\underline{\Delta})\,a_{A-m}^{26-c}(t;\underline{\Delta}^\vee)=\delta_{A0}.
\]
Equivalently,
\[
    \Res_{z=0} f^c(z;s;\underline{\Delta})\,f^{26-c}(z;t;\underline{\Delta}^\vee)\,dz=\delta_{A0}.
\]
By Jacobi's identity for theta functions, the factors in \eqref{eq:elliptic-block-Lambda-factor} satisfy
\begin{equation}\label{eq:jacobi-cancel}
    \Lambda_c(q;\underline{\Delta})\,\Lambda_{26-c}(q;\underline{\Delta}^\vee)
    =\frac{1}{z(q)(1-z(q))\vartheta_3(q)^4}
    =\frac{1}{qz'(q)}.
\end{equation}
Since $z(q)=16q+O(q^2)$, the substitution $z=z(q)$ preserves the residue at the origin.
Using \eqref{eq:elliptic-block} and \eqref{eq:jacobi-cancel}, we obtain
\[
\begin{aligned}
    \delta_{A0}
    &=\Res_{q=0}\mathcal F^c(q;s;\underline{\Delta})\,\mathcal F^{26-c}(q;t;\underline{\Delta}^\vee)\,z'(q)\,dq\\
    &=\Res_{q=0}(16q)^{-A}\mathcal H^c(q;s;\underline{\Delta})\,\mathcal H^{26-c}(q;t;\underline{\Delta}^\vee)\,\frac{dq}{q}\\
    &=16^{-A}\sum_{m=0}^A H_m^c(s;\underline{\Delta})\,H_{A-m}^{26-c}(t;\underline{\Delta}^\vee).
\end{aligned}
\]
Multiplying by $16^A$ gives \eqref{eq:elliptic-orthog-1}.

For \eqref{eq:elliptic-orthog-2}, we follow the triangular matrix argument leading to \cite[eq.~(13)]{CJSW26}.
Define upper unitriangular matrices $U,V$ by
\[
    U_{rk}:=H_{k-r}^c(u-k;\underline{\Delta}), \qquad
    V_{rk}:=H_{k-r}^{26-c}(1-u+r;\underline{\Delta}^\vee) \qquad (0\le r\le k).
\]
Taking $A=k-r$, $s=u-k$ and $t=1-u+r$ in \eqref{eq:elliptic-orthog-1} gives $(VU)_{rk}=\delta_{rk}$.
Thus $UV=VU=I$, and its $(0,A)$ entry gives \eqref{eq:elliptic-orthog-2}.
\end{proof}

We need the following analytic estimates on the coefficients in order to derive the block transform from the finite-level-coefficient identity.

\begin{lemma}[\cite{VBlocks}]\label{lem:dual-elliptic-bound}
For every $\sigma_0<1+(c-1)/24$, every $\rho\in(0,1)$, and every compact subset $K_{\mathrm{ext}}\subset\mathbb C^4$,
\begin{equation}\label{eq:dual-elliptic-bound}
\sum_{n=0}^\infty \rho^n \sup_{\substack{\Re \Delta\le\sigma_0\\ \underline{\Delta}\in K_{\mathrm{ext}}}}
\bigl|H_n^{26-c}(1-\Delta;\underline{\Delta}^\vee)\bigr| < \infty.
\end{equation}
In particular, $\mathcal H^{26-c}(q;1-\Delta;\underline{\Delta}^\vee)$ is holomorphic in $(\Delta,q,\underline{\Delta})$ on $\{\Re \Delta<1+(c-1)/24\}\times\mathbb D\times\mathbb C^4$ and bounded uniformly on $\{\Re \Delta\le\sigma_0\}\times\{|q|\le\rho\}\times K_{\mathrm{ext}}$.
\end{lemma}

We now state and prove the complementary Virasoro block transform on $\mathbb D^\times$. Throughout, $d^2q=d(\Re q)\,d(\Im q)$ denotes the Euclidean area measure.
As in \cite{CJSW26}, the formula below follows formally from the finite-level identities in Lemma~\ref{lem:elliptic-orthog}.
We use the estimates in Lemmas~\ref{lem:elliptic-bound} and~\ref{lem:dual-elliptic-bound} to give the rigorous proof.

\begin{theorem}\label{thm:block-inversion}
Fix $\kappa\in(8/3,4)$, $\underline{\Delta}\in\mathbb C^4$, and $\sigma<(c-1)/24$. For each $j\in\mathbb Z$, let $\mathcal C_j$ be the upward vertical contour $\Re \Delta=\sigma+\min(j,0)$. For every $\varphi\in C_c^\infty(\mathbb D^\times)$, and for $\Delta\in\mathbb C$, $j\in\mathbb Z$ such that $\max(\Re \Delta,\Re(\Delta-j))<(c-1)/24$, define
\begin{equation}\label{eq:block-transform-fwd}
\widehat\varphi_j(\Delta)
:=\int_{\mathbb D^\times} \varphi(q)\,\mathcal F^{26-c}(q;1-\Delta;\underline{\Delta}^\vee)\,
\mathcal F^{26-c}(\bar q;1-\Delta+j;\underline{\Delta}^\vee)\,|z'(q)|^2\,d^2q.
\end{equation}
Then we have for $q\in\mathbb D^\times$
\begin{equation}\label{eq:block-transform-inv}
\varphi(q)
=\frac{1}{2\pi^2 i}\sum_{j\in\mathbb Z}\int_{\mathcal C_j}
\widehat\varphi_j(\Delta)\,\mathcal F^c(q;\Delta;\underline{\Delta})\,
\mathcal F^c(\bar q;\Delta-j;\underline{\Delta})\,d\Delta,
\end{equation}
where the right-hand-side should be understood as the following resummation:
\[
(16|q|)^{\frac{1-c}{12}}\Lambda_c(q;\underline{\Delta})\Lambda_c(\bar q;\underline{\Delta})\lim_{N\to\infty}\sum_{J=-N}^{N} I_J(q)
\]
with 
\[
I_J(q):=\frac{1}{2\pi^2 i}
\sum_{\substack{j\in\mathbb Z,\ m,n\ge 0\\ j+m-n=J}}
\int_{\mathcal C_j}\widehat\varphi_j(\Delta)\,16^{2\Delta-j}q^{\Delta+m}\bar q^{\Delta-j+n}
H_m^c(\Delta;\underline{\Delta})\,H_n^c(\Delta-j;\underline{\Delta})\,d\Delta.
\]
\end{theorem}

\begin{remark}\label{rem:fiber-transform}
Using the bijection $(z,C)\leftrightarrow q_C\in\mathbb D^\times$, we write $\varphi(z,C)=\varphi(q(z,C))$. Then the forward transform \eqref{eq:block-transform-fwd} is equivalent to
\[
\widehat\varphi_j(\Delta)
=\int_{\mathbb C\setminus\{0,1\}}\sum_{C\in\mathfrak C_s(z)}
\varphi(z,C)\,\mathcal F^{26-c}(q(z,C);1-\Delta;\underline{\Delta}^\vee)\,
\mathcal F^{26-c}(\overline{q(z,C)};1-\Delta+j;\underline{\Delta}^\vee)\,d^2z.
\]
\end{remark}

\begin{proof}[Proof of Theorem~\ref{thm:block-inversion}]
For simplicity, we write $a_c(q;\underline{\Delta}):=(16q)^{\frac{1-c}{24}}\Lambda_c(q;\underline{\Delta})$, using the same branches as for the conformal blocks. Then by \eqref{eq:elliptic-block} and \eqref{eq:jacobi-cancel}, the blocks can be written as
\begin{equation}\label{eq:normalized-factorization}
\begin{aligned}
\mathcal F^c(q;\Delta;\underline{\Delta})
&=(16q)^\Delta a_c(q;\underline{\Delta})\,\mathcal H^c(q;\Delta;\underline{\Delta}),\\
\mathcal F^{26-c}(w;1-\Delta;\underline{\Delta}^\vee)
&=\frac{(16w)^{-\Delta}}{w z'(w)a_c(w;\underline{\Delta})}\,\mathcal H^{26-c}(w;1-\Delta;\underline{\Delta}^\vee).
\end{aligned}
\end{equation}
Define
\[
\widetilde\varphi(w):=\frac{\varphi(w)}{a_c(w;\underline{\Delta})a_c(\bar w;\underline{\Delta})}.
\]
We use conjugate paths for $w$ and $\bar w$, so $a_c(w;\underline{\Delta})a_c(\bar w;\underline{\Delta})=|a_c(w;\underline{\Delta})|^2$ for real external weights.
The denominator is single-valued and nonvanishing on $\mathbb D^\times$, so $\widetilde\varphi\in C_c^\infty(\mathbb D^\times)$.
Substituting \eqref{eq:normalized-factorization} into \eqref{eq:block-transform-fwd} cancels the factors of $16$ and $|z'(w)|^2$, reducing \eqref{eq:block-transform-inv} to showing that
\begin{equation}\label{eq:normalized-inversion}
\widetilde\varphi(q)
=\frac{1}{2\pi^2 i}\sum_{j\in\mathbb Z}\int_{\mathcal C_j}
\widetilde M_j(\Delta)\,q^\Delta\bar q^{\Delta-j} \mathcal H^c(q;\Delta;\underline{\Delta}) \mathcal H^c(\bar q;\Delta-j;\underline{\Delta})\,d\Delta,
\end{equation}
where
\[
\widetilde M_j(\Delta)
:=\int_{\mathbb D^\times} \widetilde\varphi(w)\,w^{-\Delta}\bar w^{-\Delta+j}
\mathcal H^{26-c}(w;1-\Delta;\underline{\Delta}^\vee) \mathcal H^{26-c}(\bar w;1-\Delta+j;\underline{\Delta}^\vee)\,\frac{d^2w}{|w|^2}.
\]
In particular, $\widetilde M_j(\Delta)=16^{2\Delta-j}\widehat\varphi_j(\Delta)$.
Suppose $\supp\widetilde\varphi\subset\{r_0\le|w|\le r_1\}\subset\mathbb D^\times$ and restrict the output to a compact annulus $\{r_0'\le|q|\le r_2\}\subset\mathbb D^\times$. Expand both pairs of normalized elliptic blocks into power series in $q,\bar q$ (levels $m,n\ge 0$) and $w,\bar w$ (levels $a,b\ge 0$). The output power is $q^{\Delta+m}\bar q^{\Delta-j+n}$, so introducing the shifted Mellin variable and output angular mode
\[
u := \Delta+m, \qquad J := j+m-n,
\]
and total levels $A:=m+a$, $B:=n+b$, the spatial kernel becomes $(q/w)^u(\bar q/\bar w)^{u-J}w^A\bar w^B$.

Fix an output angular Fourier mode $J\in\mathbb Z$. Integrating by parts $N$ times in the logarithmic radial variable $\log|w|$ against $\widetilde\varphi\in C_c^\infty(\mathbb D^\times)$ gains a decay factor $(1+|\Im u|)^{-N}$ at only polynomial cost in $(m,n,a,b)$. Note that on the original contour $\mathcal C_j$ we have
\[
\Re \Delta=\sigma+\min(j,0)\le\sigma, \qquad
\Re(\Delta-j)=\sigma-\max(j,0)\le\sigma,
\]
so $\Re u=\sigma+\min(m,J+n)\ge\sigma+\min(0,J)$. Fix $R\in(\max(r_1,r_2),1)$. By Lemmas~\ref{lem:elliptic-bound} and~\ref{lem:dual-elliptic-bound}, on the original contours the $(m,n,a,b)$-term with $j=J-m+n$ is bounded (up to a constant depending on $J,r_0,r_1,r_0',r_2$ and polynomial factors in the levels) by
\[
R^{-m-n-a-b}\,r_1^{|j|+a+b}\,r_2^{\max(0,m+n-|j|)}.
\]
Since $m+n-|j|\ge -|J|$, taking $R$ sufficiently close to $1$ ensures geometric summability over all $m,n,a,b\ge 0$, and two radial integrations by parts make the $\Im u$-integral absolutely convergent.

We may therefore evaluate the $J$-th angular mode by summing first at fixed finite total levels $(A,B)$ and then shifting each $u$-contour leftward from $\Re u=\sigma+\min(m,J+n)$ to the common contour $\mathcal C_J:\Re u=\sigma+\min(J,0)$. Throughout the strip between these two lines, both $u-m$ and $u-J-n$ remain in the pole-free half-plane $\Re(\cdot)\le\sigma<(c-1)/24$, and radial integration by parts justifies the shift by Cauchy's theorem. After the shift, the bound on the common contour $\mathcal C_J$ becomes a constant times $(r_1/R)^{m+n+a+b}$ (times polynomial factors in the levels and $(1+|\Im u|)^{-2}$), which is again absolutely summable and integrable. Collecting all terms with given $(A,B)$ on $\mathcal C_J$ gives the finite coefficient
\[
\begin{aligned}
&\left(\sum_{m=0}^A H_m^c(u-m;\underline{\Delta})\,H_{A-m}^{26-c}(1-u+m;\underline{\Delta}^\vee)\right)\\
&\qquad{}\times \left(\sum_{n=0}^B H_n^c(u-J-n;\underline{\Delta})\,H_{B-n}^{26-c}(1-u+J+n;\underline{\Delta}^\vee)\right)=\delta_{A0}\delta_{B0},
\end{aligned}
\]
by \eqref{eq:elliptic-orthog-2} applied separately in the two chiral sectors.

Thus only $A=B=0$ survives. Writing $q=re^{i\theta}$, $w=\rho e^{i\phi}$, and $u=\sigma+\min(J,0)+i\omega$ on $\mathcal C_J$ (with $du=i\,d\omega$), the $J$-th angular mode of the right-hand side of \eqref{eq:normalized-inversion} reduces to
\[
\frac{1}{2\pi^2}\int_{\mathbb R}\int_0^\infty\int_0^{2\pi}
\widetilde\varphi(\rho e^{i\phi})\,(r/\rho)^{2(\sigma+\min(J,0))-J+2i\omega}e^{iJ(\theta-\phi)}\,
d\phi\,\frac{d\rho}{\rho}\,d\omega.
\]
Angular Fourier projection supplies $2\pi$ times the $J$-th mode $\widetilde\varphi_J(\rho)$, and radial Fourier inversion in $\log\rho$ with conjugate frequency $2\omega$ supplies $\pi\,\widetilde\varphi_J(r)$, canceling the prefactor $\frac{1}{2\pi^2}$. Summing over $J\in\mathbb Z$ recovers $\widetilde\varphi(q)$ pointwise.
\end{proof}

In Section~\ref{sec:fixed-class-proof} we will apply block inversion to a family of positive finite measures supported strictly inside the disk $\{0<|w|\le r_1<1\}$ (whose support reaches $w=0$ but stays bounded away from $|w|=1$). The following weak measure version extends Theorem~\ref{thm:block-inversion} directly to that setting.

\begin{proposition}\label{prop:measure-inversion}
Fix $\sigma<(c-1)/24$, $\underline{\Delta}\in\mathbb C^4$. Let $\mu$ be a locally finite complex Radon measure on $\mathbb D^\times$ supported in $\{0<|w|\le r\}$ for some $0<r<1$ and satisfying
\[
    \int_{\mathbb D^\times}|w|^\varepsilon\,d|\mu|(w)<\infty
    \qquad\text{for every }\varepsilon>0.
\]
For $\Delta\in\mathbb C$, $j\in\mathbb Z$ such that $\max(\Re \Delta,\Re(\Delta-j))<(c-1)/24$, define
\begin{equation}\label{eq:measure-transform-fwd}
M_j(\Delta)
:=\int_{\mathbb D^\times} w^{-\Delta}\bar w^{-\Delta+j}\,
\mathcal H^{26-c}(w;1-\Delta;\underline{\Delta}^\vee)\,
\mathcal H^{26-c}(\bar w;1-\Delta+j;\underline{\Delta}^\vee)\,\mu(dw).
\end{equation}
Then we have
\begin{equation}\label{eq:measure-transform-inv}
\mu(dq)
=\frac{d^2q}{|q|^2}\,\frac{1}{2\pi^2 i}\sum_{j\in\mathbb Z}\int_{\mathcal C_j}
M_j(\Delta)\,q^\Delta\bar q^{\Delta-j}\,\mathcal H^c(q;\Delta;\underline{\Delta})\,\mathcal H^c(\bar q;\Delta-j;\underline{\Delta})\,d\Delta,
\end{equation}
where the summation and integral in the right-hand-side should be understood as the resummation explained in Theorem~\ref{thm:block-inversion}.
\end{proposition}

\begin{proof}
The integral in \eqref{eq:measure-transform-fwd} converges absolutely by Lemma~\ref{lem:dual-elliptic-bound}, since $j-2\Re\Delta>0$. Test \eqref{eq:measure-transform-inv} against $\psi(q)=\chi(\log|q|)e^{-iJ\arg q}$, with $\chi\in C_c^\infty((-\infty,0))$ and $J\in\mathbb Z$. Expand the four elliptic blocks as in the proof of Theorem~\ref{thm:block-inversion}, with output levels $m,n$, input levels $a,b$, $A=m+a$, $B=n+b$ and $u=\Delta+m$. Angular integration selects $j+m-n=J$. We integrate by parts twice in $\log|q|$ against $\chi$.

Choose $\max(r_1,\sup_{q\in\supp\psi}|q|)<r_1'<R<1$. On the original and shifted contours the absolute values of the input powers are, respectively,
\[
 |w|^{-2\sigma+|j|+a+b}
 \qquad\text{and}\qquad
 |w|^{-2\sigma+|J|+A+B}.
\]
On the original contour the output modulus is $|q|^{2\sigma+m+n-|j|}$, with $m+n-|j|\ge-|J|$. On the shifted contour it is $|q|^{2\sigma-|J|}$. As in the proof of Theorem~\ref{thm:block-inversion}, the tested terms on both contours are therefore bounded, up to a polynomial in the levels, by
\[
 C_{\psi,R}\,(1+|\Im u|)^{-2}
 (r_1'/R)^{m+n+a+b}|w|^{-2\sigma}.
\]
Since $-2\sigma>0$, the moment assumption makes this bound integrable against $d(\Im u)\,d|\mu|(w)$, and the geometric factor ensures summability over the levels. The same bound holds throughout the intervening strip by interpolation of the moduli of the powers. This justifies the contour shifts and regrouping. By \eqref{eq:elliptic-orthog-2} only $A=B=0$ remains. Fourier inversion in $\log|q|$ then gives $\int\psi\,d\mu$.

For a general test function $\psi\in C_c^\infty(\mathbb D^\times)$, the sum over $|J|\le N$ therefore pairs $\mu$ with the corresponding angular Fourier partial sum of $\psi$. These partial sums converge to $\psi$ in $C_c^\infty(\mathbb D^\times)$, which proves \eqref{eq:measure-transform-inv}.
\end{proof}

\section{The fixed-homotopy four-point function}
\label{sec:fixed-class-proof}

We prove Theorem~\ref{thm:fixed-class}.
Fix an integer $m\ge1$.
For $q\in\mathbb D^\times$ write $Z_m(q)=Z_{m,C(q)}(\underline{\Delta};z(q))$, where $C(q)\in\mathfrak C_s(z(q))$ is the class corresponding to $q$ (its loops separate $\{0,z(q)\}$ from $\{1,\infty\}$).
We first take $\Delta_i<0$ real and extend the result to $\Re \Delta_i<\Delta_*:=\Delta(1/(4\beta))=\frac12-\frac1\kappa-\frac{3\kappa}{64}$ at the end.

On the event $\{E=mC\}$, we cut the sphere along the outermost essential loop around $0$.
This gives two disks, one containing $0,z$ and the other containing $1,\infty$; they contain $m-1$ and $0$ loops surrounding both of their marked points, respectively.
Conversely, we can first take the two disks, each with two marked points and a CLE configuration on it, and then glue them together through the welding measure, or equivalently, the SLE loop shape measure. This recovers $z$ and the homotopy class $C$, hence $q$.

The proof has three steps.
We first establish the gluing identity (Proposition~\ref{prop:gluing-tested}, which writes $Z_m$ as an integral of the two disk CLE observables against a measure-valued kernel $\mu_{x,y}$. 
The kernel $\mu_{x,y}$ is defined by the welding measure, and we use the welding CFT introduced by Baverez and Jego \cite{BJ25} to compute its integral transform against conformal blocks of central charge $26-c$ (Proposition~\ref{prop:Jxy-continuous}).
We then combine this with the disk two-point transform of \cite{CJSW26} and the block transform formula of Section~\ref{sec:block-inversion} to finish the proof.

This strategy is an extension of the Liouville quantum gravity (LQG) coupling approach in \cite{ACSW26,CJSW26}, with the conformal welding of two LQG surfaces replaced by the welding induced by the SLE loop shape measure.
In the LQG approach, one can conformally weld two independent CLE-decorated quantum disks, each with two bulk marked points, along their boundaries according to quantum length, and get a CLE-decorated four-pointed quantum sphere. The partition function of these quantum surfaces are governed by Liouville CFT, which is exactly solvable \cite{KRV20,gkrv-bootstrap,GRW26}.
This leads to the following gluing identity 
\begin{equation}\label{eq:heur-weld-pf}
 \begin{aligned}
 &\int_0^\infty\ell\,d\ell
 \left(\int_0^1 A_L(x)L_{12}(\ell;x)\,dx\right)
 \left(\int_0^1 A_R(y)L_{43}(\ell;y)\,dy\right)\\
 &\qquad=\int_{\mathbb C\setminus\{0,1\}}
 \sum_{C\in\mathfrak C_s(z)} Z_{m,C}(\underline{\Delta};z)\,
 L_{\rm sph}(z)\,d^2z.
 \end{aligned}
\end{equation}
Here $A_L$ and $A_R$ are CLE disk 2-point functions introduced below, whose formulas are known from \cite{JSW26,CJSW26}, $L_{12}$ and $L_{43}$ are Liouville disk 2-point functions with boundary length $\ell$, and $L_{\rm sph}$ is the Liouville sphere 4-point function.
However, this equation alone is not sufficient to solve the CLE 4-point function $Z_{m,C}(\underline{\Delta};z)$.

A key observation is that, the welding homeomorphism which identifies the boundaries of two quantum disks can be described by the SLE loop shape measure \cite{loopwelding,BJ25}.
We can thus forget the Liouville fields in the bulk and retain only the information of the boundary gluing. 
We therefore glue two CLE-decorated Euclidean disks directly using the welding measure.

The advantage of this formulation is that it allows us to insert more general test functions $\Phi(q(z,C))$ into the gluing identity (see Proposition~\ref{prop:gluing-tested}) while retaining exact solvability from the welding CFT of \cite{BJ25}.
Recall that the conformal bootstrap formula for $L_{\mathrm{sph}}$ involves an integral of products of chiral and anti-chiral conformal blocks with equal internal weights.
Using the welding CFT of central charge, we can take the test function $\Phi$ in Proposition~\ref{prop:gluing-tested} to be a product of two conformal blocks of central charge $26-c$ whose internal weights may differ by any integer, and still evaluate the resulting integral explicitly.
This additional flexibility enables us to recover the individual partition functions $Z_{m,C}(\underline{\Delta};z)$ via the block inversion formula of Section 2.

\subsection{Preliminaries on welding CFT}
\label{sec:welding-preliminaries}

In this section, we recall the welding CFT developed in \cite{BJ25}. See also \cite{Baverez-note} for an introduction.

\paragraph{The SLE loop shape measure.}
Let $\nu$ be the $\mathrm{SLE}_\kappa$ loop measure on $\widehat{\mathbb C}$ restricted to loops separating $0$ from $\infty$.
For a Jordan loop $\eta$ sampled from $\nu$, denote by $\operatorname{int}(\eta)$ and $\operatorname{ext}(\eta)$ the two components of $\widehat{\mathbb C} \setminus \eta$ containing $0$ and $\infty$, respectively.
They can be uniformized by conformal maps
\[ e^tf: \mathbb D \to \operatorname{int}(\eta), \qquad e^{t+K}g: \mathbb D_{\operatorname{ext}}=\widehat{\mathbb C}\setminus\overline{\mathbb D} \to \operatorname{ext}(\eta), \]
where
\[
 t\in\mathbb R,\qquad f(0)=0,\quad f'(0)=1,\qquad
 g(\infty)=\infty,\quad \lim_{w\to\infty}g(w)/w=1,
\]
and $K\ge0$ is the electrical thickness, which is determined by $f$.

By scaling invariance of the $\mathrm{SLE}_\kappa$ loop measure, $\nu$ factorizes as \cite{BJ24,ACSW24}
\begin{equation}\label{eq:SLE-loop-shape-factorization}
 \nu(d\eta)=\frac{dt}{\sqrt\pi}\,\nu^\#(df),\qquad \eta=e^tf(\mathbb S^1),
\end{equation}
where $\nu^\#$ is the $\mathrm{SLE}_\kappa$ loop shape measure, a rotation-invariant probability measure on the normalized maps $f$.
Write $\mathbb E^\#$ for expectation under $\nu^\#$.

Following Baverez and Jego \cite{BJ25}, we introduce an independent uniform rotation $e^{i\alpha}$ with $\alpha\in[0,2\pi)$ and define the probability measure \[d\tilde\nu:=d\nu^\#\otimes \frac{d\alpha}{2\pi}.\]
By conformal removability of $\mathrm{SLE}_\kappa$ loops \cite{jones-smirnov-removability,schramm-sle}, the pair $(f,\alpha)$ and the welding homeomorphism $\varphi=e^{-i\alpha}(e^K g)^{-1}\circ f$ of $\mathbb S^1$ are in one-to-one correspondence, $\tilde\nu$-almost surely.
We write $F(\varphi)$ and $F(f,\alpha)$ interchangeably.

Write $\tilde f_0(v)=1/g(1/v)$, and write its conjugation by the rotation $w\mapsto e^{i\alpha}w$ as
\begin{equation}\label{eq:welding-maps}
 \tilde f_\alpha(v):=\frac{e^{i\alpha}}{g(e^{i\alpha}/v)}
 =e^{i\alpha}\tilde f_0(e^{-i\alpha}v),\qquad
 \tilde f_\alpha(0)=0,\quad \tilde f_\alpha'(0)=1.
\end{equation}
Since $f$ determines the normalized exterior map $g$, $\tilde f_\alpha$ is a function of $(f,\alpha)$.

\paragraph{The gluing defined by $(f,\alpha)$.}
Consider two copies of $\mathbb D$, possibly decorated with marked points and CLE configurations.
Each pair $(f,\alpha)$ defines a gluing of the two disks along their boundaries.
The map $f$ determines the normalized Jordan loop $\eta=f(\mathbb S^1)$ and maps the first disk onto $\operatorname{int}(\eta)$.
The second disk is mapped onto $\operatorname{ext}(\eta)$ by
\[
 v\mapsto \frac{e^{K+i\alpha}}{\tilde f_\alpha(v)}
 =\frac{e^K}{\tilde f_0(e^{-i\alpha}v)}.
\]
Equivalently, we first rotate the second disk by $-\alpha$ and then apply $v\mapsto e^K/\tilde f_0(v)$.
See the left and middle panels of the Figure~\ref{fig:cle-gluing}.
We identify boundary points of the two disks with the same image under the two maps, which defines the welding homeomorphism $\varphi:\mathbb S^1\to\mathbb S^1$.

\paragraph{The Hilbert space.}
Let $\mathcal H=L^2(e^{2K}d\tilde\nu)$ with inner product
\[
 \langle F,G\rangle_{\mathcal H}
 =\int F(f,\alpha)\,\overline{G(f,\alpha)}\,e^{2K}\,d\tilde\nu(f,\alpha).
\]

\paragraph{The Virasoro algebra.}
The two families of Virasoro operators arise from composing the welding homeomorphism $\varphi$ on the right and on the left.
For $j\in\mathbb Z$, write $\mathrm{v}_j=-z^{j+1}\partial_z=i e^{ij\theta}\partial_\theta$ on $\mathbb S^1$, so that $\overline{\mathrm{v}_j}=-\mathrm{v}_{-j}$.
For sufficiently small $t\in\mathbb C$, the vector field $t\mathrm{v}_j-\bar t\,\mathrm{v}_{-j}$ is real and generates a one-parameter family of homeomorphisms $\sigma_t^{(j)}=\exp(t\mathrm{v}_j-\bar t\,\mathrm{v}_{-j})$ of $\mathbb S^1$.
Define the right and left Lie derivatives of a complex-valued function $F$ by
\begin{equation}\label{eq:definition-Lie-derivative}
 \begin{aligned}
 F(\varphi\circ\sigma_t^{(j)})&=F(\varphi)+t\,\mathcal R_j F(\varphi)+\bar t\,\overline{\mathcal R}_j F(\varphi)+o(|t|),\\
 F(\sigma_t^{(j)}\circ\varphi)&=F(\varphi)+t\,\mathcal L_j F(\varphi)+\bar t\,\overline{\mathcal L}_j F(\varphi)+o(|t|).
 \end{aligned}
\end{equation}
Since $\sigma_t^{(j)}=\sigma_{-\bar t}^{(-j)}$, we have $\overline{\mathcal R}_j=-\mathcal R_{-j}$ and $\overline{\mathcal L}_j=-\mathcal L_{-j}$, and in particular $\mathcal R_j(\overline F)=-\overline{\mathcal R_{-j}F}$ and $\mathcal L_j(\overline F)=-\overline{\mathcal L_{-j}F}$.
Adding the Schwarzian corrections gives the right and left Virasoro operators
\begin{equation}\label{eq:welding-virasoro}
 \begin{aligned}
 R_j&=-\mathcal R_j+
  \frac{26-c}{12}\Res_{z=0}z^{j+1}\mathcal S f(z)\,dz,\\
 L_j&=-\mathcal L_{-j}+
  \frac{26-c}{12}\Res_{z=0}z^{j+1}\mathcal S\tilde f_\alpha(z)\,dz,
 \end{aligned}
\end{equation}
where $\mathcal S$ denotes the Schwarzian derivative.
To specify the domains of the operators, write
\begin{equation}\label{eq:fg-taylor}
 \zeta=e^{K+i\alpha}, \qquad f(z)=z\left(1+\sum_{n\ge1}a_nz^n\right),\qquad
 \tilde f_\alpha(z)=z\left(1+\sum_{n\ge1}b_n z^n\right).
\end{equation}
Let $\mathcal P$ be the span of the functions $\zeta^{-H}P(a_1,\ldots,a_N,b_1,\ldots,b_N)$, where $H\ge1$ is an integer and $P$ is a polynomial.
Let $\mathcal D$ be the span of polynomials in $\zeta^{\pm1},a_n,b_n$ and their conjugates multiplied by $\chi(K)e^{ir\alpha}$, with $\chi\in C_c^\infty(\mathbb R)$ and $r\in\mathbb Z$.

For $n\ge0$ and $0\le j\le n$, define $A_{nj}=\Res_{z=0}z^{1-n}f'(z)^2f(z)^{j-2}\,dz$.
A direct computation gives: for $n\ge0$
\begin{equation}\label{eq:fc-variations}
 \begin{gathered}
 -\mathcal R_{-n}f=z^{1-n}f'-\sum_{j=0}^n A_{nj} f^{1-j},\qquad
 -\mathcal R_{-n} \zeta=-A_{n0}\zeta,\\
 -\mathcal R_{-n}\tilde f_\alpha=\sum_{j=1}^n A_{nj}\zeta^{-j}\tilde f_\alpha^{j+1},
 \end{gathered}
\end{equation}
and for $n>0$, 
\begin{equation}\label{eq:positive-mode-variations}
  -\mathcal R_n f = z^{n+1} f', \qquad -\mathcal R_n \zeta = -\mathcal R_n \tilde f_\alpha = 0.
\end{equation}
Similarly for the left operators.

\begin{lemma}[Virasoro algebra and adjoint relations]\label{lem:welding-virasoro}
The operators in \eqref{eq:welding-virasoro} preserve $\mathcal D$ and $\mathcal P$ and satisfy the Virasoro commutation relations of central charge $26-c$: for all $m,n\in\mathbb Z$,
\begin{equation}\label{eq:welding-commutation}
 \begin{aligned}\relax
 [R_m,R_n]&=(m-n)R_{m+n}+\frac{26-c}{12}(m^3-m)\delta_{m+n,0}\,\mathrm{Id},\\
 [L_m,L_n]&=(m-n)L_{m+n}+\frac{26-c}{12}(m^3-m)\delta_{m+n,0}\,\mathrm{Id},\\
 [L_m,R_n]&=0.
 \end{aligned}
\end{equation}
For $F,G$ in $\mathcal D$ or $\mathcal P$ and $j\in\mathbb Z$,
\begin{equation}\label{eq:welding-adjoint}
 \langle L_j F,G\rangle_{\mathcal H}=\langle F,L_{-j}G\rangle_{\mathcal H},
 \qquad
 \langle R_j F,G\rangle_{\mathcal H}=\langle F,R_{-j}G\rangle_{\mathcal H}.
\end{equation}
\end{lemma}
The Virasoro commutation relations \eqref{eq:welding-commutation} follows from a direct computation, and the adjoint relations \eqref{eq:welding-adjoint} is built in \cite{BJ25} based on an integration-by-parts formula. We omit the proof here.

\paragraph{Highest-weight modules.}
For each integer $H\ge1$, define the \emph{primary state} of weights $(H,H)$ by
\[
 \Psi_H(f,\alpha)=\zeta^{-H}.
\]
By \eqref{eq:fc-variations}, \eqref{eq:positive-mode-variations} and their counterparts for the left action, we have
\[
 L_0\Psi_H=R_0\Psi_H=H\Psi_H,\qquad L_n\Psi_H=R_n\Psi_H=0\quad(n>0).
\]
For partitions $I=(i_1,\ldots,i_d)$ and $J=(j_1,\ldots,j_e)$, the corresponding \emph{descendant} is
\[
 L_{-I}R_{-J}\Psi_H
 =L_{-i_1}\cdots L_{-i_d}R_{-j_1}\cdots R_{-j_e}\Psi_H.
\]
By the commutation relations \eqref{eq:welding-commutation}, this descendant has left and right weights $H+|I|$ and $H+|J|$, respectively.
These descendants span the highest-weight module generated by $\Psi_H$ under the two commuting Virasoro actions.
We denote its closure in $\mathcal H$ by
\begin{equation}\label{eq:highest-weight-module}
  \mathcal M_H := \overline{\operatorname{span}\{L_{-I}R_{-J}\Psi_H : I,J\text{ partitions}\}}^{\,\mathcal H}.
\end{equation}

\paragraph{The holomorphic subspace and spectral decomposition.}
We call $\mathcal H_{\mathrm{hol}}:=\overline{\mathcal P}^{\,\mathcal H}$ the \emph{holomorphic subspace} of $\mathcal H$.
Since both actions preserve $\mathcal P$ by Lemma~\ref{lem:welding-virasoro}, each $\mathcal M_H$ lies in $\mathcal H_{\mathrm{hol}}$.

The squared norm of $\Psi_H$ is an exponential moment of $K$:
\begin{equation}\label{eq:highest-norm}
 \|\Psi_H\|_{\mathcal H}^2=\langle\Psi_H,\Psi_H\rangle_{\mathcal H}=\mathbb E^\#[e^{2(1-H)K}]=\mathrm R_2(1-H),
\end{equation}
where, by \cite[Theorem~1.3]{ACSW24},
\begin{equation}\label{eq:R2-def}
 \mathrm R_2(\Delta):=\mathbb E^\#[e^{2\Delta K}]
 =\frac{\sin(\pi(1-\kappa/4))}{\pi(1-\kappa/4)}
  \frac{\pi\sqrt{(1-\kappa/4)^2+\kappa \Delta}}{\sin\!\left(\pi\sqrt{(1-\kappa/4)^2+\kappa \Delta}\right)},
 \qquad \Re \Delta\le0.
\end{equation}
For $H\ne H'$, we have $\langle\Psi_H,\Psi_{H'}\rangle_{\mathcal H}=0$, since $\alpha$ is independent of $f$ and $e^{i(H'-H)\alpha}$ has mean zero.

Let $\mathsf G_n(H)$ be the level-$n$ Gram matrix of the Verma module $\mathcal V_H=\mathcal V_{26-c,H}$ from Section~\ref{sec:blocks-prelim}.
For partitions $I,J$, write the normalized Shapovalov pairing as
\begin{equation}\label{eq:welding-gram-entry}
 \mathsf G_{I,J}(H)=\langle L_{-I}v_H,L_{-J}v_H\rangle_{\mathcal V_H},\qquad
 \mathsf G_{\varnothing,\varnothing}(H)=1.
\end{equation}
This is the $(I,J)$ entry of $\mathsf G_n(H)$ if $|I|=|J|=n$ and zero if $|I|\ne|J|$.
The commutation and adjoint relations \eqref{eq:welding-commutation} and \eqref{eq:welding-adjoint} give the descendant pairings
\begin{equation}\label{eq:double-gram}
 \big\langle L_{-I}R_{-J}\Psi_H,L_{-I'}R_{-J'}\Psi_{H'}\big\rangle_{\mathcal H}
 =\mathbf1_{\{H=H'\}}\,\mathrm R_2(1-H)\,\mathsf G_{I,I'}(H)\,\mathsf G_{J,J'}(H).
\end{equation}

For integers $r,t\ge1$, let $\mathcal P_{r,t}$ be the joint eigenspace of $(L_0,R_0)$ in $\mathcal P$ with eigenvalues $(r,t)$.

\begin{proposition}[Spectral decomposition of the holomorphic subspace]\label{prop:holomorphic-spectrum}
We have the orthogonal decomposition
\[
 \mathcal H_{\mathrm{hol}} = \bigoplus_{H=1}^\infty\mathcal M_H = \bigoplus_{r,t=1}^\infty\mathcal P_{r,t} = \bigoplus_{H,r,t=1}^\infty \mathcal M_H \cap \mathcal P_{r,t},
\]
and for any $H,r,t\ge1$
\begin{equation}\label{eq:descendant-basis-level}
  \{L_{-I}R_{-J}\Psi_H : \, H+|I|=r,\ H+|J|=t\}
\end{equation}
forms a basis of $\mathcal M_H \cap \mathcal P_{r,t}$.
\end{proposition}

\begin{proof}
\emph{Linear independence of the descendants.}
For different $(H,r,t)$, the vectors in \eqref{eq:descendant-basis-level} are orthogonal by \eqref{eq:double-gram}.

For fixed $(H,r,t)$, the pairing matrix of the vectors is given by \eqref{eq:double-gram}.
The factor $\mathrm R_2(1-H)$ is positive by \eqref{eq:highest-norm}, and Shapovalov forms $G_{r-H}(H)$ and $G_{t-H}(H)$ are invertible.
Indeed, at central charge $26-c=1+6(\beta+\beta^{-1})^2$, degenerate weights at which the Shapovalov forms might be singular are those in the Kac table
\[
 \left\{ H_{(m,n)}=\frac{(\beta+\beta^{-1})^2-(m\beta+n\beta^{-1})^2}{4}\le0:\, m,n\ge1 \right\},
\]
whereas here $H\ge1$. 
Thus, the vectors in \eqref{eq:descendant-basis-level} are linearly independent.

\smallskip
\noindent\emph{Completeness.}
For a partition $I=(i_1,\ldots,i_d)$, define $b^I:=\prod_{j=1}^d b_{i_j}$ and define $a^I$ similarly.
Consider the two families
\begin{gather}
 \{L_{-I}R_{-J}\Psi_H : H\ge1,\ H+|I|=r,\ H+|J|=t\}, \label{eq:descendant-basis} \\
 \{\zeta^{-H'}b^{I'}a^{J'} : H'\ge1,\ H'+|I'|=r,\ H'+|J'|=t\}. \label{eq:monomial-basis}
\end{gather}
By the Virasoro commutation relations \eqref{eq:welding-commutation}, and by \eqref{eq:fc-variations} with $n=0$ and its left counterpart, these two families are both contained in $\mathcal P_{r,t}$.
The first family is linearly independent in $\mathcal P_{r,t}$.
Since the monomials span $\mathcal P$ and distinct joint eigenspaces are mutually orthogonal by \eqref{eq:welding-adjoint}, the second family spans $\mathcal P_{r,t}$.
Since the two families have the same size, both are bases of $\mathcal P_{r,t}$.
Thus the descendants span $\mathcal P$, which is dense in $\mathcal H_{\mathrm{hol}}$ by definition.
This proves completeness.
\end{proof}

\subsection{Gluing two marked disks}
\label{sec:step1-gluing}

\paragraph{The CLE-decorated disks.}
Let $D$ be a simply connected domain and let $u,v\in D$ be two distinct marked points.
For a nested $\mathrm{CLE}_\kappa$ in $D$, let $N_{\rm com}$ be the number of loops surrounding both $u$ and $v$, and let $\eta_u$ (resp.\ $\eta_v$) be the outermost loop surrounding $u$ but not $v$ (resp.\ $v$ but not $u$).
For integers $r\ge0$ define the two-point function by
\begin{equation}\label{eq:disk-A-def}
  A_{a,b}^{(r)}(D;u,v) = \mathbb E_\kappa^D\!\left[ \mathbf1_{\{N_{\rm com}=r\}}\, \mathrm{CR}(\eta_u,u)^{-2a} \mathrm{CR}(\eta_v,v)^{-2b} \right].
\end{equation}
The factor $\mathrm{CR}(\eta_u,u)^{-2a}$ corresponds to a matter insertion of conformal weight $a$ at $u$.
Choose $x\in(0,1)$ and a conformal map $f:\mathbb D\to D$ such that $f(0)=u$ and $f(\sqrt x)=v$.
By conformal invariance of $\mathrm{CLE}_\kappa$ and conformal covariance of the conformal radius, we have
\begin{equation}\label{eq:disk-A-covariance}
  A_{a,b}^{(r)}(D;u,v) = |f'(0)|^{-2a}|f'(\sqrt x)|^{-2b}\,A_{a,b}^{(r)}(\mathbb D;0,\sqrt x).
\end{equation}
We abbreviate
\begin{equation}\label{eq:disk-profiles}
  A_L(x)=A_{\Delta_1,\Delta_2}^{(m-1)}(\mathbb D;0,\sqrt x),\qquad
  A_R(y)=A_{\Delta_4,\Delta_3}^{(0)}(\mathbb D;0,\sqrt y).
\end{equation}

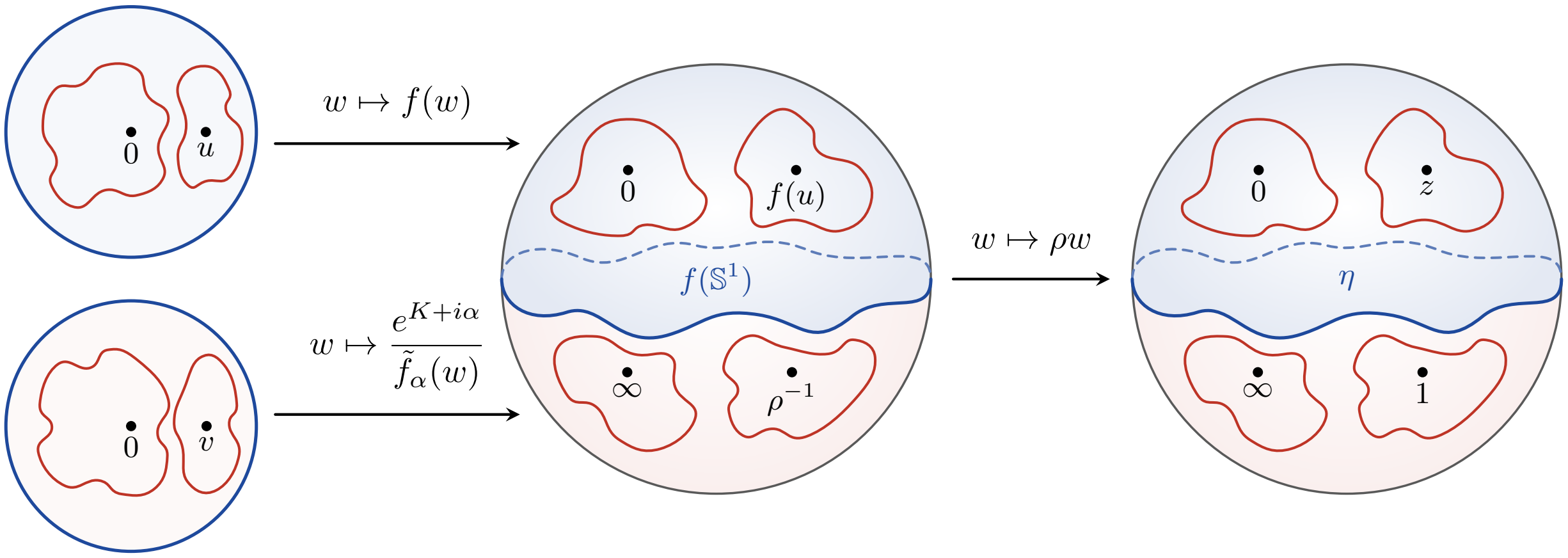
\begin{figure}[!ht]
\centering
\definecolor{weldblue}{RGB}{30,73,156}
\definecolor{clered}{RGB}{190,52,38}
\begin{tikzpicture}[
    line join=round, line cap=round,
    boundary/.style={draw=weldblue,line width=.95pt},
    cle/.style={draw=clered,line width=.76pt},
    pointed/.style={circle,fill=black,inner sep=0pt,minimum size=3pt,
                 label distance=.9pt},
    every label/.style={font=\footnotesize,inner sep=1.4pt}]
  \begin{scope}[shift={(0,1.52)},scale=.78]
    \draw[boundary,fill=weldblue!4] (0,0) circle (1.66);
    \draw[cle] plot[smooth cycle,tension=.8] coordinates {
      (-1.17,.04) (-1.02,.55) (-.66,.63) (-.36,.88) (.08,.83)
      (.22,.48) (.49,.22) (.36,-.19) (.43,-.60) (.07,-.84)
      (-.34,-.77) (-.72,-1.00) (-1.06,-.70) (-.99,-.36)};
    \draw[cle] plot[smooth cycle,tension=.85] coordinates {
      (.63,.64) (1.01,.87) (1.30,.56) (1.26,.28) (1.47,-.05)
      (1.33,-.57) (1.00,-.65) (.76,-.71) (.62,-.33) (.73,.09)};
    \node[pointed,label=below:$0$] at (0,0) {};
    \node[pointed,label=below:$u$] at (.99,0) {};
  \end{scope}
  \begin{scope}[shift={(0,-1.52)},scale=.78]
    \draw[boundary,fill=clered!3] (0,0) circle (1.66);
    \draw[cle] plot[smooth cycle,tension=.83] coordinates {
      (-1.21,.30) (-.97,.82) (-.55,.77) (-.31,1.01) (.09,.87)
      (.49,.36) (.35,-.08) (.48,-.40) (.31,-.83) (-.13,-.90)
      (-.43,-.72) (-.88,-.79) (-1.23,-.35) (-1.05,-.02)};
    \draw[cle] plot[smooth cycle,tension=.82] coordinates {
      (.70,.49) (.92,.91) (1.24,.80) (1.40,.30) (1.30,.02)
      (1.43,-.39) (1.13,-.85) (.75,-.74) (.68,-.28) (.57,.06)};
    \node[pointed,label=below:$0$] at (0,0) {};
    \node[pointed,label=below:$v$] at (1.00,0) {};
  \end{scope}
  \draw[->,>=stealth,line width=.8pt] (1.49,1.40) -- (4.02,1.40)
    node[midway,above=3pt,font=\small] {$w\mapsto f(w)$};
  \draw[->,>=stealth,line width=.8pt] (1.49,-1.40) -- (4.02,-1.40)
    node[midway,above=3pt,font=\small] {$w\mapsto\dfrac{e^{K+i\alpha}}{\tilde f_\alpha(w)}$};
  \newcommand{\weldsphere}[3]{\shade[inner color=white,outer color=clered!8] (0,0) circle (2.58);
    \def\frontarc{(-2.58,0)
      .. controls (-2.58,-.31) and (-2.25,-.54) .. (-1.80,-.40)
      .. controls (-1.37,-.26) and (-1.19,-.86) .. (-.57,-.67)
      .. controls (-.14,-.54) and (-.05,-.34) .. (.51,-.43)
      .. controls (1.02,-.51) and (1.14,-.85) .. (1.63,-.45)
      .. controls (2.02,-.13) and (2.58,-.48) .. (2.58,0)}
    \shade[inner color=white,outer color=weldblue!12]
       \frontarc arc (0:180:2.58) -- cycle;
    \draw[black!65,line width=.65pt] (0,0) circle (2.58);
    \draw[weldblue!72,line width=.75pt,dash pattern=on 2.7pt off 2.2pt]
      (-2.58,0) .. controls (-2.58,.35) and (-2.10,.46) .. (-1.64,.26)
      .. controls (-1.09,.02) and (-.83,.57) .. (-.23,.40)
      .. controls (.23,.29) and (.51,.60) .. (1.12,.34)
      .. controls (1.79,.09) and (2.58,.52) .. (2.58,0);
    \draw[boundary] \frontarc;
    \node[weldblue,font=\footnotesize,inner sep=0pt] at (0,-.015) {$#3$};
    \draw[cle] plot[smooth cycle,tension=.79] coordinates {
      (-1.98,.87) (-1.69,1.15) (-1.52,1.71) (-1.04,1.92) (-.55,1.70)
      (-.34,1.24) (-.12,.92) (-.41,.61) (-.86,.65) (-1.15,.52)
      (-1.73,.63)};
    \draw[cle] plot[smooth cycle,tension=.79] coordinates {
      (.24,1.40) (.68,2.01) (1.12,1.85) (1.24,1.52) (1.73,1.33)
      (1.85,.89) (1.49,.58) (.96,.71) (.48,.65) (.41,1.06)};
    \draw[cle] plot[smooth cycle,tension=.8] coordinates {
      (-1.92,-.85) (-1.45,-.69) (-1.00,-.90) (-.55,-.93) (-.49,-1.31)
      (-.25,-1.66) (-.67,-2.04) (-1.17,-1.93) (-1.44,-1.54)
      (-1.79,-1.40)};
    \draw[cle] plot[smooth cycle,tension=.79] coordinates {
      (.09,-1.04) (.37,-.69) (.82,-.82) (1.34,-.90)
      (1.65,-.73) (1.91,-.95) (1.69,-1.42) (1.09,-1.89)
      (.68,-1.80) (.34,-1.89) (.15,-1.58) (.26,-1.32)};
    \node[pointed,label=below:$0$] at (-1.06,1.31) {};
    \node[pointed,label=below:$#1$] at (.96,1.31) {};
    \node[pointed,label=below:$\infty$] at (-1.07,-1.12) {};
    \node[pointed,label=below:$#2$] at (.91,-1.12) {};
  }
  \begin{scope}[shift={(6.05,0)},scale=.86]
    \weldsphere{f(u)}{\rho^{-1}}{f(\mathbb S^1)}
  \end{scope}
  \draw[->,>=stealth,line width=.8pt] (8.50,0) -- (10.12,0)
    node[midway,above=3pt,font=\small] {$w\mapsto\rho w$};
  \begin{scope}[shift={(12.57,0)},scale=.86]
    \weldsphere{z}{1}{\eta}
  \end{scope}
\end{tikzpicture}
\caption{Gluing two CLE-decorated disks via $(f,\alpha)$ gives a four-pointed sphere.
The two conformal maps on the left are determined by the welding homeomorphism represented by $(f,\alpha)$.
The scaling map on the right sends the four marked points to $(0,z,1,\infty)$.
The blue boundaries form the interface $\eta$. The red loops are the outermost CLE loops separating each single point from the others.}
\label{fig:cle-gluing}
\end{figure}

\paragraph{The four-point gluing identity.}
For any sample $(f,\alpha)$ from $\tilde\nu$, we glue the two disks as explained in Section~\ref{sec:welding-preliminaries}.
The resulting sphere contains a Jordan loop $f(\mathbb S^1)$, the images of CLEs on both sides of it, and the four marked points $0,f(\sqrt x),e^{K+i\alpha}/\tilde f_\alpha(\sqrt y),\infty$ carrying labels $1,2,3,4$ in this order.
Put
\begin{equation}\label{eq:fc-scaling}
 \rho:=e^{-K-i\alpha}\tilde f_\alpha(\sqrt y),\qquad
 z:=z_{f,\alpha}(\sqrt x,\sqrt y)=\rho f(\sqrt x).
\end{equation}
We map the four-pointed sphere to $(\widehat{\mathbb C};0,z,1,\infty)$ by multiplication by $\rho$.
We denote the interface by $\eta=\rho f(\mathbb S^1)$. Its homotopy class $C\in\mathfrak C_s(z)$ and the corresponding nome $q_{f,\alpha}(\sqrt x,\sqrt y)=q(z,C)$ are functions of $(f,\alpha)$ and $(x,y)$.
See Figure~\ref{fig:cle-gluing} for an illustration.

\begin{lemma}\label{lem:schwarz-support}
As a function of $\sqrt x$ and $\sqrt y$, the nome $q_{f,\alpha}$ extends holomorphically to $\mathbb D^2$ and satisfies
\begin{equation}\label{eq:schwarz-nome}
 |q_{f,\alpha}(\sqrt x,\sqrt y)|\le\sqrt{xy}.
\end{equation}
\end{lemma}
\begin{proof}
Replace $\sqrt x$ and $\sqrt y$ in \eqref{eq:fc-scaling} by $u,v\in\mathbb D^\times$.
The continuously varying interface specifies a holomorphic lift of $z_{f,\alpha}$ through the covering \eqref{eq:covering-tower}.
Near $(0,0)$ it is the direct germ \eqref{eq:q-germ}.
The bounded lift extends across the axes, where it vanishes by the identity theorem.
Schwarz's lemma in $u$ gives $|q_{f,\alpha}(u,v)|\le |u|$.
Applying it to $q_{f,\alpha}(u,v)/u$ in $v$ gives $|q_{f,\alpha}(u,v)|\le |uv|$ throughout the bidisk.
\end{proof}

\begin{proposition}\label{prop:gluing-tested}
Let $\gamma_\kappa=\mathrm C_1'(0)/(2\sqrt\pi)$.
For every nonnegative measurable $\Phi$ on $\mathbb D^\times$,
\begin{equation}\label{eq:gluing-tested}
 \begin{aligned}
 &\int_{\mathbb C\setminus\{0,1\}}\sum_{C\in\mathfrak C_s(z)}
      Z_{m,C}(\underline{\Delta};z)\,\Phi(q(z,C))\,d^2z =\int_{\mathbb D^\times} Z_m(q)\Phi(q)|z'(q)|^2\,d^2q\\
 &\quad=\frac{\sqrt\pi}{2\gamma_\kappa}
 \iint_{(0,1)^2} A_L(x)A_R(y)
 \int W_{f,\alpha}(\sqrt x,\sqrt y)\,\Phi(q_{f,\alpha}(\sqrt x,\sqrt y))\,d\tilde\nu(f,\alpha)\,dx\,dy,
 \end{aligned}
\end{equation}
where
\begin{equation}\label{eq:W-def}
 \begin{aligned}
 W_{f,\alpha}(\sqrt x,\sqrt y)
 &=|z|^{2(1-\Delta_1-\Delta_2)}\left|f(\sqrt x)\right|^{2(\Delta_1+\Delta_2-1)}|f'(\sqrt x)|^{2(1-\Delta_2)}\\
 &\quad\times\left|\tilde f_\alpha(\sqrt y)\right|^{2(\Delta_3+\Delta_4-1)}|\tilde f_\alpha'(\sqrt y)|^{2(1-\Delta_3)}.
 \end{aligned}
\end{equation}
\end{proposition}

\begin{proof}
We consider two two-pointed disks $(\mathbb D;0,\sqrt{x})$ and $(\mathbb D;0,\sqrt{y})$, where the moduli $(x,y)$ are sampled from $\pi^2\,dx\,dy$ on $(0,1)^2$.
Equivalently, we can sample the second marked points $(u,v)$ from Euclidean area measure $d^2u\,d^2v$ on $(\mathbb D^\times)^2$ and set $(x,y)=(|u|^2,|v|^2)$.
On the two disks we sample independent nested $\mathrm{CLE}_\kappa$ configurations, denoted by $\Gamma_1$ and $\Gamma_2$, respectively.
We label $(0,\sqrt{x})$ in the first disk by $1,2$ and $(0,\sqrt{y})$ in the second disk by $4,3$.

Independently of the two CLEs, we sample $(f,\alpha)$ from $d\tilde\nu=d\nu^\#d\alpha/(2\pi)$, glue the disks, and embed the resulting four-pointed sphere to $(\widehat{\mathbb C};0,z,1,\infty)$ with interface $\eta$ as explained above Lemma~\ref{lem:schwarz-support}.
The uniformizing map for $\eta$ is $e^t F$, where $t=\log|\rho|=-K+\log|\tilde f_\alpha(\sqrt y)|$ and $F=e^{i\theta}f\circ e^{-i\theta}$ with $\theta=\Im\log\rho\equiv\Im\log\bigl(\tilde f_\alpha(\sqrt y)\bigr)-\alpha\pmod{2\pi}$.

The quadruple $(f,\alpha,x,y)$ is in bijection with the triple $(z,t,F)$. For fixed $\theta$, the map $f\to F=e^{i\theta}f\circ e^{-i\theta}$ preserves $\nu^\#$ by rotation invariance.
The Jacobian of this change of variable can be computed explicitly:
\begin{equation}\label{eq:gluing-measure-Jacobian}
  \nu^\#(df)\,\frac{d\alpha}{2\pi}\,\pi^2\,dx\,dy = 2\pi^{3/2} e^{2K} |f'(\sqrt x)|^{-2}|\tilde f_\alpha'(\sqrt y)|^{-2} \,\nu^\#(dF)\,\frac{dt}{\sqrt{\pi}}\,d^2z.
\end{equation}

Recall from \eqref{eq:SLE-loop-shape-factorization} that $\nu^\#(dF)dt/\sqrt{\pi} = \nu(d\eta)$ where $\nu$ is the sphere SLE loop measure.
By conformal invariance of CLE in simply connected domains, the pushforward of the disk CLE configurations $\Gamma_1,\Gamma_2$ are two independent CLE's in the two component of $\widehat{\mathbb C}\setminus\eta$. We denote the whole loop configuration on $\widehat{\mathbb C}$ by $\Gamma$.
By \cite[Propositions~7.2 and~9.1]{ACSW24}, the joint measure of $(\Gamma,\eta)$ induced by $\nu(d\eta)$ and the two independent CLEs is equal to
\begin{equation}\label{eq:ACSW-CLE-counting}
  \gamma_\kappa\, \mathrm{CLE}_{\widehat{\mathbb C}}[d\Gamma]\, \mathrm{Count}_\Gamma[d\eta].
\end{equation}
Here $\mathrm{CLE}_{\widehat{\mathbb C}}$ is the probability measure of sphere CLE, and $\mathrm{Count}_\Gamma$ is the counting measure from all loops in $\Gamma$ separating $0$ from $\infty$.
Thus, the randomness described above can be equivalently described by: first sample $(\Gamma,\eta)$ from \eqref{eq:ACSW-CLE-counting}, then sample $z$ from
\[ 2\pi^{3/2} e^{2K} |f'(\sqrt x)|^{-2}|\tilde f_\alpha'(\sqrt y)|^{-2} \, d^2z, \]
and restrict to the event that $0,z$ and $1,\infty$ lies on the two sides of $\eta$, respectively.

Define
\begin{equation}\label{eq:disk-cle-weights}
 \begin{aligned}
 \mathcal W_L&=\mathbf1_{\{N_L=m-1\}}\,
  \mathrm{CR}(\tilde\eta_1,0)^{-2\Delta_1}
  \mathrm{CR}(\tilde\eta_2,\sqrt{x})^{-2\Delta_2},\\
 \mathcal W_R&=\mathbf1_{\{N_R=0\}}\,
  \mathrm{CR}(\tilde\eta_4,0)^{-2\Delta_4}
  \mathrm{CR}(\tilde\eta_3,\sqrt{y})^{-2\Delta_3},
 \end{aligned}
\end{equation}
where $N_L$ and $N_R$ count the loops surrounding both marks in the respective disks, and $\tilde\eta_i$ is the outermost loop surrounding the point with label $i$ but not the other point in the same disk (in Figure~\ref{fig:cle-gluing}, they are the red loops in the disks on the left).
We weight the measure by $\tilde{\Phi} \mathcal W_L \mathcal W_R$, where $\tilde{\Phi}$ is any test function of $(f,\alpha,x,y)$.

By the conformal covariance of the conformal radius, we have
\begin{equation}\label{eq:gluing-weight-covariance}
 \begin{aligned}
 \mathcal W_L\mathcal W_R
 &=e^{-2K(\Delta_1+\Delta_2)}|f'(\sqrt x)|^{2\Delta_2}|\tilde f_\alpha'(\sqrt y)|^{2\Delta_3}|\tilde f_\alpha(\sqrt y)|^{2(\Delta_1+\Delta_2-\Delta_3-\Delta_4)}
 \mathbf1_{\mathcal E}\,W_{\underline{\Delta}}.
 \end{aligned}
\end{equation}
Here $\mathcal E$ is the event that exactly $m$ loops in $\Gamma$ separate $\{0,z\}$ from $\{1,\infty\}$ and that $\eta$ is the outermost of these loops around $0$, and $W_{\underline{\Delta}}$ is the joint moment of conformal radii as defined in \eqref{eq:intro:radii}.

Thus, we have the identity
\begin{equation}\label{eq:gluing-conformal-radii}
 \begin{aligned}
 &\frac{\sqrt\pi}{2\gamma_\kappa}
   \iint_{(0,1)^2} A_L(x)A_R(y)
   \int \tilde\Phi(f,\alpha,x,y)\,d\tilde\nu(f,\alpha)\,dx\,dy\\
 &\quad=\int_{\mathbb C\setminus\{0,1\}}
   \mathbb E_\kappa\!\left[
     W_{\underline{\Delta}}\sum_{\eta\in\Gamma:\,\mathcal E}
     \frac{\tilde\Phi(f,\alpha,x,y)}{W_{f,\alpha}(\sqrt x,\sqrt y)}
   \right]\,d^2z.
 \end{aligned}
\end{equation}
On the right, $(f,\alpha,x,y)$ is determined by $(z,\eta)$ through the inverse of the above gluing map.
Here the factor $W_{f,\alpha}(\sqrt{x},\sqrt{y})^{-1}$ is the product of the factors in \eqref{eq:gluing-measure-Jacobian} and \eqref{eq:gluing-weight-covariance}.
Taking $\tilde\Phi(f,\alpha,x,y)=\Phi(q_{f,\alpha}(\sqrt x,\sqrt y))\,W_{f,\alpha}(\sqrt x,\sqrt y)$ in \eqref{eq:gluing-conformal-radii} completes the proof.

\end{proof}

\paragraph{Disintegration over the two moduli.}
Define the kernel $\mu_{x,y}(dq)$ by the disintegration over $q$
\begin{equation}\label{eq:mu-xy-def}
 \int\Phi(q)\,\mu_{x,y}(dq)
 =\frac{\sqrt\pi}{2\gamma_\kappa}
  \int W_{f,\alpha}(\sqrt x,\sqrt y)\,\Phi(q_{f,\alpha}(\sqrt x,\sqrt y))\,d\tilde\nu(f,\alpha).
\end{equation}
For $0<x,y<1$ this is a finite positive measure supported in $0<|q|\le\sqrt{xy}$ by Lemma~\ref{lem:schwarz-support}.
Proposition~\ref{prop:gluing-tested} then gives
\begin{equation}\label{eq:measure-slicing}
 Z_m(q)|z'(q)|^2\,d^2q
 =\iint_{(0,1)^2}A_L(x)A_R(y)\,\mu_{x,y}(dq)\,dx\,dy .
\end{equation}
In \eqref{eq:measure-slicing}, the CLE structure constants and the number $m$ are only involved $A_L$ and $A_R$, while the kernel $\mu_{x,y}$ is defined by the welding CFT alone.

\subsection{The block transform of the welding kernel}
\label{sec:step2-welding}

In this section, we compute the RHS of \eqref{eq:mu-xy-def} for the following test function $\Phi$.
For $j\in\mathbb Z$ and $\max(\Re \Delta,\Re(\Delta-j))<(c-1)/24$, we take
\begin{equation}\label{eq:complementary-test}
 \Phi(q) = \mathcal F^{26-c}(q;1-\Delta;\underline{\Delta}^\vee) \mathcal F^{26-c}(\bar q;1-\Delta+j;\underline{\Delta}^\vee).
\end{equation}
We first consider $\Delta=-k$ with $k$ and $k+j$ positive integers.

\paragraph{The welding pairing.}
Fix $x,y\in(0,1)$.
For $\Phi(q)=|z(q)|^{2(\Delta_1+\Delta_2-1)}\phi(q)\overline{\psi(q)}$, where $\phi$ and $\psi$ are holomorphic on $\mathbb D$, we write \eqref{eq:mu-xy-def} as an inner product in $\mathcal H$.

For a univalent map $F$ on $\mathbb D$ with $F(0)=0$ and $F'(0)=1$, the functions $F'(w)$ and $F(w)/w$ are holomorphic functions on $\mathbb D$ and equal 1 at $w=0$.
We set
\begin{equation}\label{eq:U-factor}
 U_s^{A,B}(F,w)=F'(w)^{1-B}(F(w)/w)^{A+B-s-1},
\end{equation}
where the branches are chosen so that both powers equal $1$ at $w=0$.
We abbreviate
\[
 U_s^{12}=U_s^{\Delta_1,\Delta_2},\qquad U_s^{43}=U_s^{\Delta_4,\Delta_3}.
\]
In this notation, \eqref{eq:W-def} becomes
\begin{equation}\label{eq:W-sym}
 \begin{aligned}
 &|z_{f,\alpha}(\sqrt x,\sqrt y)|^{2(\Delta_1+\Delta_2-1)}W_{f,\alpha}(\sqrt x,\sqrt y)\\
 &\quad=x^{\Delta_1+\Delta_2-1}y^{\Delta_3+\Delta_4-1}
    \big|U_0^{12}(f,\sqrt x)U_0^{43}(\tilde f_\alpha,\sqrt y)\big|^2 .
 \end{aligned}
\end{equation}
Recall from \eqref{eq:fc-scaling} that
\begin{equation}\label{eq:Z-uv}
 z_{f,\alpha}(\sqrt x,\sqrt y)=\zeta^{-1}f(\sqrt x)\tilde f_\alpha(\sqrt y).
\end{equation}
Define the corresponding state in $\mathcal H$ by
\begin{equation}\label{eq:pullback-def}
 V_\phi(f,\alpha;u,v)
 :=\zeta^{-1}U_0^{12}(f,u)U_0^{43}(\tilde f_\alpha,v)\,
 \phi(q_{f,\alpha}(u,v)).
\end{equation}
For brevity, we write it as $V_\phi=V_\phi(u,v)$.

\begin{theorem}\label{prop:isometric-pullback}
Let $\phi$ and $\psi$ be holomorphic on $\mathbb D$.
$V_\phi(u,v)$ is a $\mathcal H_{\mathrm{hol}}$-valued holomorphic functions in $(u,v)\in\mathbb D^2$, and for any $x,y\in(0,1)$
\begin{equation}\label{eq:isometric-pullback}
 \int |z(q)|^{2(\Delta_1+\Delta_2-1)}\phi(q)\overline{\psi(q)}\,\mu_{x,y}(dq)
 =\frac{\sqrt\pi}{2\gamma_\kappa}x^{\Delta_1+\Delta_2-1}y^{\Delta_3+\Delta_4-1}
 \left\langle V_\phi(\sqrt x,\sqrt y),V_\psi(\sqrt x,\sqrt y)
 \right\rangle_{\mathcal H}.
\end{equation}
\end{theorem}

\begin{proof}
On compact subsubset of $\mathbb D^2$, Koebe distortion and \eqref{eq:schwarz-nome} give $|V_\phi|\le Ce^{-K}$.
Since $\|e^{-K}\|_{\mathcal H}=1$, Cauchy's formula gives holomorphy in norm.
In the inner product, the factor $e^{-2K}$ from the two states cancels the weight $e^{2K}$ in the definition of $\mathcal H$.
The identity follows from \eqref{eq:mu-xy-def} and \eqref{eq:W-sym}.
\end{proof}

\paragraph{Spectral decomposition.}
For each integer $k\ge0$, define
\begin{equation}\label{eq:phi-k-def}
 \phi_k(q)=z(q)^{1-\Delta_1-\Delta_2}\mathcal F^{26-c}(q;1+k;\underline{\Delta}^\vee).
\end{equation}
By \eqref{eq:z-block-def}, $\phi_k$ is holomorphic on $\mathbb D$ and $\phi_k(q(z))=z^k(1+O(z))$ near $z=0$.

Write $H_i=1-\Delta_i$.
Since $V_\phi(u,v)$ is holomorphic in $(u,v)\in\mathbb D^2$, it has a Taylor expansion near $(u,v)=(0,0)$, and we denote by $[u^a v^b]V_\phi$ its Taylor coefficient at $u^a v^b$, which is an element in $\mathcal H_{\mathrm{hol}}$.

\begin{lemma}[Ward identities for the welding state]\label{lem:welding-ward}
For $\phi$ holomorphic on $\mathbb D$, the Taylor coefficient $[u^a v^b]V_\phi \in \mathcal P_{b+1,a+1}$ for all $a,b\ge0$.
For $n>0$ we have
\begin{equation}\label{eq:welding-ward}
 \begin{aligned}
 R_n V_\phi&=u^n(u\partial_u+1-H_1+nH_2)V_\phi,\\
 L_n V_\phi&=v^n(v\partial_v+1-H_4+nH_3)V_\phi.
 \end{aligned}
\end{equation}
\end{lemma}

\begin{proof}
Near $(u,v)=(0,0)$, $z(u,v)=\zeta^{-1}f(u)\tilde f_\alpha(v)$ is small and $q$ has a branch with expansion in \eqref{eq:q-germ}. Write $B(z)=\phi(q(z))$ near zero using this branch. 
Thus, for $(u,v)$ near $(0,0)$, $V_\phi$ has the expansion
\begin{equation}\label{eq:expansion-V-phi}
\begin{split}
  V_\phi &= \zeta^{-1}\,f'(u)^{H_2}\left(\frac{f(u)}u\right)^{1-H_1-H_2} \tilde f_\alpha'(v)^{H_3}\left(\frac{\tilde f_\alpha(v)}v\right)^{1-H_4-H_3} B\bigl(\zeta^{-1}f(u)\tilde f_\alpha(v)\bigr) \\
  &= \sum_{k\ge0} a_k \zeta^{-k-1} (uv)^{k} \alpha_k(u) \beta_k(v),
\end{split}
\end{equation}
where $\alpha_k(u)=1+O(u)$ and $\beta_k(v)=1+O(v)$.
Thus, the first statement follows from the fact that the monomial basis \eqref{eq:monomial-basis} is contained in $\mathcal P_{r,t}$.

The Ward identities \eqref{eq:welding-ward} follows from a direct computatiobn.
For $n>0$ the Schwarzian correction in the definition of Virasoro operators \eqref{eq:welding-virasoro} vanishes.
By \eqref{eq:positive-mode-variations}, $R_n f(u)=u^{n+1}f'(u)$ and $R_n \zeta = R_n \tilde f_\alpha=0$. Thus
\[ (R_n-u^{n+1}\partial_u) B=0, \quad (R_n-u^{n+1}\partial_u)f'(u) = (n+1)u^n f'(u), \quad (R_n-u^{n+1}\partial_u)\frac{f(u)}{u} = u^n \frac{f(u)}{u}. \]
Combining these with \eqref{eq:expansion-V-phi} proves the Ward identities.
\end{proof}

For each integer $H\ge1$ and each partition $I$, define the OPE coefficients by
\[
 c_I^{ij}(H):=\sum_{J:\,|J|=|I|}\bigl(\mathsf G_{|I|}(H)^{-1}\bigr)_{I,J}\,V_J(H;H_j,H_i),
 \qquad (i,j)\in\{(1,2),(4,3)\},
\]
where $V_J$ is defined in \eqref{eq:ope-vector-entry}.

\begin{proposition}[Spectral decomposition of $V_\phi$]\label{prop:spectral-decomp}
For $k\ge1$
\begin{equation}\label{eq:trinion-sewing}
 V_{\phi_k}(u,v)=(uv)^k\sum_{p,r\ge0}u^p v^r
 \sum_{\substack{|I|=r\\|J|=p}}c_I^{43}(k+1)c_J^{12}(k+1)\,L_{-I}R_{-J}\Psi_{k+1}.
\end{equation}
The sums at distinct levels $(r,p)$ are orthogonal, and the series converges in $\mathcal H$.
\end{proposition}

\begin{proof}
By adjoint relations of Virasoro operators \eqref{eq:welding-adjoint} and Ward identities \eqref{eq:welding-ward}, we have
\[
 \langle V_\phi,L_{-I}R_{-J}\Psi_H\rangle_{\mathcal H}
 =v^{|I|}u^{|J|}V_I(H;H_3,H_4)V_J(H;H_2,H_1)
 \langle V_\phi,\Psi_H\rangle_{\mathcal H}.
\]
Thus, by the spectral decomposition of the space $\mathcal H_{\mathrm{hol}}$ (Proposition~\ref{prop:holomorphic-spectrum}) we have
\begin{equation}\label{eq:welding-projection}
  V_\phi(u,v) = \sum_{H\ge1} \lambda_H(\phi)(uv)^{H-1}\sum_{p,r\ge0}u^p v^r \sum_{|I|=r,|J|=p}c_I^{43}(H)c_J^{12}(H)\,L_{-I}R_{-J}\Psi_H,
\end{equation}
where the coefficient $\lambda_H(\phi)$ is defined by
\[
  \lambda_H(\phi) = \frac{\langle V_\phi(u,v),\Psi_H\rangle_{\mathcal H}}{(uv)^{H-1}\mathrm R_2(1-H)}.
\]
Since $[u^a v^b]V_\phi \in \mathcal P_{b+1,a+1}$ and $\Psi_H\in\mathcal P_{H,H}$, we have 
\[ \langle V_\phi(u,v), \Psi_H \rangle_{\mathcal H} = (uv)^{H-1} \left\langle [u^{H-1} v^{H-1}]V_\phi, \Psi_H \right\rangle_{\mathcal H}. \]
Thus, $\lambda_H(\phi)$ is independent of $(u,v)$.

To determine the coefficients $\lambda_H(\phi)$, we evaluate both sides of \eqref{eq:welding-projection} at $(f,\alpha)=(\mathrm{id},0)$. 
We denote by $\epsilon$ the evaluation operator at $(f,\alpha)=(\mathrm{id},0)$.
At this point, we have $(z,C)=(uv,C_0)$ where $|z|=|uv|<1$ and $C_0$ is the homotopy class of $|v|\mathbb S^1$. 
We write $q(z):=q(z,C_0)$ as the direct branch of the elliptic nome near $z=0$, which extends holomorphically to $z\in\mathbb D$. On this branch, $\mathcal F^{26-c}(q(z);H;\underline{\Delta}^\vee)$ has the standard $z$-expansion \eqref{eq:z-block-def}.
On the one hand, by \eqref{eq:expansion-V-phi}, we have
\[ \epsilon(V_\phi(u,v))=\phi(q(uv)). \]
On the other hand, at $(\mathrm{id},0)$ the Schwartzian correction in \eqref{eq:welding-virasoro} vanished, and it is direct to see from the definition \eqref{eq:definition-Lie-derivative} that $\epsilon L_{-n}=\epsilon R_n$ for any $n$.
Together with the Virasoro commutation relation, we have for any partitions $I,J$, 
\[
 \epsilon(L_{-I}R_{-J}\Psi_H)
 =\epsilon(R_{i_d}\cdots R_{i_1}R_{-J}\Psi_H)
 =\mathsf G_{I,J}(H),
\]
and it vanishes if $|I|\ne|J|$.
Thus, 
\[
\begin{aligned}
  \phi(q(uv))=&\sum_{H\ge1}\lambda_H(\phi)\,(uv)^{H-1}\sum_{n\ge0}(uv)^n \sum_{|I|=|J|=n}c_I^{43}(H)\,\mathsf G_{I,J}(H)\,c_J^{12}(H) \\
  =&\sum_{H\ge1}\lambda_H(\phi)\,\phi_{H-1}(q(uv)).
\end{aligned}
\]
In particular, we have $\lambda_H(\phi_k)=\delta_{H,k+1}$, which completes the proof.
\end{proof}

\paragraph{Evaluation of the pairing.}
Write
\begin{equation}\label{eq:fc-disk-blocks}
 \underline{\Delta}_L^\vee=(1-\Delta_1,1-\Delta_2,1-\Delta_2,1-\Delta_1),\qquad
 \underline{\Delta}_R^\vee=(1-\Delta_4,1-\Delta_3,1-\Delta_3,1-\Delta_4).
\end{equation}
In this notation, $\mathcal F^{26-c}(x;H;\underline{\Delta}_L^\vee)$ and $\mathcal F^{26-c}(y;H;\underline{\Delta}_R^\vee)$ are the standard disk two-point blocks with expansions in $x$ and $y$ as defined in \eqref{eq:z-block-def} and \eqref{eq:z-block-gram}.

\begin{proposition}\label{prop:discrete-forward}
For $j,k\in\mathbb Z$ with $k\ge1$ and $k+j\ge1$,
\begin{equation}\label{eq:Jxy-discrete}
 \begin{aligned}
 &\int_{\mathbb D^\times}
   \mathcal F^{26-c}(q;1+k;\underline{\Delta}^\vee)
   \mathcal F^{26-c}(\bar q;1+k+j;\underline{\Delta}^\vee)\,\mu_{x,y}(dq)\\
 &\quad=\delta_{j0}\frac{\sqrt\pi}{2\gamma_\kappa}\mathrm R_2(-k)
   \mathcal F^{26-c}(q(x);1+k;\underline{\Delta}_L^\vee)
   \mathcal F^{26-c}(q(y);1+k;\underline{\Delta}_R^\vee).
 \end{aligned}
\end{equation}
\end{proposition}

\begin{proof}
Theorem~\ref{prop:isometric-pullback} gives
\begin{equation}\label{eq:blocks-as-pairing}
 \begin{aligned}
 &\int_{\mathbb D^\times}\mathcal F^{26-c}(q;1+k;\underline{\Delta}^\vee)
       \mathcal F^{26-c}(\bar q;1+k+j;\underline{\Delta}^\vee)\,\mu_{x,y}(dq)\\
 &\quad=\frac{\sqrt\pi}{2\gamma_\kappa}x^{\Delta_1+\Delta_2-1}y^{\Delta_3+\Delta_4-1}
  \left\langle V_{\phi_k}(\sqrt x,\sqrt y),
               V_{\phi_{k+j}}(\sqrt x,\sqrt y)\right\rangle_{\mathcal H}.
 \end{aligned}
\end{equation}
Substitute the spectral decomposition \eqref{eq:trinion-sewing} into it.
By \eqref{eq:double-gram}, the two states are orthogonal if $j\ne0$.
For $j=0$, the result follows from the standard computation and the definition of the conformal block.
\end{proof}

We now extend Proposition~\ref{prop:discrete-forward} from $\Delta=-k$ to complex $\Delta$.

\begin{proposition}\label{prop:Jxy-continuous}
For $j\in\mathbb Z$ and $\Delta\in\mathbb C$ such that $\max(\Re \Delta,\Re(\Delta-j))<(c-1)/24$, we have
\begin{equation}\label{eq:Jxy-continuous}
 \begin{aligned}
 &\int_{\mathbb D^\times}
   \mathcal F^{26-c}(q;1-\Delta;\underline{\Delta}^\vee)
   \mathcal F^{26-c}(\bar q;1-\Delta+j;\underline{\Delta}^\vee)\,\mu_{x,y}(dq)\\
 &\quad=\delta_{j0}\frac{\sqrt\pi}{2\gamma_\kappa}\mathrm R_2(\Delta)
   \mathcal F^{26-c}(q(x);1-\Delta;\underline{\Delta}_L^\vee)
   \mathcal F^{26-c}(q(y);1-\Delta;\underline{\Delta}_R^\vee).
 \end{aligned}
\end{equation}
\end{proposition}

\begin{proof}
Fix $\sigma<(c-1)/24$ and put $r=\sqrt{xy}$.
We show that multiplying both sides of \eqref{eq:Jxy-continuous} by $(16r)^{2\Delta-j}$ gives bounded holomorphic functions on $\Re \Delta<\sigma+\min(j,0)$.
By \eqref{eq:normalized-factorization}, the rescaled left-hand side is
\[
 \int_{\mathbb D^\times}(q/r)^{-\Delta}(\bar q/r)^{-\Delta+j}
 \mathcal H^{26-c}(q;1-\Delta;\underline{\Delta}^\vee)
 \mathcal H^{26-c}(\bar q;1-\Delta+j;\underline{\Delta}^\vee)\,
 \frac{\mu_{x,y}(dq)}{|qz'(q)a_c(q;\underline{\Delta})|^2}.
\]
The measure in this integral is finite by \eqref{eq:isometric-pullback} with $\phi=\psi=1$ and the asymptotic $|qz'(q)a_c(q;\underline{\Delta})|\sim |z(q)|^{1-\Delta_1-\Delta_2}$ at zero.
On its support $|q|\le r$ by \eqref{eq:schwarz-nome}, so the product of the two powers has modulus at most one.
Lemma~\ref{lem:dual-elliptic-bound} now gives absolute convergence and the asserted bound and holomorphy.

On the right it suffices to consider $j=0$.
The identity welding gives $q(x)\le x$ by \eqref{eq:schwarz-nome}, so \eqref{eq:normalized-factorization} and Lemma~\ref{lem:dual-elliptic-bound} give
\[
 \left|(16x)^\Delta\mathcal F^{26-c}(q(x);1-\Delta;\underline{\Delta}_L^\vee)\right|
 \le C_{x,\sigma}(x/q(x))^{\Re \Delta}\le C_{x,\sigma}.
\]
The same bound holds for the other block with $y$ in place of $x$, and $|\mathrm R_2(\Delta)|\le\mathrm R_2(\sigma)$ by \eqref{eq:R2-def}.
By Proposition~\ref{prop:discrete-forward}, the difference of the two rescaled functions vanishes at $\Delta=-k$ for all sufficiently large integers $k$.
These zeros violate the Blaschke condition in the half-plane since $\sum_{k\ge1}1/k=\infty$.
Thus the difference vanishes identically, and letting $\sigma\uparrow(c-1)/24$ proves the claim.
\end{proof}

\subsection{Recovering the four-point function through the block transform}
\label{sec:step4-inversion}

We use the disk two-point transform in \cite{CJSW26}.

\begin{proposition}\label{prop:fc-disk-transform}
For $\Re \Delta<(c-1)/24$ we have
\begin{equation}\label{eq:radial-three-point}
 \begin{aligned}
 \int_0^1 A_L(x)\mathcal F^{26-c}(q(x);1-\Delta;\underline{\Delta}_L^\vee)\,dx
 &=\frac{2\sqrt\pi\,\gamma_\kappa}{\mathrm R_2(\Delta)}
    \mathrm C_3(\Delta_1,\Delta_2,\Delta)\mathrm C_1(\Delta)^{m-1},\\
 \int_0^1 A_R(y)\mathcal F^{26-c}(q(y);1-\Delta;\underline{\Delta}_R^\vee)\,dy
 &=\frac{2\sqrt\pi\,\gamma_\kappa}{\mathrm R_2(\Delta)}
    \mathrm C_3(\Delta_4,\Delta_3,\Delta).
 \end{aligned}
\end{equation}
Here $\mathrm C_3$ and $\mathrm C_1$ are the CLE three-point function and the nesting transform defined in \eqref{eq:three-point-CLE} and \eqref{eq:nesting-transform}, respectively.
\end{proposition}

\begin{remark}
One can also obtain \eqref{eq:radial-three-point} using the welding CFT of Section~\ref{sec:welding-preliminaries}.
Gluing a CLE-decorated two-pointed disk to a CLE-decorated one-pointed disk gives a CLE-decorated three-pointed sphere.
Repeating the argument of Sections~\ref{sec:step1-gluing} and~\ref{sec:step2-welding} leaves a single disk block as in \eqref{eq:radial-three-point}.
On the sphere this gives the CLE three-point function as in \cite[eqs.~(4.7)--(4.8)]{JSW26}, with an additional factor $\mathrm C_1(\Delta)$ for each common loop by the domain Markov property.
\end{remark}

\begin{proof}[Proof of Theorem~\ref{thm:fixed-class}]
Fix $\sigma<(c-1)/24$ and take $\Delta_j\le0$.
To apply Proposition~\ref{prop:measure-inversion}, we first restrict the $x$-integral in \eqref{eq:measure-slicing} to $(0,r)$ for $0<r<1$, and then take the $r\uparrow1$ limit.
More precisely, define $Z_m^{(r)}$ by
\[
 Z_m^{(r)}(q)|z'(q)|^2\,d^2q
 :=\int_0^r\!\int_0^1 A_L(x)A_R(y)\,\mu_{x,y}(dq)\,dy\,dx.
\]
By \eqref{eq:schwarz-nome}, this measure is supported on $|q|\le\sqrt r$ and increases to $Z_m(q)|z'(q)|^2\,d^2q$ as $r\uparrow1$.

For $j\in\mathbb Z$ and $\Delta$ on the contour $\mathcal C_j$ of Theorem~\ref{thm:block-inversion}, take $\Phi$ as in \eqref{eq:complementary-test}.
Applying \eqref{eq:measure-slicing}, \eqref{eq:Jxy-continuous} and \eqref{eq:radial-three-point} gives
\begin{equation}\label{eq:fc-full-transform}
 \begin{aligned}
 &\lim_{r\uparrow1}\int_{\mathbb D^\times}
 \mathcal F^{26-c}(q;1-\Delta;\underline{\Delta}^\vee)
 \mathcal F^{26-c}(\bar q;1-\Delta+j;\underline{\Delta}^\vee)
 Z_m^{(r)}(q)|z'(q)|^2\,d^2q\\
 & \overset{\text{\eqref{eq:measure-slicing}}}{=} \lim_{r\uparrow1}\int_0^r\!\int_0^1 A_L(x)A_R(y)
   \left[\int_{\mathbb D^\times}\Phi(q)\,\mu_{x,y}(dq)\right]dy\,dx\\
 & \overset{\text{\eqref{eq:Jxy-continuous}}}{=} \delta_{j0}\frac{\sqrt\pi}{2\gamma_\kappa}\mathrm R_2(\Delta)
   \iint_{(0,1)^2} A_L(x)A_R(y)
   \mathcal F^{26-c}(q(x);1-\Delta;\underline{\Delta}_L^\vee)
   \mathcal F^{26-c}(q(y);1-\Delta;\underline{\Delta}_R^\vee)\,dx\,dy\\
 & \overset{\text{\eqref{eq:radial-three-point}}}{=} \delta_{j0}\,2\pi^{3/2}\gamma_\kappa
   \frac{\mathrm C_3(\Delta_1,\Delta_2,\Delta)\,\mathrm C_3(\Delta_3,\Delta_4,\Delta)}{\mathrm R_2(\Delta)}
   \mathrm C_1(\Delta)^{m-1}.
 \end{aligned}
\end{equation}

To justify the first equality, note that the conformal radii at $0$ and $z$ are at most $4|z|$ by Koebe's theorem.
Thus $Z_m(q)=O(|z(q)|^{-2(\Delta_1+\Delta_2)})$ near zero and $Z_m$ is locally bounded on $\mathbb D^\times$.
Since $|a_c(q;\underline{\Delta})|\sim |z(q)|^{-\Delta_1-\Delta_2}$ at zero and $\sigma<0$, we have
\[
 \int_{\mathbb D^\times}|q|^{-2\sigma}\,\lambda_r(dq)<\infty,\qquad
 \lambda_r(dq)=\frac{Z_m^{(r)}(q)}{|q\,a_c(q;\underline{\Delta})|^2}\,d^2q.
\]
On $\mathcal C_j$ the normalized powers in \eqref{eq:measure-transform-fwd} have modulus $|q|^{|j|-2\sigma}$, so Lemma~\ref{lem:dual-elliptic-bound} justifies Fubini's theorem for each $r$.

For the limit in the second equality, we claim that for $\Re \Delta=\sigma$,
\[
 \left|\mathrm R_2(\Delta)\mathcal F^{26-c}(q(x);1-\Delta;\underline{\Delta}_L^\vee)\right|
 \le \mathrm R_2(\sigma)\mathcal F^{26-c}(q(x);1-\sigma;\underline{\Delta}_L^\vee).
\]
Indeed, take $j=0$ in \eqref{eq:Jxy-continuous} and let $y\downarrow0$ with $x$ fixed.
On $|q|\le\sqrt{xy}$, the modulus of the product of blocks at $\Delta$ is at most $1+o(1)$ times the product at $\sigma$ by \eqref{eq:z-block-def}.
The bound follows by positivity of $\mu_{x,y}$ after dividing both sides by $y^{\Delta_3+\Delta_4-1-\sigma}$ and using the same expansion for the right disk.
The analogous bound holds for the right disk.
The disk blocks at $\sigma$ are nonnegative by \eqref{eq:Jxy-continuous} with $j=0$ and the same limit.
Hence \eqref{eq:radial-three-point} at $\sigma$ gives absolute convergence of both disk integrals on $\Re \Delta=\sigma$ and justifies the limit for $j=0$.
For $j\ne0$ the inner integral vanishes for every $x,y$.

We apply Proposition~\ref{prop:measure-inversion} to $\lambda_r$ by first restricting to $|q|\ge\delta$ and then letting $\delta\downarrow0$.
Indeed, every term in the proof of that proposition contains the input factor $|q|^{-2\sigma}$, so the same summable bounds apply with the preceding moment in place of the total mass.
By \eqref{eq:normalized-factorization} the transform in \eqref{eq:measure-transform-fwd} is $16^{2\Delta-j}$ times the first integral in \eqref{eq:fc-full-transform} before the limit.
Only $j=0$ contributes, even at fixed $r$.

To pass to the limit in the inversion integral, use the preceding bound for the truncated $x$-integral and evaluate the full $y$-integral by \eqref{eq:radial-three-point}.
This bounds the first integral in \eqref{eq:fc-full-transform} uniformly in $r$ by
\[
 C_\sigma\left|\frac{\mathrm C_3(\Delta_3,\Delta_4,\Delta)}{\mathrm R_2(\Delta)}\right|
 \le C(1+|P|)^N e^{-\pi(\beta-\beta^{-1})|\Im P|},\qquad P^2=\Delta-\frac{c-1}{24}.
\]
The last inequality follows from \eqref{eq:R2-def} and the Barnes asymptotic in \cite[eqs.~(4.4)--(4.6) and p.~21]{JSW26}.
Since $\beta>1$ and $|\Im P|\sim\sqrt{|\Im \Delta|/2}$, this bound is integrable.

By Lemma~\ref{lem:elliptic-bound}, we may therefore let $r\uparrow1$ in \eqref{eq:measure-transform-inv}.
Using \eqref{eq:normalized-factorization} and $2\pi^{3/2}\gamma_\kappa/(2\pi^2)=\mathrm C_1'(0)/(2\pi)$ gives
\[
 Z_m(q)=\frac{\mathrm C_1'(0)}{2\pi i}
 \int_{\sigma+i\mathbb R}
 \frac{\mathrm C_3(\Delta_1,\Delta_2,\Delta)\,\mathrm C_3(\Delta_3,\Delta_4,\Delta)}{\mathrm R_2(\Delta)}
 \mathrm C_1(\Delta)^{m-1}\mathcal B_\Delta^c(q;\underline{\Delta})\,d\Delta.
\]
This weak identity holds pointwise since the integral converges locally uniformly and $Z_m$ is continuous.
Indeed, under the coupling by the same CLE, moving $z$ within its outermost singleton domain preserves the essential loops and their transported classes, so continuity follows by dominated convergence.

Finally, the integral is holomorphic for $\Re \Delta_i<\Delta_*$.
The Barnes formula \cite[eq.~(4.4)]{JSW26} is even in each $P_i$ with $P_i^2=\Delta_i-\frac{c-1}{24}$, and the first possible poles are at $P_i=\pm1/(4\beta)$.
The sectorial Stirling estimate used above is locally uniform in the external weights, with each $16^\Delta\mathrm C_3(\Delta_a,\Delta_b,\Delta)$ bounded by $C(1+|P|)^N e^{-\pi(\beta+\beta^{-1})|\Im P|}$.
To extend the expectation, choose deterministic upper bounds $M_i$ for the four conformal radii at fixed $q$.
After multiplication by $\prod_i M_i^{2\Delta_i}$, its Taylor coefficients at any real $\underline{\Delta}^0<0$ are nonnegative since $\log(M_i/\mathrm{CR}(\eta_i,z_i))\ge0$.
The Taylor series of the integral converges for $|\Delta_i-\Delta_i^0|<\Delta_*-\Delta_i^0$, so Tonelli's theorem gives finiteness and equality for $\Delta_i^0\le \Delta_i<\Delta_*$.
Varying $\underline{\Delta}^0$ gives the result for all real $\Delta_i<\Delta_*$.
Domination by slightly larger real weights gives holomorphy of the expectation, so the identity theorem extends \eqref{eq:fixed-class-formula} to the stated domain.
\end{proof}

\providecommand{\Tr}{\operatorname{Tr}}
\providecommand{\CB}{\operatorname{CB}}
\providecommand{\id}{\operatorname{id}}
\providecommand{\Vir}{\operatorname{Vir}}
\providecommand{\Hom}{\operatorname{Hom}}
\providecommand{\End}{\operatorname{End}}
\providecommand{\rank}{\operatorname{rank}}
\providecommand{\Gm}{\mathrm G}

\section{BPZ equations for degenerate CLE observables}
\label{sec:bpz}
In this section we prove that the CLE four-point observable
$F_{R,L}$ introduced in Section~\ref{sec:intro:zero-height} satisfies the BPZ equations of order $RL$ at the second
marked point (Proposition~\ref{prop:sphere}). We first express the essential-loop
weight as a normalized trace on the dual space of four-point
conformal blocks (Section~\ref{sec:H0:observables}). By a partial exploration of the CLE
around $z_2$, we reduce the problem to multiple
SLE partition functions in a disk with a marked interior point (Section~\ref{sec:H0:exploration}).
These partition functions are the coefficients of
a single vector in a finite-dimensional space, on which each
exterior configuration defines a linear functional by gluing.
We identify this vector with a Virasoro matrix element and deduce
the disk BPZ equations from the level-$RL$ singular vector
(Section~\ref{sec:comparison}). Finally, we use Ward identities to deduce the sphere
equations from the disk equations (Section~\ref{sec:H0:sphere}).

\subsection{The weight of essential loops as a trace}\label{sec:H0:observables}
Throughout this section we assume that $g=\beta^2=4/\kappa$
is irrational and $\Re p_i>0$ for $i=1,3,4$, where $p_i=-2\Delta_i$ and
$\Delta_i=\Delta(P_i)$. We take $(z_1,z_2,z_3,z_4)=(0,z,1,\infty)$.
Fix positive integers $R,L$ and set
\[
 P_2=X_{R,L}=\tfrac12(L\beta^{-1}-R\beta),
 \qquad \Delta_2=\Delta_{R,L},\qquad p_*=-2\Delta_2.
\]
We call $(R,L)$ \emph{admissible} if $p_*>0$. Put
\[
 I_a=\{1-a,3-a,\ldots,a-1\},\qquad
 d_\sigma=\tfrac12(u\beta-v\beta^{-1})\quad(\sigma=(u,v)\in I_R\times I_L),
\]
and $w(P)=2\cos(2\pi\beta P)$.
Write $E$ for the essential multicurve and $N=\# E$. On the four-punctured sphere, $E$ is empty or $m$ parallel copies of an essential curve $C$ pairing $2$ with $j(C)$.
Recall from Section~\ref{sec:intro:zero-height} that
\[
 F_{R,L}(\underline{\Delta};z)=\E_\kappa\bigl[W_{\underline{\Delta}}\,n^{-N}\tau_{P_{j(C)}}(N)\bigr],
 \qquad
 \tau_P(m)=\frac1{RL}\sum_{\sigma\in I_R\times I_L}w(P+d_\sigma)^m;
\]
for $E=\varnothing$ the last factor is $\tau_P(0)=1$.
We write the weight $\tau_{P_{j(C)}}(N)$ of the
essential loops as a trace of loop operators; see Corollary~\ref{cor:trace}.

\paragraph{The four-point block space.}
Let $\mathcal P_z$ be the monic BPZ operator of order $RL$
associated with the level-$RL$ singular vector of the Verma module of
highest weight $\Delta_2$. It has regular singularities at $0,1,\infty$, and
its coefficients depend holomorphically on the external momenta.
Fix $z_0\in(0,1)$ and set
\[
 \CB_{R,L}=\ker_{z_0}\mathcal P_z,\qquad
 \mathcal H_{R,L}=\CB_{R,L}^*.
\]
Since $z_0$ is an ordinary point, the initial values
\[
 f\longmapsto\bigl(f^{(k)}(z_0)\bigr)_{0\le k<RL}
\]
identify $\CB_{R,L}$ with $\C^{RL}$ for all external momenta.

For $j=1,3,4$, the degenerate fusion rule gives the intermediate
momenta in the channel pairing $z_2$ with $z_j$:
\[
 P^{(j)}_\sigma=P_j+d_\sigma,\qquad
 \sigma\in I_R\times I_L.
\]
We call the channel \emph{nonresonant} if the weights $\Delta(P^{(j)}_\sigma)$
are pairwise distinct modulo $\Z$. This holds for generic $P_j$. Put
\[
 \lambda^{(j)}_\sigma=\Delta(P^{(j)}_\sigma)-\Delta_j-\Delta_2.
\]
In a nonresonant channel, the normalized Frobenius solutions are
characterized by
\[
\begin{aligned}
 f^{(1)}_\sigma(z)&=z^{\lambda^{(1)}_\sigma}\bigl(1+O(z)\bigr),\\
 f^{(3)}_\sigma(z)&=(1-z)^{\lambda^{(3)}_\sigma}\bigl(1+O(1-z)\bigr),\\
 f^{(4)}_\sigma(z)&=z^{-2\Delta_2}(1/z)^{\lambda^{(4)}_\sigma}\bigl(1+O(1/z)\bigr).
\end{aligned}
\]
Here each $O(\cdot)$ denotes a convergent power series in the local coordinate without constant term.
The exponents follow from the fusion polynomial
\cite[Eqs.~(2.13)--(2.14), with $b=i\beta$]{CCY19}. We continue the
first two families along $(0,1)$ and the third from $z>1$ through the
upper half-plane, taking real logarithms in the respective positive
local coordinates. By Frobenius theory, each family forms a basis of
$\CB_{R,L}$ and depends holomorphically on the external momenta on its
nonresonant locus. Denote the corresponding dual basis by
$(e^{(j)}_\sigma)_\sigma$.

\paragraph{Loop operators.}
On the marked sphere $\Sigma$, let $C_1,C_3,C_4$ bound thin neighborhoods of $[0,z_0]$, $[z_0,1]$ and the lower semicircle from $0$ to $1$, respectively; each separates the pair $\{2,j\}$ from the other two marks.
Let $\mathcal S_{\boldsymbol n}(\Sigma)$ be the Kauffman
bracket skein algebra of the four-punctured sphere with parameter
$A_{\rm sk}=e^{\pi ig/2}$, where contractible loops have weight $n$ and loops surrounding only $z_i$ have weight $n_i=w(P_i)$.
The product $xy$ stacks $x$ above $y$. Put
\[
 q_0=A_{\rm sk}^2,\qquad n=-q_0-q_0^{-1},\qquad
 \alpha_*=n_2=(-1)^L(q_0^R+q_0^{-R}).
\]
\begin{proposition}\label{prop:loop}
There is a holomorphic family of representations
$\rho=\rho_{R,L}^{\mathrm{CB}}:\mathcal S_{\boldsymbol n}(\Sigma)\to\End(\mathcal H_{R,L})$,
parametrized by $(P_1,P_3,P_4)\in\C^3$, with
\[
 \rho(C_j)e^{(j)}_\sigma=w(P^{(j)}_\sigma)e^{(j)}_\sigma
\]
on the nonresonant locus. It is covariant under label-preserving mapping classes: for each such class $f$, the representations $\rho\circ f$ and $\rho$ are conjugate.
\end{proposition}
\begin{proof}
The three channel operators are the Verlinde loop operators
associated with the $(2,1)$-degenerate representation
\cite[Sections~3--4]{Gai14}.
The skein relations follow from the braiding of two $(2,1)$-degenerate
fields, and the mapping class covariance follows from the analytic
continuation of conformal blocks.
The extension across resonant parameters follows from the
skein commutation relations \cite[Theorem~2.16]{CS21} and
Hartogs' theorem.
\end{proof}

\begin{corollary}\label{cor:trace}
Let $E$ be empty or $m\ge1$ parallel copies of an essential simple
curve $C$. Then for all $(P_1,P_3,P_4)\in\C^3$,
\begin{equation}\label{eq:trace}
 \frac1{RL}\Tr\rho(E)=
 \begin{cases}1 & E=\varnothing,\\
 \tau_{P_{j(C)}}(m)& E=mC.\end{cases}
\end{equation}
Consequently, if $(R,L)$ is admissible and $\Re\Delta_i<0$ for $i=1,3,4$, the following
expectation converges absolutely and
\begin{equation}\label{eq:H0:degenerate-observable}
 F_{R,L}(\underline{\Delta};z)=\frac1{RL}\E_\kappa
 [W_{\underline{\Delta}}(z)n^{-N}\Tr\rho(E)].
\end{equation}
\end{corollary}
\begin{proof}
For $E=mC$, let $j=j(C)$. Since $C$ is the image of
$C_j$ under a label-preserving mapping class,
Proposition~\ref{prop:loop} gives, on the nonresonant locus,
\[
 \Tr\rho(E)=\Tr(\rho(C_j)^m)
 =\sum_{\sigma\in I_R\times I_L}w(P_j+d_\sigma)^m
 =RL\,\tau_{P_j}(m).
\]
The identity extends to all external momenta by holomorphic
continuation.
\end{proof}

\paragraph{The BPZ equations.}
Write $\mathcal P_{\bar z}$ for the operator obtained
from $\mathcal P_z$ by replacing $z,\partial_z$ with
$\bar z,\partial_{\bar z}$ while keeping the weights fixed.
Our main result in this section is the following.
\begin{proposition}\label{prop:sphere}
If $(R,L)$ is admissible and $\Re \Delta_i<0$ for $i=1,3,4$, then
$\mathcal P_z F_{R,L}=\mathcal P_{\bar z}F_{R,L}=0$.
\end{proposition}
We prove Proposition~\ref{prop:sphere} in Section~\ref{sec:H0:sphere}.

\subsection{Partial exploration of the CLE}\label{sec:H0:exploration}
We express $F_{R,L}$ in terms of marked multiple SLE
partition functions by conditioning on a partial exploration
of the CLE around $z_2$.
Assume that $(R,L)$ is admissible.

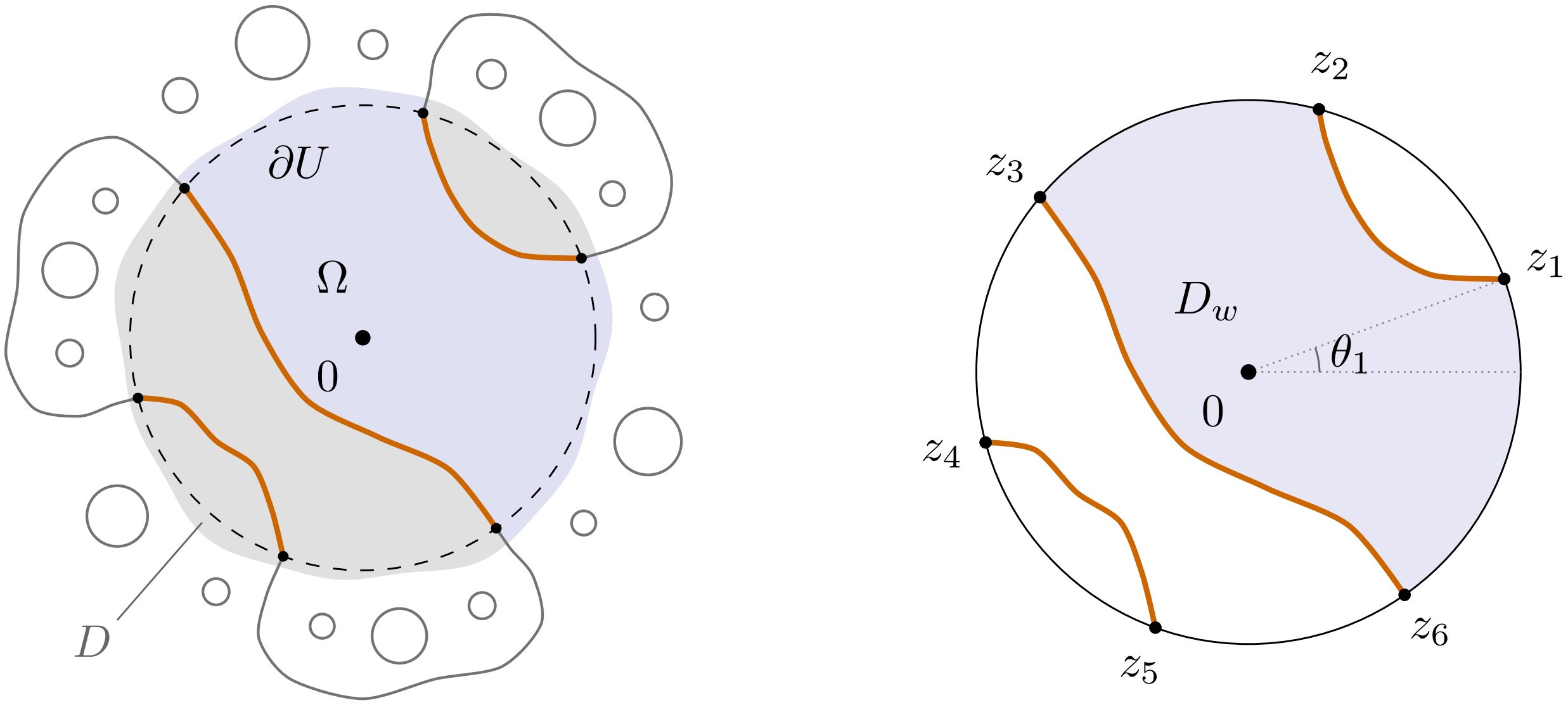
\begin{figure}[t]
\centering
\tikzset{
  markpt/.style={circle,fill=black,inner sep=1.2pt},
  cleloop/.style={black!55,line width=0.6pt},
  dloop/.style={orange!80!black,line width=1.2pt},
  every picture/.append style={font=\small}
}
\resizebox{.43\textwidth}{!}{\begin{tikzpicture}[scale=0.78]
\begin{scope}
\clip plot[domain=0:360,samples=181,smooth] (\x:{2.3*(1.055+0.025*sin(5*\x)+0.012*sin(11*\x+57))}) -- cycle;
\fill[black!12] (-3,-3) rectangle (3,3);
\fill[blue!60!black!12] plot[smooth] coordinates {(20:2.3) (1.55,0.82) (1.12,1.07) (0.85,1.45) (0.66,1.93) (75:2.3)}
  -- (75:3) arc[start angle=75,end angle=140,radius=3]
  -- plot[smooth] coordinates {(140:2.3) (-1.3,0.8) (-1.0,0.05) (-0.55,-0.62) (0.15,-0.98) (0.85,-1.3) (305:2.3)}
  -- (305:3) arc[start angle=-55,end angle=20,radius=3] -- cycle;
\end{scope}
\draw[dashed] (0,0) circle (2.3);
\foreach \a in {20,140,250} \draw[cleloop,rotate=\a] plot[smooth] coordinates {(0:2.3) (-0.5:2.72) (1:3.15) (8:3.45)
  (20:3.57) (32:3.45) (43:3.53) (52:3.33) (55.5:2.9) (55:2.55) (55:2.3)};
\foreach \a/\d/\s in {47/2.97/0.27,30/2.85/0.12,64/2.9/0.14,167/2.97/0.27,152/2.88/0.12,183/2.9/0.13,277/2.97/0.27,
  262/2.88/0.12,294/2.9/0.13,107/3.05/0.36,88/2.9/0.14,127/3.0/0.17,216/3.0/0.3,240/2.9/0.13,340/3.0/0.33,320/2.85/0.12,
  6/2.9/0.13} \draw[cleloop] (\a:\d) circle (\s);
\draw[dloop] plot[smooth] coordinates {(20:2.3) (1.55,0.82) (1.12,1.07) (0.85,1.45) (0.66,1.93) (75:2.3)};
\draw[dloop] plot[smooth] coordinates {(140:2.3) (-1.3,0.8) (-1.0,0.05) (-0.55,-0.62) (0.15,-0.98) (0.85,-1.3) (305:2.3)};
\draw[dloop] plot[smooth] coordinates {(195:2.3) (-1.80,-0.66) (-1.45,-1.02) (-1.08,-1.27) (-0.90,-1.70) (250:2.3)};
\foreach \a in {20,75,140,195,250,305} \fill (\a:2.3) circle[radius=1.5pt];
\node[markpt,label=below left:{$0$}] at (0,0) {}; \node at (-0.3,0.6) {$\Omega$}; \node at (110:1.85) {$\partial U$};
\draw[black!60] (229:2.42) -- (229:3.7) node[below left,inner sep=1pt] {$D$};
\end{tikzpicture}}
\hfill
\resizebox{.43\textwidth}{!}{\begin{tikzpicture}[scale=0.9]
\fill[blue!60!black!10] (305:2.3) arc[start angle=-55,end angle=20,radius=2.3]
  -- plot[smooth] coordinates {(20:2.3) (1.55,0.82) (1.12,1.07) (0.85,1.45) (0.66,1.93) (75:2.3)}
  arc[start angle=75,end angle=140,radius=2.3]
  -- plot[smooth] coordinates {(140:2.3) (-1.3,0.8) (-1.0,0.05) (-0.55,-0.62) (0.15,-0.98) (0.85,-1.3) (305:2.3)};
\draw (0,0) circle (2.3);
\draw[black!45,densely dotted] (0,0) -- (0:2.3) (0,0) -- (20:2.3);
\draw[black!60] (0.6,0) arc[start angle=0,end angle=20,radius=0.6]; \node at (10:0.88) {$\theta_1$};
\draw[dloop] plot[smooth] coordinates {(20:2.3) (1.55,0.82) (1.12,1.07) (0.85,1.45) (0.66,1.93) (75:2.3)};
\draw[dloop] plot[smooth] coordinates {(140:2.3) (-1.3,0.8) (-1.0,0.05) (-0.55,-0.62) (0.15,-0.98) (0.85,-1.3) (305:2.3)};
\draw[dloop] plot[smooth] coordinates {(195:2.3) (-1.80,-0.66) (-1.45,-1.02) (-1.08,-1.27) (-0.90,-1.70) (250:2.3)};
\foreach \a/\k in {20/1,75/2,140/3,195/4,250/5,305/6}{\fill (\a:2.3) circle[radius=1.5pt]; \node at (\a:2.68) {$z_{\k}$};}
\node[markpt,label=below left:{$0$}] at (0,0) {}; \node at (-0.35,0.6) {$D_w$};
\end{tikzpicture}}
\caption{Left, the exploration outside $U$ (dashed circle).
The revealed segments are gray and the unexplored component $D$ is shaded.
The orange chords join the endpoints of these segments, and $\Omega$ is the component containing $0$.
Right, the disk after uniformization, with link pattern $(12)(36)(45)$ and marked face $D_w$.}
\label{fig:exploration}
\end{figure}

\paragraph{Partial exploration.}
Let $O_i$ be the side containing $z_i$ of its outermost surrounding loop $\eta_i$ (as in the Introduction).
Set $r_i=\CR(O_i,z_i)$, with the usual coordinate $1/t$ at infinity.
Move the degenerate mark to $0$ and use coordinates $(z_2,z_1,z_3,z_4)=(0,y,b,\infty)$ with $\min(|y|,|b|)\ge2\varrho$, $U=B(0,\varrho)$.
Let $D_{i,0}=O_i\supset D_{i,1}\supset\cdots$ be the nesting chain at $z_i$, and
$r_{i,k}=\CR(D_{i,k},z_i)$.
Stop the fourth chain at
\[
 T_4=\inf\{k:\overline{D_{4,k}}\cap\overline U=\varnothing\},\qquad
 \eta_\infty=\partial D_{4,T_4},\qquad
 G=\widehat{\C}\setminus\overline{D_{4,T_4}}.
\]
Choose a domain $V$, depending only on $G$, with $\overline U\subset V\Subset G\cap B(0,1.1\varrho)$. Set
\[
 T_2=\inf\{k:\overline{D_{2,k}}\subset U\},\qquad
 T_i=\inf\{k:\overline{D_{i,k}}\cap\overline V=\varnothing\}\quad(i=1,3).
\]
Reveal in $G$ the maximal loop segments disjoint from $U$ that meet $G\setminus V$, including entire loops \cite[Definition~1.11]{AMY25}.
Denote the $\sigma$-algebra generated by these segments (including the opposite side) by $\mathcal F_{\rm out}$.
The remaining component $D$ satisfies $U\subset D\subset V$.
Uniformize $D$ by the conformal map $f_D:D\to\D$ with $f_D(0)=0$, $f_D'(0)>0$.
The finitely many distinct endpoints of these segments on $\partial D$ \cite[Lemma~3.18]{AMY25} become
$z_k=e^{i\theta_k}$, $1\le k\le 2d$, in cyclic order.
The exterior pairing is $\varpi$.
See Figure~\ref{fig:exploration}. The selection of $\eta_\infty$ is determined by $\mathcal F_{\rm out}$ \cite[Proposition~7.2]{ACSW24}.

\paragraph{The conditional law of the chords.}
For a noncrossing interior pairing $\pi$, denote the pure multiple-SLE law
and partition function by $\mathbb P_\pi,Z_\pi$ (with the cascade normalization
of \cite{PW19}); put $Q_\pi=Z_\pi\mathbb P_\pi$.
For $d=0$ use $Z_\varnothing=1$ and the unit mass at the empty configuration.
Conditional on $\mathcal F_{\rm out}$, the uniformized chords have law
\begin{equation}\label{eq:chord}
 \mathbb P_\varpi=\mathcal Z_\varpi^{-1}\sum_\pi n^{\ell(\varpi,\pi)}Q_\pi,\qquad
 \mathcal Z_\varpi=\sum_\pi n^{\ell(\varpi,\pi)} Z_\pi,
\end{equation}
where $\ell(\varpi,\pi)$ is the number of closed loops after gluing. Given the chords, the
faces carry independent nested CLEs. This follows from the
two-chord resampling rule \cite[Theorems~1.6 and~1.12]{AMY25} and the bichordal odds \cite[Theorem~1]{MW18}. In particular, the linking probabilities are
$n^{\ell(\varpi,\pi)}Z_\pi/\mathcal Z_\varpi$ for $8/3<\kappa<4$, which are also the conjectural limits of the connection probabilities for critical loop $O(n)$ models~\cite[Conjecture 1.2]{FLPW24}.

\paragraph{Optional stopping.}
Let $a$ be the conformal radius of the first surrounding loop at $0$ of the nested $\CLE_\kappa$ on $\D$. Then \cite[Theorem~1]{SSW09} gives
\begin{equation}\label{eq:moment}
 m(p)=\E^\D_\kappa[a^p]=C_1(-p/2)
 =\frac{\cos(\pi(g-1))}{\cos(\pi\sqrt{(g-1)^2-2gp})},\qquad
 n/m(p_i)=n_i.
\end{equation}
Put $m_i=m(p_i)$. By the domain Markov property of CLE and \eqref{eq:moment},
\[
 X_{i,k}=m_i^{-k}r_{i,k}^{p_i}
\]
is a martingale. The random variables $N,T_1,\ldots,T_4$ have all
exponential moments, locally uniformly in the marked configuration.
Since $|\tau_P(m)|\le(2\cosh(2\pi\beta\Im P))^m$, the product of
$n^{-N}\Tr\rho(E)$ and $\sup_{k\le T_i}|X_{i,k}|$, $1\le i\le4$, is integrable.
The essential multicurve is exterior to the $O_i$.
Applying optional stopping at $z_1,z_2,z_3$ conditionally on the exploration at $z_4$, and then at $z_4$, we get
\begin{equation}\label{eq:stopped}
 F_{R,L}=\frac1{RL}\E_\kappa\left[n^{-N}\Tr\rho(E)\prod_i X_{i,T_i}\right].
\end{equation}

\paragraph{Multiple SLE with a marked point.}
Let $\mathcal M_{2d}$ be the noncrossing pairings of $2d$ points on the circle
with one complementary face marked. Thus $|\mathcal M_{2d}|=\binom{2d}{d}$.
For $w\in\mathcal M_{2d}$ write $\pi(w)$ for its pairing and $D_w$ for its
marked face. On $\mathcal C_{2d}=\{\theta_1<\cdots<\theta_{2d}<\theta_1+2\pi\}$ define
\begin{equation}\label{eq:H0:SLE-functions}
 A_w(\theta,p)=m(p)\int_{\{0\in D_w\}}\CR(D_w,0)^p\,Q_{\pi(w)}(d\Gamma),
 \qquad \Re p>0,
\end{equation}
with $\mathcal M_0=\{\varnothing\}$ and $A_\varnothing(p)=m(p)$.
For $d\ge1$ and $w\in\mathcal M_{2d}$, all angular derivatives
of $A_w(\theta,p)$ are holomorphic in $p$ for $\Re p>0$ and locally
bounded on $\mathcal C_{2d}\times\{\Re p>0\}$. We use this regularity
in Section~\ref{sec:H0:sphere}.

Let $e$ be the configuration of the revealed segments and loops outside $D$, viewed up to isotopy
fixing the $2d$ endpoints and the other three punctures, in a marking fixed independently of $\theta$.
We call $e$ the exterior configuration.
Factor out the closed loops that are contractible or surround a single marked point. Write $e_2$
for the number of closed essential loops in $e$. Gluing $w$ to $e$ gives a
skein $\operatorname{cl}_e w$ by placing mark $2$ in the marked face.
For a skein $x$ put
\begin{equation}\label{eq:H0:completion-coefficients}
 A_e^{[x]}(\theta)=\frac{n^{-e_2}}{RL}\sum_{w\in\mathcal M_{2d}} A_w(\theta,p_*)\Tr\bigl(\rho(x)\rho(\operatorname{cl}_e w)\bigr),
\end{equation}
and write $A_e=A_e^{[1]}$.
Let $b_i$ be the number of
closed loops in $e$ surrounding $z_i$ alone strictly before stopping, and put
\[
 B_{\rm out}=\CR(D,0)^{p_*}\prod_i m_i^{-b_i}\prod_{i\ne2}r_{i,T_i}^{p_i}.
\]

\begin{proposition}\label{prop:conditional}
We have
\begin{equation}\label{eq:conditional}
 \frac1{RL}\E_\kappa\left[n^{-N}\Tr\rho(E)\prod_i X_{i,T_i}
       \mid\mathcal F_{\rm out}\right]
 =\frac{B_{\rm out}}{\mathcal Z_\varpi} A_e(\theta).
\end{equation}
Consequently,
\[
 F_{R,L}=\E_\kappa\Bigl[\frac{B_{\rm out}}{\mathcal Z_\varpi}A_e(\theta)\Bigr].
\]
\end{proposition}
\begin{proof}
Let \(c_0,c_{1,i},c_2\) denote the numbers of newly closed contractible loops, loops surrounding \(z_i\) alone, and essential loops, respectively. Let \(E(w)\) be the full essential multicurve after gluing $w$ to $e$. Then
\[
 \ell(\varpi,\pi(w))=c_0+\textstyle\sum_i c_{1,i}+c_2,\quad
 N=e_2+c_2,\quad
 \operatorname{cl}_e w=n^{c_0}\textstyle\prod_i n_i^{c_{1,i}}E(w).
\]
Each newly closed loop intersects both $\partial U$ and $\partial V$,
since it contains a revealed arc. Hence every newly closed loop
surrounding $z_i$ alone occurs before the stopping loop at $z_i$. For $i\ne2$, the
stopping loop itself is measurable w.r.t.~$\mathcal F_{\rm out}$ and $T_i=b_i+c_{1,i}$.
In the face $\Omega=f_D^{-1}(D_w)$ containing $0$, let $J\ge1$ index the first
nested loop whose closed interior lies in $U$. Then $T_2=b_2+c_{1,2}+J-1$.
Optional stopping inside $\Omega$ gives
\[
 \E[m_2^{1-J} r_{2,T_2}^{p_*}\mid\mathcal F_{\rm out},\text{chords}]
 =m_2\CR(\Omega,0)^{p_*}
 =m_2\CR(D,0)^{p_*}\CR(D_w,0)^{p_*}.
\]
Since $n_i=n/m_i$, we have
\[
 n^{\ell(\varpi,\pi(w))-N}\prod_i m_i^{-c_{1,i}}
 =n^{-e_2}n^{c_0}\prod_i n_i^{c_{1,i}} .
\]
Integrating against \eqref{eq:chord} and summing over $w$ gives \eqref{eq:conditional}. The last assertion follows from \eqref{eq:stopped}.
\end{proof}
In the next subsection we prove that $A_e^{[x]}$ satisfies the disk BPZ equations for every exterior configuration $e$ and every skein $x$.

\subsection{The disk BPZ equations}\label{sec:comparison}
We first construct a vector $\mathcal A_d$ formed by the multiple SLE
partition functions $A_w$, and show that $\mathcal A_d$ is equal to a Virasoro matrix element. The
singular vector at level $RL$ then gives the disk BPZ equations for
$\mathcal A_d$, and gluing the exterior configuration implies the same disk BPZ equations for $A_e^{[x]}$.

\paragraph{The space $\mathcal K_d$.}
We work in the category of degenerate Virasoro representations for $\beta^2\notin\mathbb Q$ \cite{CJORY21}. Write
\[
 V_{a,b}=L(c,\Delta(P_{a,b})),\qquad P_{a,b}=\frac{a\beta-b\beta^{-1}}2.
\]
We assign $V_*=V_{R,L}$ to the interior marked point and
$V_\partial=V_{2,1}$ to each of the $2d$ boundary points.
Their highest weights are $\Delta_2$ and
$h_\partial=(6-\kappa)/(2\kappa)$, respectively. Set
\[
 Y_d=V_*\boxtimes V_\partial^{\boxtimes 2d},\qquad
 \mathcal K_d=\Hom(V_*,Y_d),
\]
where $\boxtimes$ denotes the fusion product.
By semisimplicity, we identify $\mathcal K_d^*$ with $\Hom(Y_d,V_*)$
via composition.

Each $w\in\mathcal M_{2d}$ defines a ribbon morphism
$J_d(w)\in\mathcal K_d$ by running a $V_*$-ribbon through its marked
face and labeling its chords by $V_\partial$, with the disk framing.
Its vertical reflection defines $J_d^\vee(w)\in\mathcal K_d^*$. For
$d=0$, both maps send the empty diagram to $\id_{V_*}$.

For $v,w\in\mathcal M_{2d}$, we can glue the two disks along their
boundaries by identifying the corresponding endpoints. This gives the type-B Gram matrix
\[
 \langle J_d^\vee(v),J_d(w)\rangle=\Gm_{v,w}=n^{r(v,w)}\alpha_*^{s(v,w)},
\]
where $s(v,w)$ is the number of loops separating the two marked faces and
$r(v,w)$ is the number of the remaining loops.
By the Virasoro fusion rules \cite{CJORY21} and the type-B Gram
determinant formula \cite[Section~2]{CP09}, we obtain
\begin{equation}\label{eq:rank}
\begin{gathered}
 \rank\Gm=\dim\mathcal K_d=\binom{2d}{d}-\binom{2d}{d-R},\\
 \C\mathcal M_{2d}/\ker\Gm\xrightarrow[\ J_d\ ]{\sim}\mathcal K_d.
\end{gathered}
\end{equation}
Here a binomial coefficient with negative lower index is zero.
In particular, $J_d$ is surjective. Since $\Gm$ has real entries, this
quotient equips $\mathcal K_d$ with a real structure fixing every
$J_d(w)$.

\paragraph{The vectors $\mathcal A_d$ and $\mathcal B_d$.}
With $A_w$ as in \eqref{eq:H0:SLE-functions}, define the $\mathcal K_d$-valued function
\[
 \mathcal A_d(\theta)=\sum_{w\in\mathcal M_{2d}}A_w(\theta,p_*)J_d(w).
\]

We now introduce its counterpart $\mathcal B_d$ on the Virasoro side; see Proposition~\ref{prop:compare} for
their relation. Choose highest-weight vectors $v_*\in V_*$
and $\psi\in V_\partial$ with $\langle v_*|v_*\rangle=1$ and
\[
 \operatorname{ev}\circ\mathcal Y_{V_\partial,V_\partial}(\psi,z)\psi
 =nz^{-2h_\partial}\mathbf1+O(z^{2-2h_\partial}).
\]
For $\varphi\in\mathcal K_d^*$, let $\Psi_\varphi$ be the
product of intertwiners labelled by $\varphi$, with $\psi$ inserted at each
boundary point. Continue from a real fusion tree to $z_k=e^{i\theta_k}$
with tangents $iz_k$. Transport the ribbon label and lift the tangent
arguments along the same path. Under a change of path, the actions
on the label and on the block cancel
\cite[Section~4.2]{CJORY21}, \cite[Remark~2.7 and Theorems~4.23, 6.19]{Moriwaki22}.

For a finite-level vector $\upsilon\in V_*$ put
\[
 F_\varphi[\upsilon](\theta)=\prod_k(iz_k)^{h_\partial}
        \langle v_*|\Psi_\varphi(\boldsymbol z)\upsilon\rangle .
\]
This expression is linear in $\varphi$, so it determines a
unique vector $\mathcal B_d[\upsilon](\theta)\in\mathcal K_d$ by
\begin{equation}\label{eq:vectors}
 \langle\varphi,\mathcal B_d[\upsilon](\theta)\rangle
 =m(p_*)F_\varphi[\upsilon](\theta),\qquad \varphi\in\mathcal K_d^*.
\end{equation}

\paragraph{The disk BPZ equations.}
Let $v_2$ be the highest-weight vector of the Verma module $M_2$ of weight $\Delta_2$, so that $v_*$ is its image in $V_*$.
Normalize the singular vector at level $RL$ by
\begin{equation}\label{eq:a-mu}
 \chi_{R,L}=\sum_{\mu\vdash RL}a_\mu L_{-\mu_1}\cdots L_{-\mu_r}v_2,\qquad
 a_{(1^{RL})}=1.
\end{equation}
The coefficients $a_\mu$ are real, and the image of $\chi_{R,L}$ in $V_*$ is zero. Put
\[
 \mathcal D_j=\sum_{k=1}^{2d}e^{-ij\theta_k}(i\partial_{\theta_k}+jh_\partial),
 \qquad
 \mathcal D^{\rm disk}_{R,L}=\sum_\mu a_\mu \mathcal D_{\mu_1}\cdots \mathcal D_{\mu_r},
\]
and let $\overline{\mathcal D}^{\rm disk}_{R,L}$ be the conjugate operator obtained by replacing $i$ with $-i$ in the above definition.

\begin{proposition}\label{prop:compare}
For every $d\ge0$, we have
\begin{equation}\label{eq:comparison}
 \mathcal A_d(\theta)=\mathcal B_d[v_*](\theta).
\end{equation}
\end{proposition}

\begin{proof}
As explained in Appendix~\ref{sec:appB}, the two
families \((\mathcal A_d)_{d\geq 0}\) and \((\mathcal B_d[v_*])_{d\geq 0}\) agree at $d=0$ and have the same asymptotics as two boundary points merge.
They solve the same second-order elliptic equation~\eqref{eq:Ld} after division by $Z_*$
and satisfy the same upper bound. The uniqueness statement there
gives \eqref{eq:comparison}.
\end{proof}

\begin{corollary}\label{cor:disk-bpz}
For every $d\ge0$,
\begin{equation}\label{eq:disk}
 \mathcal D^{\rm disk}_{R,L}\mathcal A_d=
 \overline{\mathcal D}^{\rm disk}_{R,L}\mathcal A_d=0.
\end{equation}
\end{corollary}
\begin{proof}
For any $\varphi\in\mathcal K_d^*$, the commutation relation
\[
 [L_{-j},\psi(z)]=z^{-j}(z\partial_z+(1-j)h_\partial)\psi(z)
\]
and $\langle v_*|L_{-j}=0$ give $F_\varphi[L_{-j}\upsilon]=\mathcal D_j F_\varphi[\upsilon]$
(conjugate $z_k\partial_{z_k}$ by $\prod_k(iz_k)^{h_\partial}$).
By duality this is $\mathcal D_j\mathcal B_d[\upsilon]=\mathcal B_d[L_{-j}\upsilon]$.
Applying this repeatedly, in the order of the factors in \eqref{eq:a-mu}, and using \eqref{eq:comparison} gives
\[
 \mathcal D^{\rm disk}_{R,L}\mathcal A_d=\mathcal B_d\Bigl[\textstyle\sum_\mu a_\mu L_{-\mu_1}\cdots L_{-\mu_r}v_*\Bigr]=0 ,
\]
since this vector is the image of $\chi_{R,L}$ in $V_*$.
At $p=p_*$, $\mathcal A_d$ is real for the real structure of
\eqref{eq:rank}; conjugation gives the second equation. For $d=0$, the operators $\mathcal D_j$ vanish and the equations are trivial.
\end{proof}

\paragraph{Gluing the exterior configuration.}
We now express $A_e^{[x]}$ in terms of the vector
$\mathcal A_d$ by gluing the exterior configuration $e$ to the disk. Recall the representations $\rho$ in Proposition~\ref{prop:loop}.

\begin{proposition}\label{prop:sew}
For every exterior configuration $e$, there exists a linear map
$\Xi_e:\mathcal K_d\to\End(\mathcal H_{R,L})$, independent of $\theta$,
such that for every skein $x$,
\begin{equation}\label{eq:sewing}
 A_e^{[x]}(\theta)=\frac{n^{-e_2}}{RL}
 \Tr\bigl(\rho(x)\Xi_e(\mathcal A_d(\theta))\bigr).
\end{equation}
Consequently,
\begin{equation}\label{eq:H0:conditional-disk-BPZ}
 \mathcal D^{\rm disk}_{R,L} A_e^{[x]}=
 \overline{\mathcal D}^{\rm disk}_{R,L} A_e^{[x]}=0.
\end{equation}
\end{proposition}
\begin{proof}
We first realize $\rho$ by ribbon diagrams at Kac momenta. Consider external Kac momenta
$P_i=P_{a_i,b_i}$, $i=1,3,4$, for which all three channels are
nonresonant and admit all $RL$ intermediate representations. Writing
$V_i=V_{a_i,b_i}$, the fusion-tree matrix elements satisfy the BPZ
equation and agree up to normalization with the Frobenius solutions of
Section~\ref{sec:H0:observables}
\cite[Theorem~4.23, Corollary~5.12 and Theorem~6.19]{Moriwaki22}. Thus
\[
 \mathcal H_{R,L}\simeq\Hom(V_4,V_1\boxtimes V_*\boxtimes V_3).
\]
With the standard Kauffman bracket normalization, a contractible
$V_\partial$-loop has weight $n$, while a $V_\partial$-meridian around
$V_{a,b}$ acts by $w(P_{a,b})$ \cite{Koshida25,Gai14}. Hence the ribbon
action realizes the three channel operators of
Proposition~\ref{prop:loop} and is covariant under braiding.

Since gluing a fixed exterior ribbon diagram is linear in the interior
morphism, we have
\[
 \ker J_d\subseteq\ker(\rho\circ\operatorname{cl}_e).
\]
Such Kac triples are dense in the real nonresonant locus by
irrationality of $\beta^2$ and the fusion rules. The inclusion
therefore extends to all external momenta by holomorphic continuation.

By \eqref{eq:rank}, the assignment $J_d(w)\mapsto\rho(\operatorname{cl}_e w)$ defines
a linear map $\Xi_e$ on $\mathcal K_d$. Substituting into \eqref{eq:H0:completion-coefficients}
gives \eqref{eq:sewing}. Both equations in \eqref{eq:H0:conditional-disk-BPZ} follow
from Corollary~\ref{cor:disk-bpz} since $\Xi_e$ and the trace are
independent of $\theta$.
\end{proof}

For $x=1$, this gives the disk BPZ equations for $A_e$ in \eqref{eq:conditional}. In the next subsection we use Ward identities to deduce the BPZ equations on the sphere.

\subsection{From disk to sphere BPZ equations}\label{sec:H0:sphere}

We keep the coordinates $(z_2,z_1,z_3,z_4)=(0,y,b,\infty)$, set $\Delta_y=\Delta_1$ and $\Delta_b=\Delta_3$, and write
\[
\mathcal W_j=\sum_{x=y,b}\bigl[-x^{1-j}\partial_x+(j-1)\Delta_xx^{-j}\bigr],
\qquad
\mathcal W_{\boldsymbol\mu}=\mathcal W_{\mu_1}\cdots\mathcal W_{\mu_r}.
\]
Define $\overline{\mathcal W}_j$ by replacing $x$ and $\partial_x$ with $\bar x$ and $\partial_{\bar x}$, respectively, keeping $\Delta_x$ unchanged.

We prove the following form of Proposition~\ref{prop:sphere} in these coordinates.
\begin{proposition}\label{prop:H0:sphere}
Let $a_{\boldsymbol\mu}$ be as in~\eqref{eq:a-mu}. Then for every admissible $(R,L)$ and $\Re p_i>0$ for $i=1,3,4$, we have
\begin{equation}\label{eq:H0:sphere-bpz}
\sum_{|\boldsymbol\mu|=RL}a_{\boldsymbol\mu}\mathcal W_{\boldsymbol\mu}F_{R,L}=0,
\qquad
\sum_{|\boldsymbol\mu|=RL}a_{\boldsymbol\mu}\overline{\mathcal W}_{\boldsymbol\mu}F_{R,L}=0.
\end{equation}
\end{proposition}

We prove Proposition~\ref{prop:H0:sphere} first for $\Re p_4>RL$, so that descendants of level at most $RL$ at $0$ and $\infty$ are integrable. We first derive two Ward identities on the sphere and on the disk; see Lemma~\ref{lem:H0:ward} and Lemma~\ref{lem:H0:disk-ward}. These two Ward identities are related by considering the conditional expectation on the exploration in Section~\ref{sec:H0:exploration}, and both expressions extend holomorphically to $p=p_*$, while the second one vanishes by \eqref{eq:H0:conditional-disk-BPZ}. Applying the stopping identity and varying the radius of $U$ then implies the holomorphic equation in~\eqref{eq:H0:sphere-bpz}, and the antiholomorphic one is similar.

For $u=L_{-\mu_1}\cdots L_{-\mu_r}$ and a simply connected domain $O$ containing $a$, define
\[
F_{u,p}(O,a)
=L_{-\mu_1}\cdots L_{-\mu_r}\mathrm{CR}(O,a)^p,\qquad \overline F_{u,p}(O,a)
=\overline L_{-\mu_1}\cdots \overline L_{-\mu_r}\mathrm{CR}(O,a)^p,
\qquad |u|=\sum_{j=1}^r\mu_j,
\]
where the Virasoro operators $L_{-j}$ act on $O$ as in~\cite[Theorem~1.5]{BJ24} with the coordinate centered at $a$ (see also~\cite[Corollary 4.3]{GQW25}). We will follow the notation of~\cite{BJ24} in this section.
The standard distortion theorem gives $|F_{u,p}(O,a)|\le C_{u,p}\mathrm{CR}(O,a)^{\Re p-|u|}$.
For a stopping time $T$ of the nesting sequence at $z_i$ with exponential moments of all orders, the optional stopping theorem gives
\begin{equation}\label{eq:H0:stopping}
\mathbb E_\kappa\bigl[m(p)^{-T}F_{u,p}(D_{i,T},z_i)\mid O_i\bigr]
=F_{u,p}(O_i,z_i),\qquad \Re p>|u|.
\end{equation}
The same identity holds for $\overline F_{u,p}$.

\paragraph{Ward identities on the sphere and in the disk.}
Put $U=B(0,\varrho)$, and choose $V$ and the stopping times $T_i$ as in Section~\ref{sec:H0:exploration}. For instance, let $f:G\setminus\overline U\to\{1<|z|<R_G\}$
be a conformal map such that $f(\partial U)=\partial\D$,
and take $V$ to be the domain enclosed by
$f^{-1}(\{|z|=\min(R_G,2)^{1/100}\})$.

Write $\widehat D_i=D_{i,T_i}$ and $\hat r_i=\mathrm{CR}(\widehat D_i,z_i)$.
We first take $p_2=p$ with $\Re p>RL$.
For $\Phi=\phi(y,b)A$, where $\phi$ is smooth with compact support in $\{|y|,|b|>2\varrho,\ y\ne b\}$ and $A$ is a bounded function of the loops and loop segments revealed by the partial exploration in Section~\ref{sec:H0:exploration}, differentiable along the flows $P_t^{(k)}$ below, set
\[
\mathcal I_\varrho(u,v,\Phi)
=\int\mathbb E_\kappa\!\left[
H\Phi\prod_{i=1}^4m(p_i)^{-T_i}
F_{u,p}(\widehat D_2,0)\hat r_1^{p_1}\hat r_3^{p_3}
\overline F_{v,p_4}(\widehat D_4,\infty)\right]d^2y\,d^2b.
\]
Here $H=n^{-N}\Tr\rho(E)/(RL)$ as in~\eqref{eq:H0:degenerate-observable}.

Let $v_j(w)=-w^{1-j}$ and $s_j(w)=\varrho^{-2j}w^{j+1}$. For $t\in\mathbb R$, let $P_t^{(1)}$ and $P_t^{(2)}$ be the local flows generated by $v_j+s_j$ and $i(v_j-s_j)$, respectively. Both flows preserve $\partial U$.
For a function $A$ of the loops and loop segments revealed by the partial exploration, let $A_k(t)$ be its value on their images under $P_t^{(k)}$.

\begin{lemma}\label{lem:H0:ward}
Let $\Phi=\phi(y,b)A$ be as above, and let $u,v$ be products of the operators $L_{-k}$, $k\ge1$, with $|u|+j\le RL$ and $|v|+j\le RL$.
Then we have
\begin{align}\label{eq:H0:ward}
\mathcal I_\varrho(L_{-j}u,v,\phi A)
={}&\mathcal I_\varrho\left(
u,v,A(\mathcal W_j^{\mathtt t}
+\varrho^{-2j}\mathcal U_j)\phi
-\frac{\phi}{2}
\left.\frac{d}{dt}\right|_{t=0}
(A_1(t)-iA_2(t))\right)\notag\\
&-\varrho^{-2j}
\mathcal I_\varrho(u,\overline L_{-j}v,\phi A),
\end{align}
where
\begin{align*}
\mathcal W_j^{\mathtt t}
=\sum_{x=y,b}
\bigl[x^{1-j}\partial_x+(\Delta_x-1)(j-1)x^{-j}\bigr],\qquad
\mathcal U_j
=\sum_{x=y,b}
\bigl[-\bar x^{j+1}\partial_{\bar x}
+(\Delta_x-1)(j+1)\bar x^j\bigr].
\end{align*}
\end{lemma}

\begin{proof}
Let $\mathsf M$ be the measure obtained by counting ordered pairs
$(\eta_0,\eta_\infty)$ of CLE loops surrounding $0$ and $\infty$
with disjoint enclosed domains. Let $\Gamma'$ be the CLE configuration restricted to the annular region bounded by $\eta_0$ and $\eta_\infty$, and write
$\xi=(\Gamma',\eta_0,\eta_\infty)$.
Let $S$ be the indicator that $\eta_0,\eta_\infty$ are the stopped
loops. Then we have
\[
\mathcal I_\varrho(u,v,\Phi)
=\int SB_{u,v}\Phi\,d\mathsf M(\xi)\,d^2y\,d^2b,\qquad B_{u,v}:=H\prod_i m(p_i)^{-T_i}
F_{u,p}(\widehat D_2,0)\hat r_1^{p_1}\hat r_3^{p_3}
\overline F_{v,p_4}(\widehat D_4,\infty).
\]

By \cite[Theorem~1.1 and Proposition~7.2]{ACSW24}, we can sample the marginal law of either $\eta_0$ or $\eta_\infty$ first and then sample the nested CLE in its complementary component. We factor each $P_t^{(k)}$ into
maps conformal outside neighborhoods of $0$ and $\infty$ and a
dilation. The conformal restriction property and \cite[Theorem~4.1]{BJ24} (see also~\cite[Proposition~3.15]{GQW25}) give
\begin{align*}
&\frac12\left.\frac{d}{dt}\right|_{t=0}
\int\bigl[
f(P_t^{(1)}\xi,P_t^{(1)}(y),P_t^{(1)}(b))
-if(P_t^{(2)}\xi,P_t^{(2)}(y),P_t^{(2)}(b))
\bigr]\,d\mathsf M(\xi)\,d^2y\,d^2b\\
&=\int f(\xi,y,b)\left[
\frac c{12}\Res_0(v_j\mathcal Sg_2)
+\frac{c\varrho^{-2j}}{12}\overline{\Res_0(v_j\mathcal Sg_4)}
-\sum_{x=y,b}(v_j'(x)+\overline{s_j'(x)})
\right]d\mathsf M(\xi)\,d^2y\,d^2b,
\end{align*}
where $g_2,g_4$ map the domains enclosed by $\eta_0,\eta_\infty$
onto $\mathbb D$ in the coordinates $w$ and $1/w$, respectively.
The sum over $x$ comes from the change of variables in $y,b$.

Since $s_j(w)\partial_w=\varrho^{-2j}v_j(\zeta)\partial_\zeta$
for $\zeta=1/w$, the definition of the Virasoro operators
in \cite{BJ24} and the conformal covariance of $\hat r_1,\hat r_3$
give
\begin{equation*}
\begin{aligned}
&\frac12\left.\frac{d}{dt}\right|_{t=0}
\bigl[
B_{u,v}(P_t^{(1)}\xi,P_t^{(1)}(y),P_t^{(1)}(b))
-iB_{u,v}(P_t^{(2)}\xi,P_t^{(2)}(y),P_t^{(2)}(b))
\bigr]\\
&=B_{L_{-j}u,v}+\varrho^{-2j}B_{u,\overline L_{-j}v}+B_{u,v}\left[
\frac c{12}\mathrm{Res}_0(v_j\mathcal Sg_2)
+\frac{c\varrho^{-2j}}{12}\overline{\mathrm{Res}_0(v_j\mathcal Sg_4)}
-\sum_{x=y,b}\Delta_x(v_j'(x)+\overline{s_j'(x)})
\right].
\end{aligned}
\end{equation*}
Here $S,H,T_i$ are unchanged under the two maps.

Applying the integration by parts formula to $f=SB_{u,v}\phi A$
and cancelling the Schwarzian terms gives
\begin{align*}
\mathcal I_\varrho(L_{-j}u,v,\phi A)
+\varrho^{-2j}\mathcal I_\varrho(u,\overline L_{-j}v,\phi A)=\mathcal I_\varrho\left(
u,v,A(\mathcal W_j^{\mathtt t}+\varrho^{-2j}\mathcal U_j)\phi
-\frac{\phi}{2}(A_1'(0)-iA_2'(0))\right).
\end{align*}
The assumptions $\Re p,\Re p_4>RL$ ensure the integrability
of the descendants considered above.
\end{proof}

\begin{lemma}\label{lem:H0:disk-ward}
For each $w\in\mathcal M_{2d}$ and $u=L_{-\mu_1}\cdots L_{-\mu_r}$, let
\[
A_{w,u}(\boldsymbol\theta,p)
=m(p)\int \mathbf 1_{\{0\in D_w\}}
F_{u,p}(D_w,0)\,Q_{\pi(w)}(d\Gamma).
\]
For $u=1$, we recover $A_{w,1}=A_w$ from \eqref{eq:H0:SLE-functions}. Then for $j\ge1$ and $\Re p>|u|+j$, we have
\[
A_{w,L_{-j}u}=\mathcal D_j A_{w,u}.
\]
\end{lemma}

\begin{proof}
Use the maps $P_t^{(1)},P_t^{(2)}$ above with $\varrho=1$,
extended smoothly inside a closed disk $K\ni0$ contained in $D_w$
so that they fix $0$.
By conformal restriction and the construction of multiple SLE
\cite{Lawler11,PW19}, for a map $P$ conformal outside $K$,
\[
\frac{dP_*Q_{\pi,\boldsymbol\theta}}
{dQ_{\pi,P\boldsymbol\theta}}(P\Gamma)
=\prod_k|P'(z_k)|^{h_\partial}
\exp\left\{\frac c2
[M_{\mathbb D}(P\Gamma,PK)-M_{\mathbb D}(\Gamma,K)]\right\},
\]
where $z_k=e^{i\theta_k}$ and $M_{\mathbb D}(\Gamma,K)$ is the
Brownian loop measure in $\mathbb D$ of loops intersecting both
$\Gamma$ and $K$.
Since $K\subset D_w$, we have $M_{\mathbb D}(\Gamma,K)
=\Lambda^*(\partial D_w,K)-\Lambda^*(\partial\mathbb D,K)$, where $\Lambda^*$ is the renormalized Brownian loop measure.
Let $g_w:D_w\to\mathbb D$ be the normalized conformal map.
Applying the variational formula for the Brownian loop measure in
\cite[Sections~4.2--4.3]{BJ24} (see also \cite[Section 3]{GQW25}) to the two terms and using
$\mathcal Sg_{\mathbb D}=0$, we obtain
\[
\frac c4\left.\frac{d}{dt}\right|_{t=0}
\left[M_{\mathbb D}(P_t^{(1)}\Gamma,P_t^{(1)}K)
-iM_{\mathbb D}(P_t^{(2)}\Gamma,P_t^{(2)}K)\right]
=\frac c{12}\Res_0(v_j\mathcal Sg_w).
\]
Writing $\theta_k^{(a)}(t)=\arg P_t^{(a)}(z_k)$, we also have
\begin{align*}
\frac12\left.\frac{d}{dt}\right|_{t=0}
(\theta_k^{(1)}(t)-i\theta_k^{(2)}(t))
&=\frac{v_j(z_k)}{iz_k},\\
\frac12\left.\frac{d}{dt}\right|_{t=0}
\bigl(\log|(P_t^{(1)})'(z_k)|
-i\log|(P_t^{(2)})'(z_k)|\bigr)
&=v_j'(z_k)-v_j(z_k)/z_k.
\end{align*}

Differentiating the restriction identity and using the definition
of the Virasoro operators in \cite[Eq.~(1.15)]{BJ24},
the Schwarzian terms cancel, giving
\begin{align*}
m(p)\int\mathbf1_{\{0\in D_w\}}
F_{L_{-j}u,p}(D_w,0)\,Q_{\pi(w)}(d\Gamma)&=\sum_k\left[
\frac{v_j(z_k)}{iz_k}\partial_{\theta_k}
+h_\partial\bigl(v_j'(z_k)-v_j(z_k)/z_k\bigr)
\right]A_{w,u}\\
&=\sum_k e^{-ij\theta_k}
(i\partial_{\theta_k}+jh_\partial)A_{w,u}
=\mathcal D_j A_{w,u}.
\end{align*}
The condition $\Re p>|u|+j$ ensures the integrability of the
descendants.
\end{proof}

\paragraph{Conditioning on the exploration and analytic continuation.}
For fixed $\varrho$, define the operator $\mathcal T_j$
on test functions $\Phi=\phi(y,b)A$ by
\[
\mathcal T_j(\phi A)
=A(\mathcal W_j^{\mathtt t}
+\varrho^{-2j}\mathcal U_j)\phi
-\frac{\phi}{2}\left.\frac{d}{dt}\right|_{t=0}
\bigl(A_1(t)-iA_2(t)\bigr),
\]
and extend it by linearity.
Here $A_1(t)$ and $A_2(t)$ are as in
Lemma~\ref{lem:H0:ward}.

\begin{proposition}\label{prop:H0:continuation}
Suppose $\Re p_4>RL$, $M>0$, and that $A$ vanishes unless $D$ has at most $M$ boundary points and its angular gaps $\theta_{k+1}-\theta_k$ are bounded below by a fixed positive constant.
Then the function
\[
S(p)=\sum_{|\boldsymbol\mu|=RL}a_{\boldsymbol\mu}
\mathcal I_\varrho(L_{-\mu_1}\cdots L_{-\mu_r},1,\Phi),
\qquad \Re p>RL,
\]
extends holomorphically to $\Re p>0$ and satisfies $S(p_*)=0$.
\end{proposition}

\begin{proof}
Using Lemma~\ref{lem:H0:ward} iteratively, we have
\begin{align}\label{eq:H0:continued-ward}
S(p)=\sum_{\boldsymbol\mu}a_{\boldsymbol\mu}
\sum_{J\subset\{1,\ldots,r\}}
(-1)^{|J|}\varrho^{-2\sum_{j\in J}\mu_j}\mathcal I_\varrho\left(
1,\overline L_{-\mu_{j_s}}\cdots\overline L_{-\mu_{j_1}},
\mathcal T_{\mu_{k_t}}\cdots\mathcal T_{\mu_{k_1}}\Phi
\right),
\end{align}
where $J=\{j_1<\cdots<j_s\}$ runs over the subsets of $\{1,\ldots,r\}$ and $\{k_1<\cdots<k_t\}$ is its complement.
Given the exploration and the chords, let $\Omega$ be the
component containing $0$, and let $\Omega_0\supset\Omega_1\supset\cdots$ be the domains enclosed by the successive CLE loops in $\Omega$ surrounding $0$. For $T_\Omega=\inf\{k:\overline{\Omega_k}\subset U\}$,
\eqref{eq:H0:stopping} gives
\[
\mathbb E_\kappa[m(p)^{-T_\Omega}F_{u,p}(\Omega_{T_\Omega},0)
\mid\text{exploration and chords}]
=m(p)F_{u,p}(\Omega,0).
\]
By Lemma~\ref{lem:H0:disk-ward}, the conditional expectation
for $\mathcal I_\varrho(u,1,\Phi)$, divided by the factors
common to all $w$, is
\begin{equation}\label{eq:H0:conditional-descendant}
\frac1{\mathcal Z_\varpi}\sum_w c_w(p)
\sum_{|\boldsymbol\nu|\le|u|}
b_{u,\boldsymbol\nu}(f_D,p)
\mathcal D_{\nu_1}\cdots\mathcal D_{\nu_l}
A_w(\boldsymbol\theta,p),
\end{equation}
where $b_{u,\boldsymbol\nu}(f_D,p)$ are the coefficients of
the change of coordinates by the conformal map $f_D:D\to\mathbb D$ with $f_D(0)=0$ and $f_D'(0)>0$.
Here $c_w(p)$ is given by \eqref{eq:H0:completion-coefficients}
with $n_2=n/m(p)$.

The two expressions for $S(p)$, namely \eqref{eq:H0:continued-ward} and the one obtained from~\eqref{eq:H0:conditional-descendant}, extend holomorphically to
$\Re p>0$. This is due to Section~\ref{sec:H0:exploration}, the bounds
on the conformal maps and on $1/\mathcal Z_\varpi$ under the cutoffs in $A$,
and the exponential moment bounds on $N$ and $T_i$.
At $p=p_*$, the singular vector transforms as a primary
of weight $\Delta_{R,L}+RL$. Hence, taking
$u=\chi_{R,L}$ in \eqref{eq:H0:conditional-descendant},
we obtain
\begin{equation}\label{eq:H0:conditional-null}
\frac{\mathrm{CR}(D,0)^{p_*-RL}}{\mathcal Z_\varpi}
\mathcal D_{R,L}^{\mathrm{disk}}
\left(\sum_wc_w(p_*)A_w(\boldsymbol\theta,p_*)\right).
\end{equation}
Since $c_w(p_*)$ are constant, \eqref{eq:H0:conditional-null} vanishes
by \eqref{eq:H0:conditional-disk-BPZ}. The identity theorem
gives $S(p_*)=0$.
\end{proof}

\begin{proof}[Proof of Proposition~\ref{prop:H0:sphere}]
First suppose $\Re p_4>RL$. Apply
Proposition~\ref{prop:H0:continuation} with $A=\mathbf 1_{\{2d\le M\}}\chi$, where $\chi$ is a smooth cutoff in the logarithms of the angular gaps. As $\chi\to1$ with $M$ fixed, the terms containing derivatives of $\chi$ tend to zero.
The remaining terms are bounded by
$CB^N C_1^{\sum_iT_i}$ uniformly in $M$.
We then let $M\to\infty$ by dominated convergence.

We now condition on the domains $O_i$ and the loops
outside them. Reveal the loops surrounding infinity first to fix $V$.
Applying \eqref{eq:H0:stopping} at the three finite marked
points and then at infinity gives
\[
\mathbb E_\kappa\left[
H\prod_i m(p_i)^{-T_i}F_i(\widehat D_i)\right]
=\mathbb E_\kappa\left[H\prod_i F_i(O_i)\right]
\]
for each remaining term, where $F_i$ denotes the descendant of $\mathrm{CR}(\cdot,z_i)^{p_i}$ at $z_i$ in that term.

The resulting identity is polynomial in $\varrho^{-2}$
of degree at most $RL$, with coefficients independent of
$\varrho$. Each occurrence of $\mathcal U_j$ or
$\overline L_{-j}$ contributes a positive power of
$\varrho^{-2}$. The constant coefficient is obtained by
applying
\[
\sum_{\boldsymbol\mu}a_{\boldsymbol\mu}
\mathcal W_{\mu_r}^{\mathtt t}\cdots
\mathcal W_{\mu_1}^{\mathtt t}
\]
to the test function. Taking $RL+1$ distinct values of
$\varrho$ shows that this coefficient vanishes, giving
the first equation in \eqref{eq:H0:sphere-bpz} in the
sense of distributions. The second equation follows by taking reflection.
Both equations extend to $\Re p_4>0$ by holomorphy in $p_4$.

Under the affine map $w\mapsto(w-y)/(b-y)$, conformal
covariance gives the BPZ equations~\eqref{eq:H0:sphere-bpz} in the coordinates
$(0,z,1,\infty)$. This also proves Proposition~\ref{prop:sphere}.
\end{proof}

\section{The zero-height four-point function}
\label{sec:zero-height-proof}

In this section we prove Theorem~\ref{thm:zero-height}. Theorem~\ref{thm:fixed-class} gives $Z_{m,C}$ for $m\ge1$, but $\mathcal H_0$ also involves configurations with no essential loop. We therefore approximate $\mathcal H_0$ by the observables $F_{R,L}$ of Section~\ref{sec:intro:zero-height}, which satisfy the BPZ equations of Proposition~\ref{prop:H0:sphere}.
Section~\ref{sec:H0:fusion} determines the coefficients of the resulting conformal block expansion using Theorem~\ref{thm:fixed-class}. Section~\ref{sec:H0:limit} proves Theorem~\ref{thm:zero-height} by taking the limit of degenerate four-point functions as in \cite[Section~2.3]{Ribault20}.

We keep the notation of Section~\ref{sec:H0:observables}. As in~\eqref{eq:intro:H0}, with $Q$ the sum of the independent uniform signs on the essential loops,
\begin{equation}\label{eq:H0:observable}
\mathcal H_0=\mathbb E_{\kappa,\varepsilon}
\left[\prod_{i=1}^4r_i^{p_i}(2/n)^N
\mathbf1_{\{Q=0\}}\right].
\end{equation}

\subsection{Identification of $F_{R,L}$}
\label{sec:H0:fusion}

The BPZ equations of Proposition~\ref{prop:H0:sphere} and invariance under a Dehn twist give a finite diagonal expansion of $F_{R,L}$ in conformal blocks. We determine the coefficients by comparing its asymptotics as $z\to0$ with those obtained from Theorem~\ref{thm:fixed-class}.

Return to $(z_1,z_2,z_3,z_4)=(0,z,1,\infty)$, and let $C_0$ be the homotopy class of a simple closed curve around $0$ and $z$ for small positive $z$, extended to other $z$ by continuity.
Write $\mathcal B_\Delta(z)=\mathcal B_\Delta^c(q_{C_0};\underline{\Delta})$ and set
\begin{equation}\label{eq:H0:density}
D(P)=\frac{\mathrm C_1'(0)\,
\mathrm C_3(\Delta_1,\Delta_2,\Delta(P))\mathrm C_3(\Delta_3,\Delta_4,\Delta(P))}
{\mathrm R_2(\Delta(P))\,\mathrm C_1'(\Delta(P))}.
\end{equation}
The derivatives are with respect to the conformal weight.
Put $Y=P_1$ and $H_{u,v}=Y+(u\beta-v\beta^{-1})/2$.

Since Theorem~\ref{thm:zero-height} only concerns $z\in\mathbb{D}\setminus\{0\}$, we restrict the following proposition to this domain.
\begin{proposition}\label{prop:H0:finite-fusion}
For every admissible $(R,L)$ with $L$ odd, $\Im Y>0$, $\Re(Y^2)<(1-c)/24$ and $\Re p_3,\Re p_4>0$,
\begin{equation}\label{eq:H0:finite-fusion}
F_{R,L}(z)=\frac1R\sum_{u\in I_R}\sum_{v\in I_L}
D(H_{u,v})\mathcal B_{\Delta(H_{u,v})}(z).
\end{equation}
\end{proposition}

\begin{proof}
We first take $Y=iB$ with $B>0$ sufficiently large and $p_3,p_4>0$ real.
The fusion polynomial of the level-$RL$ singular vector has roots $\Delta(H_{u,v})$ \cite[Equation~(2.14)]{CCY19}.
Let $d_{u,v}=(u\beta-v\beta^{-1})/2$. Then the roots of the indicial equation at $z=0$ are
\[
\alpha_{u,v}=\Delta(H_{u,v})-\Delta_1-\Delta_2=p_*/2+d_{u,v}^2+2iB d_{u,v}.
\]
Since $g$ is irrational, the numbers $d_{u,v}$ are distinct. Hence the exponents have distinct imaginary parts, and no two of them differ by an integer.
Therefore, the chiral conformal blocks with these internal weights satisfy the first equation in~\eqref{eq:H0:sphere-bpz} and form a Frobenius basis near $z=0$.

In the coordinate $z$, the two equations in~\eqref{eq:H0:sphere-bpz} hold in the sense of distributions on $\mathbb C\setminus\{0,1\}$. The composition of the two operators is elliptic with real analytic coefficients, so $F_{R,L}$ is real analytic. Hence the two equations express $F_{R,L}$ as a sum of products of chiral and antichiral blocks with constant coefficients. 
A Dehn twist multiplies the term with indices $(u,v),(u',v')$ by $e^{2\pi i(\alpha_{u,v}-\alpha_{u',v'})}$.
Since this factor is different from $1$ for $(u,v)\ne(u',v')$ and $F_{R,L}$ is invariant under the Dehn twist, we obtain the diagonal expansion
\begin{equation}\label{eq:H0:unknown-coefficients}
F_{R,L}(z)=\sum_{u\in I_R,v\in I_L}a_{u,v}\mathcal B_{\Delta(H_{u,v})}(z).
\end{equation}

To determine $a_{u,v}$, let $Q_\rho(z)=\sum_{m\ge1}\rho^mZ_{m,C_0}(z)$.
Summing~\eqref{eq:fixed-class-formula} on a line $\sigma+i\mathbb R$ with $\sigma<(c-1)/24$ and $|\rho|\mathrm C_1(\sigma)<1$ gives
\begin{equation}\label{eq:H0:resolvent}
Q_\rho(z)=\frac{\mathrm C_1'(0)}{2\pi i}
\int_{\sigma+i\mathbb R}
\frac{\mathrm C_3(\Delta_1,\Delta_2,\Delta)\mathrm C_3(\Delta_3,\Delta_4,\Delta)}{\mathrm R_2(\Delta)}
\frac{\rho\,\mathcal B_\Delta(z)}{1-\rho\mathrm C_1(\Delta)}\,d\Delta.
\end{equation}
Take $\rho_u=w(Y+u\beta/2)/n$ and $Q_R=R^{-1}\sum_{u\in I_R}Q_{\rho_u}$.
The integrands defining $F_{R,L}$ and $Q_R$ agree on $\{E=mC_0\}$.
On the complement of $\{E=mC_0\text{ for some }m\ge1\}$, the exponential moments of $N$ are bounded uniformly as $z=x\downarrow0$. Indeed, for each partition, consider the successive nesting CLE loops inside the outermost essential loop about a point of $\{0,x\}$ on its bounded side until a loop is contained in $B(0,1/4)$. This stopping time has uniformly bounded exponential moments, and every essential loop contained in $B(0,1/4)$ has class $C_0$.
Koebe's 1/4 theorem gives $r_1,r_2\le4x$ and bounded $r_3,r_4$, hence
\begin{equation}\label{eq:H0:collision-error}
F_{R,L}(x)-Q_R(x)=O(x^{p_1+p_*}).
\end{equation}

For $\rho=\rho_u$, the zeros of $1-\rho\mathrm C_1(\Delta)$ in $\Re \Delta<(c-1)/24$ are simple and occur at $\Delta(H_{u,v})$ with $v\in2\mathbb Z$, and the residue of $\rho/(1-\rho\mathrm C_1(\Delta))$ is $-1/\mathrm C_1'(\Delta)$.
Shifting the upward contour to the right gives minus the sum of the residues, hence the coefficients $D(H_{u,v})$. To determine which of them vanish, put $m_\pm=(R-1\pm u)/2$.
The formula in terms of the Barnes double Gamma function for $\mathrm C_3(\Delta(Y),\Delta(X),\Delta(H_{u,v}))$ contains the reciprocal factors
\[
\Gamma_\beta\left(-m_+\beta+\frac{L+1+v}{2}\beta^{-1}\right)^{-1},
\qquad
\Gamma_\beta\left(-m_-\beta+\frac{L+1-v}{2}\beta^{-1}\right)^{-1}.
\]
The zeros of $1/\Gamma_\beta$ are $-a\beta-b\beta^{-1}$ for $a,b\in\mathbb N_0$.
Thus one of these two factors vanishes for every even $v\notin I_L$, while the other factors have no poles at the nonreal momentum $H_{u,v}$.
Consequently,
\begin{equation}\label{eq:H0:fusion-zeros}
D(H_{u,v})=0,\qquad u\in I_R,\quad v\in2\mathbb Z\setminus I_L.
\end{equation}

Choose $B^2>\max_{(u,v)\in I_R\times I_L}d_{u,v}^2$ and
$\max_{u,v}\Re \Delta(H_{u,v})<\sigma'<(c-1)/24$.
The bounds on the elliptic conformal blocks and the asymptotics of the Barnes double Gamma functions justify shifting the contour to $\sigma'+i\mathbb R$ from a line to the left of the poles with nonzero residues. The integral on the new line is $O(x^{2(\sigma'-\Delta_1-\Delta_2)})$.
Therefore, we obtain
\[
Q_R(x)=\frac1R\sum_{u\in I_R,v\in I_L}D(H_{u,v})\mathcal B_{\Delta(H_{u,v})}(x)
+O(x^{2(\sigma'-\Delta_1-\Delta_2)}).
\]
Since $\gamma:=\min\{p_1+p_*,2(\sigma'-\Delta_1-\Delta_2)\}
>\max_{u,v}\Re(2\alpha_{u,v})$,
combining \eqref{eq:H0:unknown-coefficients} and
\eqref{eq:H0:collision-error} with the above expansion gives $\sum_{u,v}\left(a_{u,v}-\frac{D(H_{u,v})}{R}\right)
x^{2\alpha_{u,v}}(1+O(x))=O(x^\gamma)$.
Suppose that some coefficient on the left is nonzero and
let $r$ be the minimum of $\Re(2\alpha_{u,v})$ over
these terms. Setting $x=e^{-t}$ and multiplying by
$e^{rt}$ gives $\sum_{\Re(2\alpha_{u,v})=r}
\left(a_{u,v}-\frac{D(H_{u,v})}{R}\right)
e^{-2it\Im\alpha_{u,v}}=o(1)$.
Since the $\Im\alpha_{u,v}$ are distinct, multiplying by
$e^{2it\Im\alpha_{u_0,v_0}}$ and averaging over $[T,2T]$
as $T\to\infty$ gives
\[
a_{u_0,v_0}=\frac{D(H_{u_0,v_0})}{R}
\]
for every $(u_0,v_0)$ with $\Re(2\alpha_{u_0,v_0})=r$,
a contradiction. By real analyticity,
\eqref{eq:H0:finite-fusion} holds on the universal cover
of $\mathbb C\setminus\{0,1\}$.

For fixed $R,L$, both sides of \eqref{eq:H0:finite-fusion}
are holomorphic for $\Im Y>0$, $\Re(Y^2)<(1-c)/24$ and
$\Re p_3,\Re p_4>0$.
For distinct indices $(u,v)$ and $(u',v')$, $\Im(\alpha_{u,v}-\alpha_{u',v'})
=2\Im Y(d_{u,v}-d_{u',v'})\ne0$.
Thus the local Frobenius solutions depend holomorphically
on the parameters, and the factors in $D(H_{u,v})$ have no
poles in this region.
Analytic continuation in $p_3,p_4,Y$ completes the proof.
\end{proof}

\leavevmode
\begin{remark}
We may insert any fixed skein $x$ in the trace in~\eqref{eq:H0:degenerate-observable}.
Keep the assumptions of Section~\ref{sec:H0:observables}. For $z\in\mathbb D\setminus\{0\}$, 
\[
 \frac{1}{RL}\,\mathbb E_\kappa\!\left[
   W_{\underline{\Delta}}\,n^{-N}\operatorname{Tr}\rho(xE)\right]
 =\frac{1}{R}\sum_{\sigma,\tau\in I_R\times I_L}
   D(P_\sigma^{(1)})\,f_\sigma^{(1)}(z)\,
   \rho(x)_{\sigma\tau}\,f_\tau^{(1)}(\bar z).
\]
Here $\rho(x)$ acts on the
second factor and is written in the dual basis $(e_\sigma^{(1)})_\sigma$
of Section~\ref{sec:H0:observables}. It satisfies the BPZ equation in Proposition~\ref{prop:sew}. Taking $x=1$ gives~\eqref{eq:H0:finite-fusion}. 
\end{remark}

Let $\mathrm C^{\mathrm L}(P_1,P_2,P_3)$ and $\mathrm B^{\mathrm L}(P)$ be the three-point function and the two-point normalization of $c\le1$ Liouville theory in \cite[Equations~(2.23) and~(2.21)]{Ribault20}, let $P_0=(\beta-\beta^{-1})/2$, and put
\begin{gather*}
\ell(P)=P\tan(2\pi\beta P)\Gamma_\beta(2P)\Gamma_\beta(-2P),\\
c_{\mathrm L}=\bigl[\ell(P_0)^3\,\mathrm C^{\mathrm L}(P_0,P_0,P_0)\bigr]^{-1},\qquad
b_{\mathrm L}=\frac{32\pi\beta^2\cos(\pi\beta^2)\sin(\pi\beta^{-2})}{1-\beta^2}.
\end{gather*}
By \cite[Theorem~8.3]{ACSW26} and \cite[Theorem~1.3]{ACSW24},
\begin{gather*}
\mathrm C_3(\Delta(P_1),\Delta(P_2),\Delta(P_3))=c_{\mathrm L}\prod_{i=1}^3\ell(P_i)\,\mathrm C^{\mathrm L}(P_1,P_2,P_3),\\
\mathrm R_2(\Delta(P))\,\mathrm C_1'(\Delta(P))=b_{\mathrm L}\,\ell(P)^2\,\mathrm B^{\mathrm L}(P).
\end{gather*}
Hence
\begin{equation}\label{eq:H0:Liouville-density}
D(P)=\mathcal N_\kappa(\boldsymbol P)
\frac{\mathrm C^{\mathrm L}(P_1,P_2,P)\mathrm C^{\mathrm L}(P_3,P_4,P)}{\mathrm B^{\mathrm L}(P)},
\qquad
\mathcal N_\kappa(\boldsymbol P)
=\frac{\mathrm C_1'(0)c_{\mathrm L}^2}{b_{\mathrm L}}\prod_{i=1}^4\ell(P_i).
\end{equation}
Thus \eqref{eq:H0:finite-fusion} is $\mathcal N_\kappa/R$ times the diagonal four-point function with a degenerate field in \cite[Equations~(2.18) and~(2.33)]{Ribault20}.

\subsection{Proof of Theorem~\ref{thm:zero-height}}
\label{sec:H0:limit}

To prove Theorem~\ref{thm:zero-height}, we take the limit of both sides of \eqref{eq:H0:finite-fusion} along a sequence of admissible $(R,L)$ with $X_{R,L}\to X$, and then extend the identity to the parameter range in Theorem~\ref{thm:zero-height}.

\begin{proof}[Proof of Theorem~\ref{thm:zero-height}]
Fix $X\in\mathbb R$ with $X^2<(1-c)/24$.
Since $g$ is irrational, there are $R_j\to\infty$ and positive odd integers $L_j$ such that $X_j=\frac{L_j-R_jg}{2\beta}\longrightarrow X$.
For sufficiently large $j$, $(R_j,L_j)$ is admissible.
By unique ergodicity of irrational rotations
\cite[Theorems~6.18 and~6.19]{Walters82},
for every continuous $\beta^{-1}$-periodic function $f$, 
\begin{equation}\label{eq:H0:equidistribution}
\frac1R\sum_{u\in I_R}f(t+u\beta/2)
\longrightarrow\beta\int_0^{1/\beta} f(s)\,ds
\end{equation}
uniformly in real $t$.

The average of $w(P+t)^m$ over a period is the constant term of its Laurent expansion in $e^{2\pi i\beta t}$, so
\[
\tau_P(m)\longrightarrow b_m,
\qquad b_{2a}=\binom{2a}{a},\quad b_{2a+1}=0.
\]
By the bound on $\tau_P$ and the exponential moments of $N$, dominated convergence applies in \eqref{eq:H0:degenerate-observable}.
Since \(\mathbb P(Q=0\mid N)=2^{-N}b_N\), we obtain
\begin{equation}\label{eq:H0:geometric-limit}
F_{R_j,L_j}(z)\longrightarrow
\mathbb E_\kappa\left[W_{\underline{\Delta}}n^{-N}b_N\right]=\mathcal H_0(z).
\end{equation}

For the limit of the conformal block expansion, fix $Y$ with $\Im Y>0$ and $\Re(Y^2)<(1-c)/24$.
Use a subscript $X$ to indicate the second external momentum and put
\[
\Phi_X(P,z)=D_X(P)\mathcal B_{\Delta(P),X}(z),
\qquad J_X(t,z)=\sum_{\ell\in\mathbb Z}\Phi_X(Y+t+\ell\beta^{-1},z).
\]
We use the following bound on the integrand along horizontal lines:
\begin{equation}\label{eq:H0:Gaussian-bound}
|\Phi_X(x+i\eta,z)|
\le C\exp\{-ax^2+C|x|\log(2+|x|)\},\qquad a>0,
\end{equation}
locally uniformly in the external parameters, in the marked configuration and in $\eta>0$.
This follows from estimates for the elliptic conformal blocks and the asymptotics of the Barnes double gamma function in \eqref{eq:H0:Liouville-density}. Thus $J_X$ is continuous and $\beta^{-1}$-periodic, with $J_{X_j}\to J_X$ uniformly for \(t\in[0,\beta^{-1}]\). By \eqref{eq:H0:fusion-zeros} the sum in \eqref{eq:H0:finite-fusion} extends to $v\in2\mathbb Z$, hence $F_{R_j,L_j}(z)=\frac1{R_j}\sum_{u\in I_{R_j}}J_{X_j}(u\beta/2,z)$.
By \eqref{eq:H0:equidistribution}, we have
\begin{equation}\label{eq:H0:spectral-limit}
\lim_{j\to\infty}F_{R_j,L_j}(z)
=\beta\int_0^{1/\beta} J_X(t,z)\,dt
=\beta\int_{\mathbb R+i\Im Y}D_X(P)\mathcal B_{\Delta(P),X}(z)\,dP.
\end{equation}

Combining \eqref{eq:H0:geometric-limit} and
\eqref{eq:H0:spectral-limit},
\[
\mathcal H_0(\underline{\Delta};z)
=\beta\int_{\mathbb R+i\Im Y}
D(P)\mathcal B_{\Delta(P)}(z)\,dP.
\]
By Cauchy's theorem and \eqref{eq:H0:Gaussian-bound},
we may replace $\Im Y$ by any $\eta>0$.
Analytic continuation in the external weights gives
the identity for $\Re \Delta_i<0$.
Continuity in $\kappa$ extends it to rational $g$.

Let $\Delta_*=\Delta(1/(4\beta))=\frac12-\frac1\kappa-\frac{3\kappa}{64}$ and define $I(\underline{\Delta})=\beta\int_{\mathbb R+i\eta}
D(P)\mathcal B_{\Delta(P)}(z)\,dP$.
The external factors $\ell(P_i)$ have no poles for
$\Re(P_i^2)<1/(16\beta^2)$.
The remaining Barnes factors are entire in the external
momenta, and the conformal blocks are holomorphic in
the external weights.
Since the integrand is even in each external momentum,
\eqref{eq:H0:Gaussian-bound} implies that
$I(\underline{\Delta})$ is holomorphic for $\Re \Delta_i<\Delta_*$.

For fixed marked points choose deterministic $M_i$ with $r_i\le M_i$ and put $\xi_i=\log(M_i/r_i)\ge0$.
The measure $d\mu=(2/n)^N\mathbf1_{\{Q=0\}}\,d\mathbb P_{\kappa,\varepsilon}$ is finite and positive.
For real $\Delta_i^0<0$, the Taylor coefficients of $K(\underline{\Delta})=I(\underline{\Delta})\prod_iM_i^{2\Delta_i}$ at $\underline{\Delta}^0$ are
\[
\frac{\partial^{\boldsymbol k}K(\underline{\Delta}^0)}{\boldsymbol k!}
=\frac{2^{|\boldsymbol k|}}{\boldsymbol k!}\int \prod_i\xi_i^{k_i}\exp\!\left(2\sum_i \Delta_i^0\xi_i\right)d\mu\ge0.
\]
The Taylor series converges for
$|\Delta_i-\Delta_i^0|<\Delta_*-\Delta_i^0$.
For real $\Delta_i^0\le \Delta_i<\Delta_*$, Tonelli's theorem gives $K(\underline{\Delta})
=\int\exp\left(2\sum_i \Delta_i\xi_i\right)d\mu$.
For any real $\Delta_i<\Delta_*$, choose $\Delta_i^0<\min\{0,\Delta_i\}$
to obtain the identity.
For complex weights with $\Re \Delta_i<\widetilde \Delta_i<\Delta_*$,
where $\widetilde \Delta_i$ are real, we have $\left|\exp\left(2\sum_i \Delta_i\xi_i\right)\right|
\le\exp\left(2\sum_i\widetilde \Delta_i\xi_i\right)$.
Thus the integral is holomorphic for $\Re \Delta_i<\Delta_*$,
and the identity theorem completes the extension.

Invariance of $\mathcal H_0$ under label-preserving
changes of marking gives
\begin{equation}\label{eq:H0:conclusion}
\mathcal H_0(\underline{\Delta};z)
=\beta\int_{\mathbb R+i\eta}
D(P)\mathcal B_{\Delta(P)}^c(q_C;\underline{\Delta})\,dP
\end{equation}
for every $C\in\mathfrak C_s(z)$.
The formulas for the other partitions follow by
relabelling and conformal covariance.
The identification with the four-point function of $c\le1$ Liouville theory follows from \eqref{eq:H0:Liouville-density}
and \cite[Section~3.3]{RS15}.
This proves Theorem~\ref{thm:zero-height}.
\end{proof}

\appendix

\section{Proof of Proposition~\ref{prop:compare}}\label{sec:appB}

We outline the proof of Proposition~\ref{prop:compare}.
Write $\mathcal F_d$ for either $\mathcal A_d$ or $\mathcal B_d[v_*]$.
The two families share the following four properties.

\paragraph{(i) Normalization.}
The empty diagram and $\langle v_*|v_*\rangle=1$ give
$\mathcal F_0=m(p_*)\id_{V_*}$.

\paragraph{(ii) Elliptic equation.}
For $\nu=2d\ge2$ put $z_i=e^{i\theta_i}$ and
\begin{equation}\label{eq:Ld}
 Z_*=\prod_{i<j}|z_i-z_j|^{2/\kappa},\qquad
 x_\nu=\frac{\nu^2}{2\kappa}-\frac{(4-\kappa)^2}{8\kappa},\qquad
 \mathcal L_d=\frac{\kappa}{4d}Z_*^{-4}
 \sum_i\partial_{\theta_i}(Z_*^4\partial_{\theta_i}).
\end{equation}
The function $\mathcal F_d$ is smooth and rotation-invariant, and
\[
 \mathcal L_d(\mathcal F_d/Z_*)=(x_\nu+p_*)\mathcal F_d/Z_*,
 \qquad x_\nu+p_*>0.
\]
For $\mathcal A_d$, this equation follows from growing the $2d$ curves at equal rates with the time
parametrization $g_t'(0)=e^t$; see \cite[Eq.~(2.20)]{FWY24} and \cite[Proposition~3.11]{HL}.
For $\mathcal B_d[v_*]$, it comes from summing the boundary level-two
null-vector equations \cite[Section~2.1 and Appendix~B]{DC}.

\paragraph{(iii) Merging of two adjacent points.}
Put $s_i=\theta_{i+1}-\theta_i$ with $\theta_{\nu+1}=\theta_1+2\pi$.
Let $U_i:\mathcal K_{d-1}\to\mathcal K_d$ insert a cup at the adjacent
ends $i,i+1$ in the circular framing. As $s_i\downarrow0$ with the
other gaps bounded away from zero,
\[
 s_i^{2h_\partial}\mathcal F_d(\theta)
 \longrightarrow U_i\mathcal F_{d-1}(\theta'),
\]
where $\theta'$ omits these two points. In the multiple-SLE cascade relation
\cite[Proposition~3.5]{PW19}, only diagrams with an unmarked short cap
survive. Inserting such a cap by $\iota_i$ gives
$J_d(\iota_iw')=U_iJ_{d-1}(w')$. On the Virasoro side,
$V_\partial^{\boxtimes2}\simeq\mathbf1\oplus V_{3,1}$.
Since $\Delta_{3,1}=2g-1>0$, only the summand $\mathbf1$ contributes to the limit.
The coefficient $n$ in the normalization of $\psi$ cancels the
$n^{-1}$ in the projection onto $\mathbf1$,
$n^{-1}\operatorname{coev}\operatorname{ev}$, leaving the same $U_i$.

\paragraph{(iv) Upper bound.}
With $\delta_i=\min(s_{i-1},s_i)$ and cyclic indices,
\[
 \|\mathcal F_d(\theta)\|\le C_d\prod_i\delta_i^{-h_\partial}.
\]
This bound also holds when several groups of points merge simultaneously. It follows on the
SLE side from the pure partition function bound \cite[Theorem~1.1]{PW19}
and on the Virasoro side from convergent fusion expansions
\cite[Theorem~4.23 and Corollary~5.12]{Moriwaki22} and $\Delta_{j,1}\ge0$.

\paragraph{Uniqueness.}
For $d\ge1$ we use the following uniqueness statement: a function satisfying~(ii) and~(iv) vanishes identically if
its rescaled limit in~(iii) as $s_i\downarrow0$ is zero for every $i$. Then starting from~(i), we apply
this statement to the difference at each $d$, since~(iii) reduces its
rescaled limits to the difference at $d-1$.
Thus $\mathcal A_d=\mathcal B_d[v_*]$ for every $d$. We defer the
proof of this uniqueness statement and the detailed analytic estimates.

\bibliographystyle{alpha}
\bibliography{cibib}

@article{HL,
  author  = {Healey, Vivian Olsiewski and Lawler, Gregory F.},
  title   = {{N}-sided radial {Schramm--Loewner} evolution},
  journal = {Probability Theory and Related Fields},
  volume  = {181},
  pages   = {451--488},
  year    = {2021},
  doi     = {10.1007/s00440-021-01033-9}
}

@misc{FLPW24,
  author = {Feng, Y. and Liu, M. and Peltola, E. and Wu, H.},
  title = {Multiple {SLE}s for {$\kappa\in(0,8)$}: {Coulomb} gas integrals and pure partition functions},
  howpublished = {\arXiv{2406.06522v3}},
  year = {2024},
  eprint = {2406.06522v3},
  archivePrefix = {arXiv},
  primaryClass = {math-ph},
  url = {https://arxiv.org/abs/2406.06522v3}
}

@book{Walters82,
  author = {Walters, P.},
  title = {An Introduction to Ergodic Theory},
  series = {Graduate Texts in Mathematics},
  volume = {79},
  publisher = {Springer-Verlag},
  address = {New York},
  year = {1982}
}

@misc{ars-annuli,
  author = {Ang, M. and Remy, G. and Sun, X.},
  title = {The moduli of annuli in random conformal geometry},
  howpublished = {\arXiv{2203.12398}},
  year = {2022},
  eprint = {2203.12398},
  archivePrefix = {arXiv},
  url = {https://arxiv.org/abs/2203.12398}
}

@article{Nivesvivat-Ribault,
  author = {R. Nivesvivat and S. Ribault},
  title = {{Logarithmic {CFT} at generic central charge: from {L}iouville theory to the $Q$-state Potts model}},
  journal = {SciPost Phys.},
  volume = {10},
  number = {1},
  pages = {021},
  publisher = {SciPost},
  year = {2021},
  doi = {10.21468/SciPostPhys.10.1.021},
  eprint = {2007.04190},
  archivePrefix = {arXiv},
  url = {https://scipost.org/10.21468/SciPostPhys.10.1.021}
}

@article{DV11,
  author = {Delfino, G. and Viti, J.},
  title = {On three-point connectivity in two-dimensional percolation},
  journal = {J. Phys. A: Math. Theor.},
  volume = {44},
  number = {3},
  pages = {032001},
  year = {2011},
  doi = {10.1088/1751-8113/44/3/032001},
  eprint = {1009.1314},
  archivePrefix = {arXiv},
  primaryClass = {hep-th},
  url = {https://doi.org/10.1088/1751-8113/44/3/032001},
  reportNumber = {SISSA-60-2010-EP}
}

@article{Teschner-DOZZ,
  author = {Teschner, J.},
  title = {{On the {L}iouville three point function}},
  journal = {Phys. Lett. B},
  volume = {363},
  number = {1--2},
  pages = {65--70},
  year = {1995},
  doi = {10.1016/0370-2693(95)01200-A},
  eprint = {hep-th/9507109},
  archivePrefix = {arXiv},
  url = {https://doi.org/10.1016/0370-2693(95)01200-A}
}

@article{dubedat-commutation,
  author = {Dub{\'e}dat, Julien},
  title = {Commutation relations for {S}chramm-{L}oewner evolutions},
  journal = {Comm. Pure Appl. Math.},
  volume = {60},
  number = {12},
  pages = {1792--1847},
  year = {2007},
  doi = {10.1002/cpa.20191},
  eprint = {math/0411299},
  archivePrefix = {arXiv},
  url = {https://doi.org/10.1002/cpa.20191},
  coden = {CPAMA},
  fjournal = {Communications on Pure and Applied Mathematics},
  issn = {0010-3640},
  mrclass = {60G17 (60J65)},
  mrnumber = {2358649 (2009d:60113)},
  mrreviewer = {Robert Otto Bauer}
}

@article{dubedat-virasoro,
  author = {Dub{\'e}dat, Julien},
  title = {{SLE} and {Virasoro} representations: localization},
  journal = {Comm. Math. Phys.},
  volume = {336},
  number = {2},
  pages = {695--760},
  year = {2015},
  doi = {10.1007/s00220-014-2282-8},
  eprint = {1312.1562},
  archivePrefix = {arXiv}
}

@article{dubedat-fusion,
  author = {Dub{\'e}dat, Julien},
  title = {{SLE} and {Virasoro} representations: fusion},
  journal = {Comm. Math. Phys.},
  volume = {336},
  number = {2},
  pages = {761--809},
  year = {2015},
  doi = {10.1007/s00220-014-2283-7},
  eprint = {1401.1167},
  archivePrefix = {arXiv}
}

@article{Wu20,
  author = {Wu, Hao},
  title = {Hypergeometric {SLE}: conformal {Markov}
           characterization and applications},
  journal = {Comm. Math. Phys.},
  volume = {374},
  number = {2},
  pages = {433--484},
  year = {2020},
  doi = {10.1007/s00220-020-03697-1},
  eprint = {1703.02022},
  archivePrefix = {arXiv}
}

@article{Dub06,
  author = {Dub{\'e}dat, Julien},
  title = {Euler integrals for commuting {SLE}s},
  journal = {J. Stat. Phys.},
  volume = {123},
  number = {6},
  pages = {1183--1218},
  year = {2006},
  doi = {10.1007/s10955-006-9132-9},
  eprint = {math/0507276},
  archivePrefix = {arXiv}
}

@misc{Cai26,
  author = {Cai, Gefei},
  title = {Boundary four-point connectivities of
           conformal loop ensembles},
  year = {2026},
  eprint = {2603.28161},
  archivePrefix = {arXiv},
  primaryClass = {math.PR}
}

@article{KP16,
  author = {Kyt{\"o}l{\"a}, Kalle and Peltola, Eveliina},
  title = {Pure partition functions of multiple {SLE}s},
  journal = {Comm. Math. Phys.},
  volume = {346},
  number = {1},
  pages = {237--292},
  year = {2016},
  doi = {10.1007/s00220-016-2655-2},
  eprint = {1506.02476},
  archivePrefix = {arXiv}
}

@article{schramm0,
  author = {Schramm, O.},
  title = {Scaling limits of loop-erased random walks and uniform spanning trees},
  journal = {Israel J. Math.},
  volume = {118},
  number = {1},
  pages = {221--288},
  year = {2000},
  doi = {10.1007/BF02803524},
  eprint = {math/9904022},
  archivePrefix = {arXiv},
  url = {https://doi.org/10.1007/BF02803524},
  coden = {ISJMAP},
  fjournal = {Israel Journal of Mathematics},
  issn = {0021-2172},
  mrclass = {60K35 (30C85 60H15 82B27 82B44)},
  mrnumber = {1776084 (2001m:60227)},
  mrreviewer = {Almut Burchard}
}

@article{schramm-sle,
  author = {Rohde, S. and Schramm, O.},
  title = {Basic properties of {SLE}},
  journal = {Ann. of Math. (2)},
  volume = {161},
  number = {2},
  pages = {883--924},
  year = {2005},
  doi = {10.4007/annals.2005.161.883},
  eprint = {math/0106036},
  archivePrefix = {arXiv},
  url = {https://doi.org/10.4007/annals.2005.161.883},
  coden = {ANMAAH},
  fjournal = {Annals of Mathematics. Second Series},
  issn = {0003-486X},
  mrclass = {60K35 (28A80 60J55 60J65)},
  mrnumber = {2153402 (2006f:60093)},
  mrreviewer = {Olivier Raimond}
}

@article{smirnov-cardy,
  author = {Smirnov, S.},
  title = {Critical percolation in the plane: conformal invariance, {C}ardy's formula, scaling limits},
  journal = {C. R. Acad. Sci. Paris S\'er. I Math.},
  volume = {333},
  number = {3},
  pages = {239--244},
  year = {2001},
  doi = {10.1016/S0764-4442(01)01991-7},
  eprint = {0909.4499},
  archivePrefix = {arXiv},
  url = {https://doi.org/10.1016/S0764-4442(01)01991-7},
  coden = {CASMEI},
  fjournal = {Comptes Rendus de l'Acad\'emie des Sciences. S\'erie I. Math\'ematique},
  issn = {0764-4442},
  mrclass = {60K35 (82B43)},
  mrnumber = {1851632 (2002f:60193)}
}

@article{KRV20,
  author = {Kupiainen, A. and Rhodes, R. and Vargas, V.},
  title = {Integrability of {Liouville} theory: proof of the {DOZZ} formula},
  journal = {Ann. of Math. (2)},
  volume = {191},
  number = {1},
  pages = {81--166},
  year = {2020},
  doi = {10.4007/annals.2020.191.1.2},
  eprint = {1707.08785},
  archivePrefix = {arXiv},
  url = {https://doi.org/10.4007/annals.2020.191.1.2}
}

@article{dkrv-lqg-sphere,
  author = {David, F. and Kupiainen, A. and Rhodes,R. and Vargas, V.},
  title = {{L}iouville quantum gravity on the {R}iemann sphere},
  journal = {Comm. Math. Phys.},
  volume = {342},
  number = {3},
  pages = {869--907},
  year = {2016},
  doi = {10.1007/s00220-016-2572-4},
  eprint = {1410.7318},
  archivePrefix = {arXiv},
  url = {https://doi.org/10.1007/s00220-016-2572-4},
  fjournal = {Communications in Mathematical Physics},
  issn = {0010-3616},
  mrclass = {81T20},
  mrnumber = {3465434}
}

@article{werner-sphere-cle,
  author = {Kemppainen, A. and Werner, W.},
  title = {The nested simple conformal loop ensembles in the {Riemann} sphere},
  journal = {Probab. Theory Related Fields},
  volume = {165},
  number = {3--4},
  pages = {835--866},
  year = {2016},
  doi = {10.1007/s00440-015-0647-3},
  eprint = {1402.2433},
  archivePrefix = {arXiv},
  url = {https://doi.org/10.1007/s00440-015-0647-3},
  fjournal = {Probability Theory and Related Fields},
  issn = {0178-8051},
  mrclass = {60J67 (60D05)},
  mrnumber = {3520020},
  mrreviewer = {T. Kelly Alberts}
}

@article{smirnov-werner-percolation,
  author = {Smirnov, S. and Werner, W.},
  title = {Critical exponents for two-dimensional percolation},
  journal = {Math. Res. Lett.},
  volume = {8},
  number = {5--6},
  pages = {729--744},
  year = {2001},
  doi = {10.4310/MRL.2001.v8.n6.a4},
  eprint = {math/0109120},
  archivePrefix = {arXiv},
  url = {https://doi.org/10.4310/MRL.2001.v8.n6.a4},
  fjournal = {Mathematical Research Letters},
  issn = {1073-2780},
  mrclass = {60K35},
  mrnumber = {1879816 (2003i:60173)}
}

@article{cardy-formula,
  author = {Cardy, J.},
  title = {Critical percolation in finite geometries},
  journal = {J. Phys. A},
  volume = {25},
  number = {4},
  pages = {201--206},
  year = {1992}
}

@article{jones-smirnov-removability,
  author = {Jones, P. W. and Smirnov, S. K.},
  title = {Removability theorems for {Sobolev} functions and quasiconformal maps},
  journal = {Ark. Mat.},
  volume = {38},
  number = {2},
  pages = {263--279},
  year = {2000},
  doi = {10.1007/BF02384320},
  url = {https://doi.org/10.1007/BF02384320},
  coden = {AKMTAJ},
  fjournal = {Arkiv f\"or Matematik},
  issn = {0004-2080},
  mrclass = {46E35 (30C65)},
  mrnumber = {1785402 (2001i:46049)},
  mrreviewer = {Petra Bonfert-Taylor}
}

@preamble{
   "\def\cprime{$'$} "
}

@article{BPZ84,
  author = {Belavin, A. A. and Polyakov, A. M. and Zamolodchikov, A. B.},
  title = {Infinite conformal symmetry in two-dimensional quantum field theory},
  journal = {Nucl. Phys. B},
  volume = {241},
  number = {2},
  pages = {333--380},
  year = {1984},
  doi = {10.1016/0550-3213(84)90052-X},
  url = {https://doi.org/10.1016/0550-3213(84)90052-X},
  reportNumber = {CERN-TH-3827}
}

@article{gkrv-bootstrap,
  author = {Guillarmou, C. and Kupiainen, A. and Rhodes, R. and Vargas, V.},
  title = {Conformal bootstrap in {Liouville} theory},
  journal = {Acta Math.},
  volume = {233},
  number = {1},
  pages = {33--194},
  year = {2024},
  doi = {10.4310/ACTA.2024.v233.n1.a2},
  eprint = {2005.11530},
  archivePrefix = {arXiv},
  primaryClass = {math.PR},
  url = {https://doi.org/10.4310/ACTA.2024.v233.n1.a2}
}

@article{ZZ96,
  author = {Zamolodchikov, A. B. and Zamolodchikov, Al. B.},
  title = {Conformal bootstrap in {Liouville} field theory},
  journal = {Nucl. Phys. B},
  volume = {477},
  number = {2},
  pages = {577--605},
  year = {1996},
  doi = {10.1016/0550-3213(96)00351-3},
  eprint = {hep-th/9506136},
  archivePrefix = {arXiv},
  url = {https://doi.org/10.1016/0550-3213(96)00351-3}
}

@article{DO94,
  author = {Dorn, H. and Otto, H.-J.},
  title = {Two- and three-point functions in {Liouville} theory},
  journal = {Nucl. Phys. B},
  volume = {429},
  number = {2},
  pages = {375--388},
  year = {1994},
  doi = {10.1016/0550-3213(94)00352-1},
  eprint = {hep-th/9403141},
  archivePrefix = {arXiv},
  url = {https://doi.org/10.1016/0550-3213(94)00352-1}
}

@article{bauer,
  author = {Bauer, Michel and Bernard, Denis and Kyt{\"o}l{\"a}, Kalle},
  title = {Multiple {S}chramm-{L}oewner evolutions and statistical mechanics martingales},
  journal = {J. Stat. Phys.},
  volume = {120},
  number = {5--6},
  pages = {1125--1163},
  year = {2005},
  doi = {10.1007/s10955-005-7002-5},
  url = {https://doi.org/10.1007/s10955-005-7002-5},
  fjournal = {Journal of Statistical Physics},
  issn = {0022-4715},
  mrclass = {82B31 (60D05 82B24)},
  mrnumber = {2187598 (2007d:82032)},
  mrreviewer = {Roland M. Friedrich}
}

@misc{ACJ26,
  author = {Ang, M. and Cai, G. and Jacobsen, J. L. and Nivesvivat, R. and Roux, P. and Sun, X. and Wu, B.},
  title = {Exact solution of three-point functions in critical loop models},
  howpublished = {\arXiv{2604.05503}},
  year = {2026},
  eprint = {2604.05503},
  archivePrefix = {arXiv},
  primaryClass = {cond-mat.stat-mech},
  url = {https://arxiv.org/abs/2604.05503}
}

@article{kpz-scaling,
  author = {Knizhnik, V. G. and Polyakov, A. M. and Zamolodchikov, A. B.},
  title = {Fractal structure of {2D}-quantum gravity},
  journal = {Modern Phys. Lett. A},
  volume = {3},
  number = {8},
  pages = {819--826},
  year = {1988},
  doi = {10.1142/S0217732388000982},
  url = {https://doi.org/10.1142/S0217732388000982}
}

@article{IJS16,
  author = {Ikhlef, Y. and Jacobsen, J. L. and Saleur, H.},
  title = {Three-point functions in {$c\leq 1$} {Liouville} theory and conformal loop ensembles},
  journal = {Phys. Rev. Lett.},
  volume = {116},
  number = {13},
  pages = {130601},
  year = {2016},
  doi = {10.1103/PhysRevLett.116.130601},
  eprint = {1509.03538},
  archivePrefix = {arXiv},
  url = {https://doi.org/10.1103/PhysRevLett.116.130601}
}

@article{Zamolodchikov1987,
  author  = {Zamolodchikov, Al. B.},
  title   = {Conformal symmetry in two-dimensional space: Recursion representation of conformal block},
  journal = {Theoretical and Mathematical Physics},
  volume  = {73},
  number  = {1},
  pages   = {1088--1093},
  year    = {1987},
  doi     = {10.1007/BF01022967}
}

@article{She09,
  author = {Sheffield, S.},
  title = {Exploration trees and conformal loop ensembles},
  journal = {Duke Math. J.},
  volume = {147},
  number = {1},
  pages = {79--129},
  year = {2009},
  doi = {10.1215/00127094-2009-007},
  eprint = {math/0609167},
  archivePrefix = {arXiv},
  url = {https://doi.org/10.1215/00127094-2009-007}
}

@article{NRJ24,
  author = {Nivesvivat, R. and Ribault, S. and Jacobsen, J. L.},
  title = {Critical loop models are exactly solvable},
  journal = {SciPost Phys.},
  volume = {17},
  number = {2},
  pages = {029},
  year = {2024},
  doi = {10.21468/SciPostPhys.17.2.029},
  eprint = {2311.17558},
  archivePrefix = {arXiv},
  primaryClass = {hep-th},
  url = {https://doi.org/10.21468/SciPostPhys.17.2.029}
}

@misc{BJ25,
  author = {Baverez, G. and Jego, A.},
  title = {Conformal welding and the matter--{Liouville}--ghost factorisation},
  howpublished = {\arXiv{2502.17076v2}},
  year = {2025},
  eprint = {2502.17076v2},
  archivePrefix = {arXiv},
  primaryClass = {math.PR},
  url = {https://arxiv.org/abs/2502.17076v2}
}

@misc{Baverez-note,
  author = {Baverez, G.},
  title = {An overview of random {Jordan} curves},
  howpublished = {\href{https://drive.google.com/file/d/1v9NqpQiI3abcy4e8g6uuiyhw4P6w8-n6/view}{Lecture notes}, {CIRM} and {Peking University}},
  year = {2026},
  url = {https://drive.google.com/file/d/1v9NqpQiI3abcy4e8g6uuiyhw4P6w8-n6/view}
}

@misc{GRW26,
  author = {Guillarmou, C. and Rhodes, R. and Wu, B.},
  title = {Conformal bootstrap for surfaces with boundary in {Liouville} {CFT}. {Part II}: spectral resolution and bootstrap},
  howpublished = {\arXiv{2610.03539}},
  year = {2026},
  eprint = {2610.03539},
  archivePrefix = {arXiv},
  primaryClass = {math-ph},
  url = {https://arxiv.org/abs/2610.03539}
}

@article{loopwelding,
  author = {Ang, M. and Holden, N. and Sun, X.},
  title = {The {SLE} loop via conformal welding of quantum disks},
  journal = {Electron. J. Probab.},
  volume = {28},
  number = {30},
  pages = {1--20},
  year = {2023},
  doi = {10.1214/23-EJP914},
  eprint = {2205.05074},
  archivePrefix = {arXiv},
  url = {https://doi.org/10.1214/23-EJP914}
}

@article{DFSZ87,
  author = {Di Francesco, P. and Saleur, H. and Zuber, J.-B.},
  title = {Relations between the {Coulomb} gas picture and conformal invariance of two-dimensional critical models},
  journal = {J. Stat. Phys.},
  volume = {49},
  number = {1--2},
  pages = {57--79},
  year = {1987},
  doi = {10.1007/BF01009954},
  url = {https://doi.org/10.1007/BF01009954}
}

@article{JNRR26,
  author = {Jacobsen, J. L. and Nivesvivat, R. and Ribault, S. and Roux, P.},
  title = {Three-point functions in critical loop models},
  journal = {SciPost Phys.},
  volume = {20},
  number = {5},
  pages = {125},
  year = {2026},
  doi = {10.21468/SciPostPhys.20.5.125},
  eprint = {2510.04701},
  archivePrefix = {arXiv},
  primaryClass = {math-ph},
  url = {https://doi.org/10.21468/SciPostPhys.20.5.125}
}

@article{SSW09,
  author = {Schramm, O. and Sheffield, S. and Wilson, D. B.},
  title = {Conformal radii for conformal loop ensembles},
  journal = {Comm. Math. Phys.},
  volume = {288},
  number = {1},
  pages = {43--53},
  year = {2009},
  doi = {10.1007/s00220-009-0731-6},
  eprint = {math/0611687v4},
  archivePrefix = {arXiv},
  url = {https://arxiv.org/abs/math/0611687v4}
}

@misc{ACSW24,
  author = {Ang, M. and Cai, G. and Sun, X. and Wu, B.},
  title = {{SLE} loop measure and {Liouville} quantum gravity},
  howpublished = {\arXiv{2409.16547v2}},
  year = {2024},
  eprint = {2409.16547v2},
  archivePrefix = {arXiv},
  primaryClass = {math.PR},
  url = {https://arxiv.org/abs/2409.16547v2}
}

@article{ACSW26,
  author = {Ang, M. and Cai, G. and Sun, X. and Wu, B.},
  title = {Integrability of conformal loop ensemble: imaginary {DOZZ} formula and beyond},
  journal = {J. Amer. Math. Soc.},
  year = {2026},
  note = {Published online, \arXiv{2107.01788v4}},
  doi = {10.1090/jams/1086},
  eprint = {2107.01788v4},
  archivePrefix = {arXiv},
  primaryClass = {math-ph},
  url = {https://arxiv.org/abs/2107.01788v4}
}

@misc{BJ24,
  author = {Baverez, G. and Jego, A.},
  title = {The {CFT} of {SLE} loop measures and the {Kontsevich--Suhov} conjecture},
  howpublished = {\arXiv{2407.09080v3}},
  year = {2024},
  eprint = {2407.09080v3},
  archivePrefix = {arXiv},
  primaryClass = {math.PR},
  url = {https://arxiv.org/abs/2407.09080v3}
}

@article{CP09,
  author = {Chen, Q. and Przytycki, J. H.},
  title = {The {Gram} determinant of the type {B} {Temperley--Lieb} algebra},
  journal = {Adv. in Appl. Math.},
  volume = {43},
  number = {2},
  pages = {156--161},
  year = {2009},
  doi = {10.1016/j.aam.2008.12.002},
  eprint = {0802.1083},
  archivePrefix = {arXiv},
  primaryClass = {math.GT},
  url = {https://doi.org/10.1016/j.aam.2008.12.002}
}

@article{GQW25,
  author = {Gordina, M. and Qian, W. and Wang, Y.},
  title = {Infinitesimal conformal restriction and unitarizing measures for {Virasoro} algebra},
  journal = {J. Math. Pures Appl.},
  volume = {195},
  pages = {103669},
  year = {2025},
  doi = {10.1016/j.matpur.2025.103669},
  eprint = {2407.09426v3},
  archivePrefix = {arXiv},
  primaryClass = {math.PR},
  url = {https://doi.org/10.1016/j.matpur.2025.103669}
}

@misc{AMY25,
  author = {Ambrosio, V. and Miller, J. and Yuan, Y.},
  title = {Multiple {SLE}$_\kappa$ from {CLE}$_\kappa$},
  howpublished = {\arXiv{2503.08958v3}},
  year = {2025},
  eprint = {2503.08958v3},
  archivePrefix = {arXiv},
  primaryClass = {math.PR},
  url = {https://arxiv.org/abs/2503.08958v3}
}

@article{PW19,
  author = {Peltola, E. and Wu, H.},
  title = {Global and local multiple {SLE}s for {$\kappa\leq 4$} and connection probabilities for level lines of {GFF}},
  journal = {Comm. Math. Phys.},
  volume = {366},
  number = {2},
  pages = {469--536},
  year = {2019},
  doi = {10.1007/s00220-019-03360-4},
  eprint = {1703.00898v6},
  archivePrefix = {arXiv},
  url = {https://arxiv.org/abs/1703.00898v6}
}

@article{MW18,
  author = {Miller, J. and Werner, W.},
  title = {Connection probabilities for conformal loop ensembles},
  journal = {Comm. Math. Phys.},
  volume = {362},
  number = {2},
  pages = {415--453},
  year = {2018},
  doi = {10.1007/s00220-018-3207-8},
  eprint = {1702.02919v5},
  archivePrefix = {arXiv},
  url = {https://arxiv.org/abs/1702.02919v5}
}

@article{CCY19,
  author = {Cho, M. and Collier, S. and Yin, X.},
  title = {Recursive representations of arbitrary {Virasoro} conformal blocks},
  journal = {J. High Energy Phys.},
  volume = {2019},
  number = {4},
  pages = {018},
  year = {2019},
  doi = {10.1007/JHEP04(2019)018},
  eprint = {1703.09805},
  archivePrefix = {arXiv},
  primaryClass = {hep-th},
  url = {https://doi.org/10.1007/JHEP04(2019)018}
}

@misc{Lawler11,
  author = {Lawler, G. F.},
  title = {Defining {SLE} in multiply connected domains with the {Brownian} loop measure},
  howpublished = {\arXiv{1108.4364v1}},
  year = {2011},
  eprint = {1108.4364v1},
  archivePrefix = {arXiv},
  primaryClass = {math.PR},
  url = {https://arxiv.org/abs/1108.4364v1}
}

@article{Koshida25,
  author = {Koshida, S.},
  title = {Module categories of the generic {Virasoro VOA} and quantum groups},
  journal = {SIGMA},
  volume = {21},
  pages = {039},
  year = {2025},
  doi = {10.3842/SIGMA.2025.039},
  eprint = {2207.12969},
  archivePrefix = {arXiv},
  primaryClass = {math.QA},
  url = {https://doi.org/10.3842/SIGMA.2025.039}
}

@article{CJORY21,
  author = {Creutzig, T. and Jiang, C. and Orosz Hunziker, F. and Ridout, D. and Yang, J.},
  title = {Tensor categories arising from the {Virasoro} algebra},
  journal = {Adv. Math.},
  volume = {380},
  pages = {107601},
  year = {2021},
  doi = {10.1016/j.aim.2021.107601},
  eprint = {2002.03180},
  archivePrefix = {arXiv},
  primaryClass = {math.RT},
  url = {https://doi.org/10.1016/j.aim.2021.107601}
}

@article{SW12,
  author = {Sheffield, S. and Werner, W.},
  title = {Conformal loop ensembles: the {Markovian} characterization and the loop-soup construction},
  journal = {Ann. of Math. (2)},
  volume = {176},
  number = {3},
  pages = {1827--1917},
  year = {2012},
  doi = {10.4007/annals.2012.176.3.8},
  eprint = {1006.2374v3},
  archivePrefix = {arXiv},
  url = {https://arxiv.org/abs/1006.2374v3}
}

@article{Ribault20,
  author = {Ribault, S.},
  title = {The non-rational limit of {D}-series minimal models},
  journal = {SciPost Phys. Core},
  volume = {3},
  number = {1},
  pages = {002},
  year = {2020},
  doi = {10.21468/SciPostPhysCore.3.1.002},
  eprint = {1909.10784},
  archivePrefix = {arXiv},
  primaryClass = {hep-th},
  url = {https://doi.org/10.21468/SciPostPhysCore.3.1.002}
}

@misc{CJSW26,
  author = {Cai, G. and Jin, S. and Sun, X. and Wu, B.},
  title = {Correlation functions of {2D} critical models via a {KPZ} relation for conformal blocks},
  howpublished = {\arXiv{2611.32485v1}},
  year = {2026},
  eprint = {2611.32485v1},
  archivePrefix = {arXiv},
  primaryClass = {math-ph},
  url = {https://arxiv.org/abs/2611.32485v1}
}

@article{DC,
  author = {Doyon, B. and Cardy, J.},
  title = {{Calogero--Sutherland} eigenfunctions with mixed boundary conditions and conformal field theory correlators},
  journal = {J. Phys. A: Math. Theor.},
  volume = {40},
  number = {10},
  pages = {2509--2540},
  year = {2007},
  doi = {10.1088/1751-8113/40/10/018},
  eprint = {hep-th/0611054},
  archivePrefix = {arXiv},
  url = {https://doi.org/10.1088/1751-8113/40/10/018}
}

@misc{JSW26,
  author = {Jin, S. and Sun, X. and Wu, B.},
  title = {Disk 2-point functions for conformal loop ensemble: a derivation from the {SLE} loop {CFT}},
  howpublished = {\arXiv{2611.27767v1}},
  year = {2026},
  eprint = {2611.27767v1},
  archivePrefix = {arXiv},
  primaryClass = {cond-mat.stat-mech},
  url = {https://arxiv.org/abs/2611.27767v1}
}

@misc{BGKRX,
  author = {Baverez, G. and Guillarmou, C. and Kupiainen, A. and Rhodes, R. and Xie, Y.},
  title = {{Virasoro} conformal blocks and modular functor from {Liouville} {CFT}},
  howpublished = {\arXiv{2610.03540}},
  year = {2026},
  eprint = {2610.03540},
  archivePrefix = {arXiv},
  primaryClass = {math-ph},
  url = {https://arxiv.org/abs/2610.03540}
}

@article{DF85,
  author = {Dotsenko, Vl. S. and Fateev, V. A.},
  title = {Four-point correlation functions and the operator algebra in {2D} conformal invariant theories with central charge {$C\leq 1$}},
  journal = {Nucl. Phys. B},
  volume = {251},
  pages = {691--734},
  year = {1985},
  doi = {10.1016/S0550-3213(85)80004-3},
  url = {https://doi.org/10.1016/S0550-3213(85)80004-3}
}

@article{RS15,
  author = {Ribault, S. and Santachiara, R.},
  title = {{Liouville} theory with a central charge less than one},
  journal = {J. High Energy Phys.},
  volume = {2015},
  number = {8},
  pages = {109},
  year = {2015},
  doi = {10.1007/JHEP08(2015)109},
  eprint = {1503.02067},
  archivePrefix = {arXiv},
  primaryClass = {hep-th},
  url = {https://doi.org/10.1007/JHEP08(2015)109}
}

@article{Rib23,
  author = {Ribault, S.},
  title = {Diagonal fields in critical loop models},
  journal = {SciPost Phys. Core},
  volume = {6},
  number = {1},
  pages = {020},
  year = {2023},
  doi = {10.21468/SciPostPhysCore.6.1.020},
  eprint = {2209.09706},
  archivePrefix = {arXiv},
  primaryClass = {hep-th},
  url = {https://doi.org/10.21468/SciPostPhysCore.6.1.020}
}

@unpublished{CJSWZ-GSF,
  author = {Cai, Gefei and Jin, Shengzhi and Sun, Xin and Wu, Baojun and Zhuang, Zijie},
  title = {Derivation of global symmetry factors in conformal loop ensemble},
  note = {In preparation}
}

@article{SS05,
  author = {Seiberg, N. and Shih, D.},
  title = {Minimal string theory},
  journal = {Comptes Rendus Physique},
  volume = {6},
  number = {2},
  pages = {165--174},
  year = {2005},
  doi = {10.1016/j.crhy.2004.12.007},
  eprint = {hep-th/0409306},
  archivePrefix = {arXiv},
  url = {https://doi.org/10.1016/j.crhy.2004.12.007}
}

@article{CEZ2023,
  author = {Collier, S. and Eberhardt, L. and Zhang, M.},
  title = {Solving {3d} gravity with {Virasoro TQFT}},
  journal = {SciPost Phys.},
  volume = {15},
  number = {4},
  pages = {151},
  year = {2023},
  doi = {10.21468/SciPostPhys.15.4.151},
  eprint = {2304.13650},
  archivePrefix = {arXiv},
  primaryClass = {hep-th},
  url = {https://doi.org/10.21468/SciPostPhys.15.4.151},
  issn = {2542-4653}
}

@article{hgjs20,
  author = {He, Yifei and Grans-Samuelsson, Linnea and Jacobsen, Jesper Lykke and Saleur, Hubert},
  title = {{Four-point geometrical correlation functions in the two-dimensional $Q$-state Potts model: connections with the RSOS models}},
  journal = {J. High Energy Phys.},
  volume = {2020},
  number = {5},
  pages = {156},
  year = {2020},
  doi = {10.1007/JHEP05(2020)156},
  eprint = {2002.09071},
  archivePrefix = {arXiv},
  primaryClass = {hep-th},
  url = {https://doi.org/10.1007/JHEP05(2020)156}
}

@misc{CJJRSSWZ26,
  author = {Cai, G. and Jacobsen, J. L. and Jin, S. and Roux, P. and Saleur, H. and Sun, X. and Wu, B. and Zhuang, Z.},
  title = {Full conformal field theory of two-dimensional critical loop models},
  howpublished = {\arXiv{2612.13145}},
  year = {2026},
  eprint = {2612.13145},
  archivePrefix = {arXiv},
  primaryClass = {math-ph},
  url = {https://arxiv.org/abs/2612.13145}
}

@article{T03,
  author = {Teschner, J.},
  title = {Quantum {Liouville} theory versus quantized {Teichm{\"u}ller} spaces},
  journal = {Fortschritte der Physik},
  volume = {51},
  number = {7--8},
  pages = {865--872},
  year = {2003},
  doi = {10.1002/prop.200310109},
  eprint = {hep-th/0212243},
  archivePrefix = {arXiv},
  url = {https://doi.org/10.1002/prop.200310109}
}

@incollection{T07,
  author = {Teschner, J.},
  editor = {Papadopoulos, Athanase},
  title = {An analog of a modular functor from quantized {Teichm{\"u}ller} theory},
  booktitle = {Handbook of {Teichm{\"u}ller} Theory, Volume {I}},
  pages = {685--760},
  publisher = {European Mathematical Society},
  year = {2007},
  doi = {10.4171/029-1/17},
  eprint = {math/0510174},
  archivePrefix = {arXiv},
  url = {https://doi.org/10.4171/029-1/17}
}

@article{TV14,
  author = {Teschner, J. and Vartanov, G.},
  title = {{$6j$} symbols for the modular double, quantum hyperbolic geometry, and supersymmetric gauge theories},
  journal = {Lett. Math. Phys.},
  volume = {104},
  number = {5},
  pages = {527--551},
  year = {2014},
  doi = {10.1007/s11005-014-0684-3},
  eprint = {1202.4698},
  archivePrefix = {arXiv},
  primaryClass = {hep-th},
  url = {https://doi.org/10.1007/s11005-014-0684-3}
}

@misc{LMSWY25a,
  author = {Liu, T. and Ming, S. and Sun, X. and Wu, B. and Yang, T.},
  title = {{Turaev--Viro} invariant from the modular double of {$\mathrm{U}_{q}\mathfrak{sl}(2;\mathbb{R})$}},
  howpublished = {\arXiv{2508.05120}},
  year = {2025},
  eprint = {2508.05120},
  archivePrefix = {arXiv},
  url = {https://arxiv.org/abs/2508.05120}
}

@misc{LMSWY25b,
  author = {Liu, T. and Ming, S. and Sun, X. and Wu, B. and Yang, T.},
  title = {Asymptotics of $b$-$6j$ symbols and anti-de {Sitter} tetrahedra},
  howpublished = {\arXiv{2511.20953}},
  year = {2025},
  eprint = {2511.20953},
  archivePrefix = {arXiv},
  url = {https://arxiv.org/abs/2511.20953}
}

@misc{LMSWY26,
  author = {Liu, T. and Ming, S. and Sun, X. and Wu, B. and Yang, T.},
  title = {{$\mathrm{U}_{q\tilde q} \mathfrak{sl}(2;\mathbb{R})$} {Turaev--Viro} invariants for cusped $3$-manifolds},
  howpublished = {\arXiv{2608.16560}},
  year = {2026},
  eprint = {2608.16560},
  archivePrefix = {arXiv},
  url = {https://arxiv.org/abs/2608.16560}
}

@article{V90,
  author = {Verlinde, H.},
  title = {Conformal field theory, two-dimensional quantum gravity and quantization of {Teichm{\"u}ller} space},
  journal = {Nucl. Phys. B},
  volume = {337},
  number = {3},
  pages = {652--680},
  year = {1990},
  doi = {10.1016/0550-3213(90)90510-K},
  url = {https://doi.org/10.1016/0550-3213(90)90510-K}
}

@article{CS21,
  author = {Cooke, J. and Samuelson, P.},
  title = {On the genus two skein algebra},
  journal = {J. Lond. Math. Soc.},
  volume = {104},
  number = {5},
  pages = {2260--2298},
  year = {2021},
  doi = {10.1112/jlms.12497},
  eprint = {2008.12695},
  archivePrefix = {arXiv},
  primaryClass = {math.QA},
  url = {https://doi.org/10.1112/jlms.12497}
}

@article{FWY24,
  author = {Feng, Y. and Wu, H. and Yang, L.},
  title = {Multiple {Ising} interfaces in annulus and {$2N$}-sided radial {SLE}},
  journal = {Int. Math. Res. Not. IMRN},
  volume = {2024},
  number = {6},
  pages = {5326--5372},
  year = {2024},
  doi = {10.1093/imrn/rnad252},
  eprint = {2302.08124v4},
  archivePrefix = {arXiv},
  primaryClass = {math.PR},
  url = {https://arxiv.org/abs/2302.08124v4}
}

@misc{Moriwaki22,
  author = {Moriwaki, Y.},
  title = {Vertex operator algebra and parenthesized braid operad},
  howpublished = {\arXiv{2209.10443v3}},
  year = {2022},
  eprint = {2209.10443v3},
  archivePrefix = {arXiv},
  primaryClass = {math.QA},
  url = {https://arxiv.org/abs/2209.10443v3}
}

@misc{Gai14,
  author = {Gaiotto, D.},
  title = {Open {Verlinde} line operators},
  howpublished = {\arXiv{1404.0332}},
  year = {2014},
  eprint = {1404.0332},
  archivePrefix = {arXiv},
  primaryClass = {hep-th},
  url = {https://arxiv.org/abs/1404.0332}
}

@unpublished{GRSSW,
  author = {Ghosal, P. and Remy, G. and Sun, X. and Sun, Y. and Wu, B.},
  title = {Analyticity and fusion symmetry of {Virasoro} conformal blocks via {Liouville} {CFT}},
  note = {In preparation}
}

@unpublished{VBlocks,
  author = {Jin, S. and Sun, X. and Wu, B. and Xu, S.},
  title = {Analyticity of {Virasoro} conformal blocks at arbitrary central charge and genus},
  note = {In preparation}
}

@article{Car07,
  author = {Cardy, J.},
  title = {{ADE} and {SLE}},
  journal = {J. Phys. A},
  volume = {40},
  pages = {1427--1438},
  year = {2007}
}

@article{DMNS81,
  author = {Domany, E. and Mukamel, D. and Nienhuis, B. and Schwimmer, A.},
  title = {Duality relations and equivalences for models with {$O(N)$} and cubic symmetry},
  journal = {Nucl. Phys. B},
  volume = {190},
  number = {2},
  pages = {279--287},
  year = {1981},
  doi = {10.1016/0550-3213(81)90559-9},
  url = {https://doi.org/10.1016/0550-3213(81)90559-9}
}

@article{GS22,
  author = {Grans-Samuelsson, L. and Nivesvivat, R. and Jacobsen, J. L. and Ribault, S. and Saleur, H.},
  title = {Global symmetry and conformal bootstrap in the two-dimensional {$O(n)$} model},
  journal = {SciPost Phys.},
  volume = {12},
  number = {5},
  pages = {147},
  year = {2022},
  doi = {10.21468/SciPostPhys.12.5.147},
  eprint = {2111.01106},
  archivePrefix = {arXiv},
  primaryClass = {hep-th},
  url = {https://doi.org/10.21468/SciPostPhys.12.5.147}
}

@article{IMD22,
  author = {Ikhlef, Y. and Morin-Duchesne, A.},
  title = {Fusion in the periodic {Temperley--Lieb} algebra and connectivity operators of loop models},
  journal = {SciPost Phys.},
  volume = {12},
  number = {1},
  pages = {030},
  year = {2022},
  doi = {10.21468/SciPostPhys.12.1.030},
  eprint = {2105.10240},
  archivePrefix = {arXiv},
  primaryClass = {math-ph},
  url = {https://doi.org/10.21468/SciPostPhys.12.1.030}
}

@article{GS23,
  author = {Grans-Samuelsson, L. and Jacobsen, J. L. and Nivesvivat, R. and Ribault, S. and Saleur, H.},
  title = {From combinatorial maps to correlation functions in loop models},
  journal = {SciPost Phys.},
  volume = {15},
  number = {4},
  pages = {147},
  year = {2023},
  doi = {10.21468/SciPostPhys.15.4.147},
  eprint = {2302.08168},
  archivePrefix = {arXiv},
  primaryClass = {hep-th},
  url = {https://doi.org/10.21468/SciPostPhys.15.4.147}
}

@article{Nie82,
  author = {Nienhuis, B.},
  title = {Exact critical point and critical exponents of {$O(n)$} models in two dimensions},
  journal = {Phys. Rev. Lett.},
  volume = {49},
  number = {15},
  pages = {1062--1065},
  year = {1982},
  doi = {10.1103/PhysRevLett.49.1062},
  url = {https://doi.org/10.1103/PhysRevLett.49.1062}
}

@article{Pas87,
  author = {Pasquier, V.},
  title = {Two-dimensional critical systems labelled by {Dynkin} diagrams},
  journal = {Nucl. Phys. B},
  volume = {285},
  pages = {162--172},
  year = {1987}
}

@misc{RJS26,
  author = {Roux, P. and Jacobsen, J. L. and Saleur, H.},
  title = {Extended {$O(n)$} symmetry and correlation functions of loop models},
  howpublished = {\arXiv{2612.06112}},
  year = {2026},
  eprint = {2612.06112},
  archivePrefix = {arXiv},
  primaryClass = {hep-th},
  url = {https://arxiv.org/abs/2612.06112}
}

@article{LSW,
  author        = {Lawler, Gregory F. and Schramm, Oded and Werner, Wendelin},
  title         = {One-arm exponent for critical 2{D} percolation},
  journal       = {Electronic Journal of Probability},
  volume        = {7},
  number        = {2},
  pages         = {1--13},
  year          = {2002},
  doi           = {10.1214/EJP.v7-101},
  eprint        = {math/0108211},
  archivePrefix = {arXiv},
  primaryClass  = {math.PR}
}

@article{CF,
  author        = {Camia, Federico and Feng, Yu},
  title         = {Logarithmic correlation functions in 2{D} critical percolation},
  journal       = {Journal of High Energy Physics},
  volume        = {2024},
  number        = {8},
  pages         = {103},
  year          = {2024},
  doi           = {10.1007/JHEP08(2024)103},
  eprint        = {2403.18576},
  archivePrefix = {arXiv},
  primaryClass  = {math-ph}
}

@unpublished{LLSZ,
  author = {Li, Ruixuan and Liu, Haoyu and Sun, Xin and Zhuang, Zijie},
  title  = {Temperley--{L}ieb algebras and {V}irasoro characters},
  note   = {In preparation}
}

@article{Mir07,
  author = {Mirzakhani, M.},
  title = {Simple geodesics and {Weil--Petersson} volumes of moduli spaces of bordered {Riemann} surfaces},
  journal = {Invent. Math.},
  volume = {167},
  pages = {179--222},
  year = {2007},
  doi = {10.1007/s00222-006-0013-2},
  url = {https://doi.org/10.1007/s00222-006-0013-2}
}

@misc{EO07,
  author = {Eynard, B. and Orantin, N.},
  title = {{Weil--Petersson} volume of moduli spaces, {Mirzakhani}'s recursion and matrix models},
  howpublished = {\arXiv{0705.3600}},
  year = {2007},
  eprint = {0705.3600},
  archivePrefix = {arXiv},
  primaryClass = {math-ph},
  url = {https://arxiv.org/abs/0705.3600}
}

\end{document}